\documentclass[11pt, leqno]{amsart} 
\usepackage{amssymb, amscd, amsfonts, amsbsy, amsmath, stmaryrd}
\usepackage{latexsym, exscale, mathrsfs, xcolor, esint, pifont, tikz}
\usepackage[colorlinks=true,linkcolor=blue,citecolor=red,urlcolor=red, 
]{hyperref}
\usetikzlibrary{arrows.meta, positioning, calc}

\usepackage[utf8]{inputenc}

\calclayout

\usepackage{autobreak}
\allowdisplaybreaks

\makeatletter
\@namedef{subjclassname@2020}{%
  \textup{2020} Mathematics Subject Classification}
\makeatother

\theoremstyle{plain}
\newtheorem{theorem}[equation]{Theorem}
\newtheorem{lemma}[equation]{Lemma}

\newtheorem{proposition}[equation]{Proposition}

\theoremstyle{definition}
\newtheorem{definition}[equation]{Definition}
\newtheorem{remark}[equation]{Remark}

\numberwithin{equation}{section} 

\def\A{\mathcal{A}}

\def\B{\mathcal{B}}

\def\bD{\mathbb{D}}

\def\cD{\mathcal{D}}

\def\G{\mathcal{G}}
\def\cH{\mathcal{H}}
\def\Hn{\mathbb{H}^n}
\def\S{\mathbf{S}}

\def\G{\mathcal{G}}

\def\Q{\mathcal{Q}}
\def\T{\mathcal{T}}
\def\I{\mathbb{I}}
\def\R{\mathbb{R}}

\def\W{\mathcal{W}}
\def\w{\omega}

\def\pom{\partial \Omega}

\newcommand{\nH}{\nabla_H}
\newcommand{\dH}{\operatorname{div}_H}
\newcommand{\one}{\mathbf1}

\newcommand{\supp}{\operatorname{supp}}
\newcommand{\dist}{\operatorname{dist}}
\newcommand{\diam}{\operatorname{diam}}

\newcommand{\UR}{\mathrm{UR}}

\newcommand{\CME}{\mathrm{CME}}
\newcommand{\BMO}{\operatorname{BMO}}

\newcommand{\loc}{\operatorname{loc}}

\newcommand{\BP}{\operatorname{BP}}
\newcommand{\iLG}{\mathrm{iLG}}
\newcommand{\BPiLG}{\mathrm{BPiLG}}
\newcommand{\BWGL}{\operatorname{BWGL}}
\newcommand{\WHSA}{\operatorname{WHSA}}
\newcommand{\BAUP}{\operatorname{BAUP}}
\newcommand{\Cal}{\mathsf{Cal}}
\newcommand{\width}{\operatorname{width}}

\newcommand{\Top}{\mathrm{Top}}

\begin{document}

\author{Mingming Cao}
\address{Mingming Cao\\
Institute for Advanced Study in Mathematics\\ 
Harbin Institute of Technology\\ 
Harbin 150001\\
People's Republic of China}
\email{mingming.cao@hit.edu.cn}

\author{Binyu Du}
\address{Binyu Du\\
Institute for Advanced Study in Mathematics\\ 
Harbin Institute of Technology\\ 
Harbin 150001\\
People's Republic of China} 
\email{bydu@stu.hit.edu.cn}

\thanks{The authors were supported by the National Natural Science Foundation of China (No. 12571101, 12526417, and 12671117).}

\year=2026 \month=12 \day=30

\date{\today}




\title[UR, CME, and $\varepsilon$-Approximation in $\Hn$]{Uniform Rectifiability, Carleson Measure Estimates, and $\varepsilon$-Approximation in the Heisenberg group}

\begin{abstract}
Let $\Omega \subset \mathbb{H}^n$, $n \ge 2$, be an open set with Ahlfors--David regular boundary satisfying the corkscrew condition.
We establish the equivalence of the following: (1) $\partial\Omega$ is uniformly rectifiable in the sense of big pieces of big pieces of intrinsic Lipschitz graphs, (2) every bounded harmonic function satisfies Carleson measure estimates, (3) every bounded harmonic function is $\varepsilon$-approximable for all $\varepsilon > 0$.  In the proof, we also prove each of these properties is equivalent to that harmonic measure admits a corona decomposition. In contrast to the Euclidean proof of Garnett, Mourgoglou and Tolsa (Duke Math. J. 2018), which relies on the equivalence between uniform rectifiability and the $L^2$-boundedness of the Riesz transform, we provide a geometric characterization of uniform rectifiability via the vertical weak half-space approximation property. 
\end{abstract}

\maketitle

\section{Introduction}\label{sec:intro}

How much of the geometry of the boundary of an open set $\Omega\subset\mathbb{R}^{n+1}$ can be recovered from the boundary behavior of bounded harmonic functions in $\Omega$? How much of the geometry of the boundary of an open set \(\Omega\subset\mathbb R^{n+1}\) can be recovered from the boundary behavior of bounded harmonic functions in \(\Omega\)? A classical approach to the study of the interplay between harmonic functions and boundary geometry is through harmonic measure. Indeed, given a Borel set \(E\subset\partial\Omega\), the harmonic measure of \(E\) with pole at \(X\in\Omega\) is precisely the value at \(X\) of the harmonic extension of the characteristic function of \(E\). It is therefore natural to ask to what extent the size of \(E\), measured in terms of surface measure, controls the size of its harmonic extension, and conversely, what geometric information about the boundary can be deduced from such control. 

Two fundamental results in this direction are the theorem of F.~and M.~Riesz \cite{RR} for domains bounded by rectifiable Jordan curves and Dahlberg's $A_{\infty}$ theorem for Lipschitz domains \cite{Dah77}. The importance of connectivity in this approach is illustrated by a striking counterexample of Bishop and Jones \cite{BJ}, who constructed a connected planar domain with a uniformly rectifiable boundary for which harmonic measure assigns positive mass to a set of zero arclength. In particular, mere connectedness, even in the presence of uniform rectifiability, does not suffice to guarantee absolute continuity. A further difficulty arises when $\Omega$ is allowed to be nonconnected, since harmonic measure with a fixed pole is carried by the boundary of the component containing that pole. Even in the complement of three parallel hyperplanes, no choice of pole sees all three.

These considerations suggest a different approach to the question. Since harmonic functions can be prescribed independently on distinct connected components of $\Omega$, estimates that hold uniformly for all bounded harmonic functions in $\Omega$ can capture oscillations across arbitrarily many components simultaneously. Such estimates provide a means of detecting the rectifiable structure of $\partial\Omega$ without imposing any connectivity assumption on $\Omega$.

In Euclidean space $\R^{n+1}$, Carleson measure estimates for bounded harmonic functions originated on the upper half-space in the work of Fefferman and Stein \cite{FS}, while $\varepsilon$-approximability was introduced there by Varopoulos \cite{Var77, Var78} and Garnett \cite{Gar81}; both properties were subsequently extended to Lipschitz domains by Dahlberg \cite{Dah80a, Dah80b}. On arbitrary open sets $\Omega \subset \R^{n+1}$ with $n$-Ahlfors--David regular boundary, Hofmann, Martell, and Mayboroda \cite{HMM16} proved that if $\partial\Omega$ is uniformly rectifiable, then every bounded harmonic function in $\Omega$ satisfies Carleson measure estimates and is $\varepsilon$-approximable for every $\varepsilon > 0$, without any connectivity or corkscrew assumptions on $\Omega$. They also asked whether either of their conclusions implies uniform rectifiability. Garnett, Mourgoglou and Tolsa \cite{GMT} answered both questions in the affirmative for open sets with Ahlfors--David regular boundary satisfying the interior corkscrew condition.

The goal of this paper is to establish the sub-Riemannian counterpart of this free-boundary characterization for the sub-Laplacian $\Delta_H$ on the Heisenberg group $\Hn$, $n \ge 2$. Passing from $\R^{n+1}$ to $\Hn$ confronts fundamental structural obstacles rooted in the non-commutativity of the horizontal distribution. Because the left-invariant horizontal vector fields $X_j, Y_j$ ($1 \le j \le n$) satisfy the canonical commutation relations $[X_j, Y_j] = T = \partial_t$, horizontal integration by parts and Bochner-type identities generate central derivatives that are not controlled pointwise by the horizontal gradient $\nabla_H$ or the horizontal Hessian $\nabla_H^2$, while boundary flattening destroys the structure of $\Delta_H$. Moreover, the Euclidean converse in \cite{GMT} relies on two ingredients: approximating the gradients of Green functions by the codimension-one Riesz kernel, and invoking the Nazarov--Tolsa--Volberg theorem \cite{NTV}, which states that uniform rectifiability is equivalent to the $L^2$-boundedness of the Riesz transform. Here we develop a potential-theoretic and geometric route that completely avoids Riesz transforms and singular integrals, although the David--Semmes problem in the Heisenberg group $\Hn$ was resolved the first author \cite{Cao1}.

To state the main result, let us introduce some definitions and notation. We refer to Section \ref{sec:Hn} for more details about the Heisenberg group $\Hn$, which agrees with $\R^{2n} \times \R$ as a set and which can be viewed as a metric space of Hausdoff dimension $2n + 2$ when equipped with the Kor\'{a}nyi metric $d$. 

A closed set $E \subset \Hn$ is \emph{$(2n+1)$-ADR} if there exists a constant $C \ge 1$ such that
\begin{equation*}
C^{-1} r^{2n+1} \le \cH^{2n+1} (E \cap B(p, r)) \le C r^{2n+1}, \quad\forall p \in E, \ 0 < r < \diam E.
\end{equation*}
Given a class $\A$ of uniformly $(2n+1)$-ADR sets, we say that $E \in \BP(\A)$ if $E$ is $(2n+1)$-ADR for which there exists some $\theta>0$ such that for every $p \in E$ and $0 < r < \diam E$, there exists $A \in \A$ so that
\begin{equation*}
\cH^{2n+1}(E \cap B(p, r) \cap A) \ge \theta \, r^{2n+1}.
\end{equation*}
A closed set $E \subset \Hn$ is said to be \emph{uniformly rectifiable} (UR) if 
\begin{equation*}
E \in \BP^2(\iLG) := \BP(\BPiLG) 
\quad \text{ and } \quad 
\BPiLG := \BP(\G_L)
 \text{ for some } L>0,
\end{equation*}
where $\G_L$ is the class of intrinsic $L$-Lipschitz graphs (see Definition~\ref{def:iLG}).

\begin{definition}\label{def:CME}
Let $\Omega \subset \Hn$ be an open set, and let $u$ be a bounded weak solution of $\Delta_H u = 0$ in $\Omega$.

\begin{enumerate}
\item We say that $u$ satisfies \emph{Carleson measure estimates} \textup{(CME)} if there exists a constant
$C \in (0, \infty)$ such that
\begin{align*}
\sup_{q \in \pom, r>0} \frac{1}{r^{2n+1}} \iint_{\Omega \cap B(q, r)} |\nH u|^2 \delta \, dp
\le C \|u\|_{L^{\infty}}^2.
\end{align*}

\item Given $\varepsilon > 0$, we say that $u$ is \emph{$\varepsilon$-approximable} if there exists a constant $C_{\varepsilon} \in (0, \infty)$ and $\varphi = \varphi_{\varepsilon} \in W^{1, 1}_{H, \loc}(\Omega)$ such that 
\begin{align*}
\|u - \varphi\|_{L^{\infty}} \le \varepsilon \|u\|_{L^{\infty}}
\quad \text{ and } \quad
\sup_{q \in \pom, r>0} \frac{1}{r^{2n+1}} \iint_{\Omega \cap B(q, r)} |\nH\varphi|\, dp
\le C_{\varepsilon} \|u\|_{L^{\infty}}.
\end{align*}
\end{enumerate}
\end{definition}

\begin{theorem}\label{thm:main}
Let $\Omega \subset \mathbb{H}^n$, $n \ge 2$, be an open set with Ahlfors--David regular boundary satisfying the corkscrew condition.
Then the following are equivalent: 
\begin{list}{\rm (\theenumi)}{\usecounter{enumi}\leftmargin=1cm \labelwidth=1cm \itemsep=0.1cm \topsep=0.2cm \renewcommand{\theenumi}{\alph{enumi}}}
 
\item\label{list-UR} $\partial\Omega$ is uniformly rectifiable. 

\item\label{list-CME}  Every bounded harmonic function satisfies Carleson measure estimates.

\item\label{list-Appr} Every bounded harmonic function is $\varepsilon$-approximable for all $\varepsilon > 0$.
\end{list}
\end{theorem}

To prove Theorem \ref{thm:main}, we will adopt the following scheme:
\[
\begin{tikzpicture}[
    box/.style={
        draw,
        line width=0.6pt,
        rounded corners=2pt,
        inner xsep=7pt,
        inner ysep=4.5pt,
        minimum height=1.5em,
        minimum width=2.8em,
        text depth=0.25ex,
        text height=1.5ex,
        align=center
    },
    midbox/.style={
        box,
        minimum width=3.1cm
    },
    imp/.style={
        -{Implies[length=4.5pt, width=5.5pt]},
        double,
        double distance=1.5pt,
        line width=0.5pt,
        shorten >=2.5pt,
        shorten <=2.5pt
    }
]
  \node[midbox] (CME) {CME};
  \node[midbox, below=0.5cm of CME] (eps) {$\varepsilon$-approximation};

  \path ($(CME.west)!0.5!(eps.west)$) ++(-0.9cm, 0) node[box, anchor=east] (UR1) {UR};
  \path ($(CME.east)!0.5!(eps.east)$) ++( 0.9cm, 0) node[box, anchor=west] (cor) {Corona};
  \node[box, right=0.9cm of cor]  (WHSA) {WHSA};
  \node[box, right=0.9cm of WHSA] (UR2)  {UR};

  \draw[imp] ([yshift= 3pt]UR1.east) -- (CME.west);
  \draw[imp] ([yshift=-3pt]UR1.east) -- (eps.west);
  \draw[imp] (CME.east) -- ([yshift= 3pt]cor.west);
  \draw[imp] (eps.east) -- ([yshift=-3pt]cor.west);
  \draw[imp] (cor.east)  -- (WHSA.west);
  \draw[imp] (WHSA.east) -- (UR2.west);
\end{tikzpicture}
\]
Let us now give precise definitions of all the concepts involved in order to clarify the objects we deal with. Given an ADR set $E$, write $\sigma = \cH^{2n+1}|_E$ and let $\bD(E)$ be a dyadic grid as in Section~\ref{sec:pre}.
A subcollection $\S \subset \bD(E)$ is \emph{coherent} if the following properties hold: 
\begin{enumerate}
\item $\S$ contains a unique maximal element, denoted by $\Top(\S)$, which contains all other elements of $\S$ as subsets, that is, if $Q \in \S$ then $Q \subset \Top(\S)$.

\item If $Q \in \S$ and $Q \subset Q' \subset \Top(\S)$, then $Q' \in \S$.

\item For every $Q \in \S$, either all of its children belong to $S$, or else none of them do. 
\end{enumerate}

A family $\B \subset \bD(E)$ satisfies a \emph{Carleson packing condition} with constant $C_0$ if
\[
\sum_{Q \subset Q_0: Q \in \B} \sigma(Q)
\le C_0 \sigma(Q_0), \quad\forall Q_0 \in\bD(E).
\]

\begin{definition}\label{def:corona}
Let $\Omega \subset \Hn$, $n \ge 2$, be an open set with ADR boundary. Denote by $\w$ and $\sigma := \cH^{2n+1}|_{\pom}$ the harmonic measure and the surface measure respectively. We say that \emph{$\w$ admits a corona decomposition} if
\begin{align*}
\bD(\pom) = \bigsqcup_{R \in \mathrm{Top}} \mathrm{Tree}(R)
\end{align*}
satisfies the following properties:
\begin{enumerate}
\item Each $\mathrm{Tree}(R)$ is coherent;

\item The family $\mathrm{Top}$ satisfies a Carleson packing condition;

\item For every $R\in\mathrm{Top}$, there exists $p_R \in \Omega$ such that
\begin{align*}
\delta(p_R) \simeq \ell(R) \simeq \dist(p_R, R) 
\quad \text{ and } \quad 
\omega^{p_R}(Q^*)
\simeq \frac{\sigma(Q)}{\sigma(R)}, 
\quad\forall Q \in \mathrm{Tree}(R),
\end{align*}
where $Q^* = \Delta(x_Q, \lambda \ell(Q))$ for a fixed number $\lambda>1$. 
\end{enumerate}
\end{definition}

\begin{definition}\label{def:BWGL}
Given an ADR set $E \subset \Hn$, we say that $E$ satisfies the \emph{bilateral weak geometric lemma for vertical hyperplanes} (or $\BWGL_v$ for short) if for every $\varepsilon > 0$ there exists $C_{\varepsilon} \in (0, \infty)$ such that
\begin{align*}
\sup_{\substack{x \in E \\ 0 < R < \diam E}} 
\frac{1}{R^{2n+1}} \int_0^R \int_{E \cap B(x,R)} 
\one_{\{b\beta_{v, E}(y, r) > \varepsilon\}} \, d\cH^{2n+1}(y) \,\frac{dr}{r}
\le C_{\varepsilon},
\end{align*}
where
\begin{align*}
b\beta_{v, E}(x, r)
:= \inf_P \bigg[\sup_{y \in E \cap B(x, r)} \frac{d(y,P)}{r}
+ \sup_{y \in P \cap B(x, r)} \frac{d(y, E)}{r} \bigg]
\end{align*}
and the infimum runs over all vertical hyperplanes $P \subset \Hn$.
\end{definition}

\begin{definition}\label{def:WHSA}
Let $E \subset \Hn$ be an ADR set. Given $0<\eta<1/2$ and $K_0 \ge 1$, a cube $Q \in \bD(E)$ satisfies the \emph{$\eta$-local WHSA$_v$ with parameter $K_0$} if there exist a half-space $H=H(Q)$  and a vertical hyperplane $P=P(Q) = \partial H$ such that
\begin{align*}
d(x_Q, P) \le K_0 \ell(Q), \quad
\sup_{Y \in P \cap B} d(Y, E) \le \eta \ell(Q), \quad \text{ and } \quad
E \cap H \cap B = \varnothing,
\end{align*}
where $B = B(x_Q, \eta^{-2}\ell(Q))$. We say that $E$ satisfies the \emph{weak half-space approximation property} (or $\WHSA_v$ for short) if there exist $K_0 \ge 1$ and $0 < \eta_0 \le 1/2$ such that the set $\B_{\eta}(K_0)$ of bad cubes in $\bD(E)$, for which the $\eta$-local $\WHSA_v$ condition with parameter $K_0$ fails, satisfies the Carleson packing condition with constant $C_\eta$ for every $0<\eta<\eta_0$. 
\end{definition}

\begin{definition}\label{def:BAUP}
Let $E \subset \Hn$ be an ADR set. Fix $A_0 > 10$. Given $0 < \varepsilon < 1$, $A \ge A_0$, and a nonempty union $\Sigma$ of vertical hyperplanes, a cube $Q \in \bD(E)$ satisfies the \emph{$(\varepsilon, A)$-local BAUP$_v$ condition} if 
\begin{align*}
\mathcal E_A(Q, \Sigma)
:= \max\left\{\sup_{y \in E \cap B} \frac{d(y,\Sigma)}{\ell(Q)}, \, 
\sup_{p \in \Sigma \cap B} \frac{d(p, E)}{\ell(Q)} \right\}
\le \varepsilon,
\end{align*}
where $B=B(x_Q, A\ell(Q))$. We say that $E$ satisfies \emph{bilateral approximation by unions of vertical hyperplanes} (or $\BAUP_v$ for short) if for each $0 < \varepsilon < 1$ and $A \ge A_0$ the set $\B$ of bad cubes in $\bD(E)$, for which the $(\varepsilon, A)$-local BAUP$_v$ condition fails, satisfies the Carleson packing condition with constant $C_{\varepsilon, A}$. 
\end{definition}

We give geometric characterizations of UR via $\BWGL$, $\WHSA$, and $\BAUP$. 

\begin{theorem}\label{thm:UR}
Let $E \subset \Hn$, $n \ge 2$, be an $(2n+1)$-ADR set. Then
\begin{align*}
\UR \iff \BWGL_v \iff\WHSA_v \iff \BAUP_v.
\end{align*}
\end{theorem}

The equivalence $\UR \iff \BWGL_v$ was shown in \cite{Cao2}. In Euclidean space, the equivalence $\UR \iff \BAUP$ and $\UR \iff \WHSA$ were respectively established in \cite[Part II, Chapter 3]{DS93} and \cite[Proposition 1.17]{HLMN}.

The rest of the paper is organized as follows. Section \ref{sec:pre} contains some preliminaries, definitions and tools that will be used throughout. 
Sections~\ref{sec:URCME} and \ref{sec:URAPP} are devoted to respectively showing $\UR \Longrightarrow \CME$ (see Theorems~\ref{thm:URCME}) and $\UR \Longrightarrow \varepsilon$-approximation are (see Theorems~\ref{thm:URAPP}). In Section~\ref{sec:corona}, we obtain corona decomposition from $\CME$ and $\varepsilon$-approximation (see Theorem~\ref{thm:corona}). After that, in Section \ref{sec:WHSA}, we deduce WHSA from corona decomposition (see Theorem~\ref{thm:WHSA}). Finally, the proof of Theorem \ref{thm:UR} is presented in Section \ref{sec:UR}.

\section{Preliminaries}\label{sec:pre}
\subsection{The Heisenberg group}\label{sec:Hn}

The Heisenberg group $\Hn$ is $\R^{2n}\times\R$ with product
\[
 (z,t)(z',t')=(z+z',t+t'+\tfrac12\omega(z,z')),
 \quad
 \omega(z,z')=\sum_{j=1}^n(x_jy'_j-y_jx'_j),
\]
where $z=(x_1,y_1,\ldots,x_n,y_n)$. The identity is $(0,0)$,
the inverse of $(z,t)$ is $(-z,-t)$, and the group dilations are
$\delta_r(z,t)=(rz,r^2t)$ for $r>0$.

The left-invariant horizontal fields, the central field
and the sub-Laplacian are
\begin{equation}\label{eq:fields}
 X_j=\partial_{x_j}-\tfrac12y_j\partial_t,
 \quad Y_j=\partial_{y_j}+\tfrac12x_j\partial_t,
 \quad T=\partial_t,
 \quad \Delta_H=\sum_{j=1}^n(X_j^2+Y_j^2).
\end{equation}
Haar measure $dp$ is Lebesgue measure. Write
\[
 \| (z,t)\|_K=(|z|^4+16t^2)^{1/4} \quad \text{ and } \quad
 d(p,q)=\|q^{-1}p\|_K.
\]
Unless a different metric is specified, balls, distances and
Hausdorff measures refer to this metric. The dilations give
$d(\delta_r p,\delta_r q)=r d(p,q)$ and $|B(p,r)|=|B(0,1)|r^D$.
When $E$ is fixed, we abbreviate $\delta_E$ and $\sigma_E$
to $\delta$ and $\sigma$. We use $B(x,r)$ for the open ball, $\lambda B$
for its concentric dilate, and $\fint_B f=|B|^{-1}\int_B f\,dp$.
If $E$ is $s$-ADR, then
\[
 \sigma(B(x,r))\lesssim r^s,\quad x\in\Hn,\ r>0.
\]
Indeed, a ball meeting $E$ is contained in a ball of twice its
radius centered on $E$. If $d_E=\diam E<\infty$, a bounded number
of balls of radius $d_E/4$ centered on $E$ cover $E$, whence
$\sigma(E)\lesssim d_E^s$.
We write $a\lesssim b$ if $a\le Cb$, where $C$ depends only on
the indicated parameters. $a \simeq  b$ means
that $a\lesssim b$ and $b\lesssim a$. Constants in inequalities
may change from one occurrence to the next.

We use the ordered horizontal frame
\[
 E_0=X_1,\quad E_1=Y_1,\quad E_2=X_2,\quad E_3=Y_2,\quad\ldots,
 \quad E_{2n-2}=X_n,\quad E_{2n-1}=Y_n.
\]
The nonzero commutators are $[X_j,Y_j]=T$ and $[Y_j,X_j]=-T$.
For a function $u$ and a horizontal vector field $F$ put
\[
 \nH u=(E_j u)_{j=0}^{2n-1},\quad
 \nH^2u=(E_kE_j u)_{k,j=0}^{2n-1} \quad \text{ and } \quad
 \dH F=\sum_{j=0}^{2n-1}E_j F_j.
\]
In particular, the Hessian contains \emph{all ordered} second
derivatives, and $\Delta_H=\dH\nH$. For $1\le m<\infty$ we write
\[
 W^{1,m}_{H,\mathrm{loc}}(\Omega)
 =\{v\in L^m_{\mathrm{loc}}(\Omega):
           E_jv\in L^m_{\mathrm{loc}}(\Omega),\ 0\le j<2n\},
\]
where the derivatives are taken in the sense of distributions. A function
$u\in W^{1,2}_{H,\mathrm{loc}}(\Omega)$ is harmonic if 
\[
 \int_\Omega \nH u\cdot\nH\psi\,dp=0,
 \quad \psi\in  \mathscr{C}_c^\infty(\Omega).
\]

To specify the graph convention, put $x=x_1$, $y=y_1$,
$v=(x_2,y_2,\ldots,x_n,y_n)$ and $\vartheta=t+xy/2$.
In these coordinates,
\begin{align}
 (x,y,v,\vartheta)(x',y',v',\vartheta')
 &=\bigl(x+x',y+y',v+v',
 \vartheta+\vartheta'+xy'+\tfrac12\omega(v,v')\bigr),\label{eq:adaptedlaw}\\
 X_1&=\partial_x\quad \text{ and } \quad  Y_1=\partial_y+x\partial_\vartheta.\notag
\end{align}
Let $W=\{x=0\}$ and write $p=\pi_W(p)\exp(x(p)X_1)$.
This factorization is unique. In the adapted coordinates
$\pi_W(x,y,v,\vartheta)=(0,y,v,\vartheta)$ and
$\exp(uX_1)=(u,0,0,0)$. The subgroup $W$ contains the center.

\begin{definition}\label{def:iLG}
For $\varphi:W\to\R$, we call the set
\[
 \Gamma=\{w\exp(\varphi(w)X_1):w\in W\}
\]
a global intrinsic $L$-Lipschitz graph in the $X_1$ direction if
\begin{equation}\label{eq:cone}
 |x(q^{-1}p)|\leq L\|\pi_W(q^{-1}p)\|_K, \quad p,q\in\Gamma.
\end{equation}
The class $\iLG(L)$ consists of all such graphs and their images
under left translations and unitary rotations of the horizontal
variables.
\end{definition}

This is the cone description of intrinsic graphs \cite{FSSC06}.
In particular, $\varphi$ is continuous. Indeed, fixing $w_0\in W$
and setting $a=\exp(\varphi(w_0)X_1)$, we obtain from
\eqref{eq:cone}
\[
 |\varphi(w)-\varphi(w_0)|
 \le L\|a^{-1}w_0^{-1}wa\|_K\longrightarrow0
 \quad\text{as }w\longrightarrow w_0.
\]
Here we used the normality of $W$. Thus $\Gamma$ is closed and
the graph map is a homeomorphism onto $\Gamma$.

For a horizontal unit vector $v$, write $\exp(tv)=(tv,0)$. Along each
horizontal line the metric satisfies
\begin{equation}\label{geom:eq:horizontal}
 d(p\exp(uv),p\exp(u'v))=|u-u'|.
\end{equation}

A vertical hyperplane has the form
$P=\{h_P=0\}$, where $h_P(z,t)=\nu\cdot z-a$ and $|\nu|=1$.
The group law gives
\begin{equation}\label{geom:eq:affine}
 |h_P(p)-h_P(q)|\le d(p,q),\quad
 d(p,P)=|h_P(p)|,\quad
 h_P(p\exp(uv))=h_P(p)+u\nu\cdot v.
\end{equation}
Indeed, $p\exp(-h_P(p)\nu)\in P$, which proves the upper
distance bound. The Lipschitz inequality gives the reverse bound.
Vertical hyperplanes are uniformly $s$-ADR, since translations
and unitary rotations reduce the assertion to $W$, whose Haar
measure scales by $r^{2n-1}r^2=r^s$.

Define
\begin{equation}\label{eq:beta}
 \beta_E(q,r)^2=\inf_P r^{-s-2}
 \int_{E\cap B(q,r)}d(p,P)^2\, d\sigma_E(p),
\end{equation}
where $P$ ranges over all vertical affine planes. By
\eqref{geom:eq:affine}, for a fixed ball the integral is continuous
in the plane parameters. Thus one may take the infimum over a
countable dense family, and $\beta_E$ is Borel measurable.

\begin{lemma}\label{lem:inputs}
For $\Gamma\in\iLG(L)$ the following constants depend only on $n,L$.
The graph is $s$-ADR. In coordinates adapted to its graph direction,
the graph map $\Phi(w)=w\exp(\varphi(w)X_1)$ satisfies
\begin{equation}\label{eq:projectionmeasure}
 C^{-1}|A|_W\leq\sigma_\Gamma(\Phi(A))\leq C|A|_W,
\quad \forall \text{ Borel }A\subset W,
\end{equation}
where $dw$ is Haar measure on $W$, of homogeneous dimension $s$.
If $n\geq2$, then
\begin{equation}\label{eq:sgl}
 \int_{\Gamma\cap B(q,R)}\int_0^R\beta_\Gamma(p,r)^2 r^{-1}d r\, 
 d\sigma_\Gamma(p)\leq C R^s,
\quad q\in\Gamma,\ R>0.
\end{equation}
\end{lemma}

\begin{proof}
We check the metric and cone conventions before applying the
estimates of Chousionis, Li and Young \cite{CLY22}.
The Carnot--Carath\'eodory distance $d_{CC}$ and $d$ are comparable.
Indeed, a horizontal curve of length $\ell$ starting at the identity
satisfies $|z|\le\ell$ and
$|t|\le\frac12\int |z||\dot z|\le\ell^2/2$. For the upper
comparison, concatenate a horizontal segment with a horizontal
commutator loop producing the remaining central displacement. This
gives $d_{CC}(0,(z,t))\lesssim (|z|+|t|^{1/2}) \lesssim \|(z,t)\|_K$.
These standard homogeneous-group facts also follow from \cite{FoS}.
Choose $C_{\rm met}$ with $C_{\rm met}^{-1}d\le d_{CC}\le C_{\rm met} d$.
The corresponding Hausdorff measures on $\Gamma$ are comparable.
Using $B_d(p,r)\subset B_{CC}(p,C_{\rm met} r)$ and
$d(y,P)\le C_{\rm met} d_{CC}(y,P)$ in \eqref{eq:beta} gives
$\beta_{\Gamma,d}(p,r)^2 \lesssim \beta_{\Gamma,CC}(p,C_{\rm met} r)^2$.

For the cone conventions, the closed homogeneous cone
$\{|x(p)|\leq L\|\pi_W(p)\|_K\}$ intersects the $d_{CC}$ unit sphere
in a compact set disjoint from the two pure $X_1$ directions. On this
compact set $|x(p)|<d_{CC}(0,p)$, since equality for a minimizing
curve forces a straight segment in the $X_1$ direction. Thus
$|x(p)|\leq\lambda d_{CC}(0,p)$ on the cone by homogeneity,
with $0<\lambda<1$ depending only on $n$ and $L$. This is the graph cone condition used in \cite{CLY22}.
The graphs in Definition~\ref{def:iLG} project onto all of $W$.
Rotate $X_1$ to the direction $Y_n$ and apply
\cite[Lemma~3.2(2)--(3)]{CLY22} with this direction and
$\lambda'=(1+\lambda)/2$. Part~(3) gives \eqref{eq:projectionmeasure}.
By part~(2) the projection of a graph ball of radius $r$ lies between
two parameter boxes of comparable radii, each of measure comparable
to $r^s$. This proves the ADR assertion. Finally,
\[
\int_{\Gamma\cap B_d(q,R)}\int_0^R\beta_{\Gamma,d}(p,r)^2
r^{-1}d r\,d\sigma_\Gamma(p)
 \lesssim
 \int_{\Gamma\cap B_{CC}(q,C_{\rm met}R)}
 \int_0^{C_{\rm met}R}\beta_{\Gamma,CC}(p,t)^2
 t^{-1}d t\,d\cH^s_{CC}(p)
 \lesssim R^s
\]
by \cite[Theorem~1.2]{CLY22}. This proves \eqref{eq:sgl}.
\end{proof}

\subsection{Dyadic cubes}

On an $s$-ADR set $E$ we use a dyadic grid $\cD(E)$ as in
\cite{Christ90,HK12},
with a fixed sufficiently small scale ratio $\gamma\in(0,1)$.
We write $\widehat Q$ and
$\operatorname{ch}(Q)$ for the parent and the children of $Q$.
We write $\cD(Q)$ for the descendants of $Q$, including $Q$ itself.
We use the half-open Borel representatives of
\cite[Theorem~2.2]{HK12}. Each point belongs to exactly one cube at
each generation, including points on dyadic boundaries. In particular,
\begin{equation}\label{eq:cor-exact-children}
 Q=\mathop{\dot\bigcup}_{P\in\operatorname{ch}(Q)}P
 \quad \text{ and } \quad
 \sum_{P\in\operatorname{ch}(Q)}\sigma(P)=\sigma(Q).
\end{equation}
We use the Borel representatives in both identities, including when
measuring them with $\omega^X$. Inclusion between dyadic cubes in a
stopping family refers to their ancestor order, with generations
distinguished if two cubes have the same underlying point set.
We choose centers $x_Q\in Q$ and fixed constants $c_d,C_d>0$
such that
\begin{equation}\label{eq:dyadic}
 \begin{gathered}
 E\cap B(x_Q,c_d\ell(Q))\subset Q
 \subset E\cap B(x_Q,C_d\ell(Q)),\\
 \sigma(Q) \simeq \ell(Q)^s,
 \quad \ell(P)=\gamma\ell(Q), \quad P\in\operatorname{ch}(Q).
 \end{gathered}
\end{equation}
Enlarge $C_d$ if necessary so that $C_d\ge1$ and $\diam Q\le C_d\ell(Q)$.
In particular, there is a structural constant $c_{\rm ch}>0$ such that
$\sigma(P)\ge c_{\rm ch}\sigma(Q)$ for every child $P$ of $Q$.
For bounded $E$, choose $k_0$ so that
$\gamma^{k_0+1}<\diam E\le\gamma^{k_0}$. Take $E$ itself as
the unique cube of generation $k_0$, with length $\gamma ^{k_0}$.
Its children are all the cubes of the original grid at generation
$k_0+1$. There are no coarser generations. Increasing $C_d$ by a
fixed factor if needed ensures $\ell(Q)\le C_d\diam E$ for all $Q$.
We may decrease $c_d$ so that $c_d\ell(Q)<\diam E$ on the whole
grid. With this convention the inner ball estimate applies at the
top as well, and $\sigma(E) \simeq \ell(E)^s$ when $E$ is bounded.

The side lengths are powers of $\gamma$, and the centers at a
given scale are separated by a fixed multiple of that scale.
There are constants $\eta>0$ and $C<\infty$ such that
\begin{equation}\label{eq:thin}
 \sigma_E\bigl(\{x\in Q:d(x,E\setminus Q)<t\ell(Q)\}\bigr)
 \leq C t^\eta\sigma_E(Q),\quad 0<t<1.
\end{equation}
For completeness, the small boundary property also follows
directly for these representatives. Fix $Q$, and put
$F_t=\{x\in Q:d(x,E\setminus Q)<t\ell(Q)\}$. Choose
$m$ so large that $(1+C_d)\gamma^m<\min\{1,c_d/2\}$. If a descendant $P$ at depth
$jm$ meets $F_{(1+C_d)\gamma^{(j+1)m}}$, then
\[
 P\subset F_{(1+C_d)\gamma^{jm}} \quad \text{ and } \quad
 B(x_P,c_d\ell(P)/2)\cap E
 \subset P\setminus F_{(1+C_d)\gamma^{(j+1)m}} .
\]
For the first inclusion use the diameter of $P$. For the second use
the inner ball in \eqref{eq:dyadic}. The ball of half the inner
radius has measure at least $c\sigma(P)$ by ADR. Summing over these
cubes gives
\[
 \sigma(F_{(1+C_d)\gamma^{(j+1)m}})
 \le(1-c)\,\sigma(F_{(1+C_d)\gamma^{jm}}).
\]
Iteration proves \eqref{eq:thin}, with
$\eta=\log(1-c)/(m\log\gamma)>0$. The same estimate on the
neighboring cubes gives an estimate on both sides of the boundary.

Write $\cD_F=\cD(F)$ for the grid on any of the ADR sets
under consideration. For $R\in\cD_F$ and $0<h<\ell(R)$, put
\[
 \partial_h R=\{x\in F:\dist(x,R)<h,
                         \ \dist(x,F\setminus R)<h\}.
\]
Then, with uniform $\alpha>0$,
\begin{equation}\label{eq:app-two-sided-strip}
 \sigma_F(\partial_h R)
       \leq C\bigl(h/\ell(R)\bigr)^\alpha\sigma_F(R).
\end{equation}
Here and below a fixed enlargement of $h$ only changes $C$.
For the part inside $R$, this is the dyadic small-boundary estimate.
For the part outside $R$, cover the $\ell(R)$-neighborhood of $R$ by
the bounded number of cubes $R'$ of the same generation that meet it.
If $x\in R'\setminus R$ and $\dist(x,R)<h$, then
$\dist(x,F\setminus R')<h$. Applying the interior estimate to these
$R'$ proves \eqref{eq:app-two-sided-strip}.  For $h$ comparable to
$\ell(R)$ the assertion follows directly from ADR.

\subsection{Whitney balls}

Whitney partitions and their cutoff estimates are used throughout
\cite{HMM16,HMM24}. We include the homogeneous-group construction to
specify the derivative bounds required here.

\begin{lemma}\label{lem:whitney}
Fix a sufficiently small $\tau>0$. For $V=\Hn\setminus E$ there are
centers $p_I\in V$, numbers $d_I=\delta_E(p_I)$, balls
$I=B(p_I,\tau d_I)$, and a smooth partition of unity
$\{\eta_I\}_{I\in\W}$ on $V$, with the following properties.
The core balls $B(p_I,c\tau d_I)$ are pairwise disjoint,
$\supp\eta_I\subset I^*=B(p_I,C_0\tau d_I)$, and
\begin{equation}\label{eq:whitneyderiv}
 \sum_I\eta_I=1,\quad 0\leq\eta_I\leq1,\quad
 |\nH\eta_I|\leq C_\tau d_I^{-1},\quad
 |E_kE_j\eta_I|\leq C_\tau d_I^{-2}.
\end{equation}
The family $I^*$ has bounded overlap, and intersecting supports have
comparable $d_I$. The family $B(p_I,a d_I)$ has bounded overlap for any
fixed $0<a<1$, with a bound depending on $n,a,\tau$.
\end{lemma}

\begin{proof}
Choose a maximal disjoint family of balls
$B(p_I,\tau d_I/8)$, $d_I=\delta_E(p_I)$. If the analogous
ball centered at $p\in V$ meets one of them, then
\[
 |d_I-\delta_E(p)|\le d(p_I,p)<\tfrac{\tau}{8}
       (d_I+\delta_E(p)).
\]
It follows that $p\in I$ for $\tau<1/4$. Thus the balls $I$ cover
$V$, even when the distances to $E$ are unbounded.
Take a smooth function $\psi$, equal to one on $B(0,1)$, with
$0\le\psi\le1$ and support in $B(0,2)$. Set
\[
 \psi_I(p)=\psi(\delta_{1/(\tau d_I)}(p_I^{-1}p)) \quad \text{ and } \quad
 \eta_I=\psi_I\Big/\sum_J\psi_J .
\]
We may take $C_0=2$.
If $p\in B(p_I,a d_I)$, then
$(1-a)d_I\leq\delta_E(p)\leq(1+a)d_I$. Thus all core balls for
these indices lie in $B(p,C_a\delta_E(p))$ and have radius at least
$c_a\tau\delta_E(p)$. Volume comparison gives the overlap bound,
and the same argument gives local finiteness. In particular
$1\le\sum_J\psi_J\le C_\tau$. Differentiating the quotient, using
$|E_j\psi_I|\lesssim(\tau d_I)^{-1}$ and
$|E_kE_j\psi_I|\lesssim(\tau d_I)^{-2}$, proves
\eqref{eq:whitneyderiv}.
\end{proof}

We call two Whitney indices neighbors when their supports intersect.
The estimates also hold if neighbors are defined by intersection
of the enlarged balls $B(p_I,a d_I)$ for any fixed $0<a<1$.
In fact, intersection implies
$(1-a)d_I\le(1+a)d_J$ and the reverse inequality with $I,J$
interchanged. The disjoint core balls then bound the number of
such neighbors by $C_{a,\tau}$. For $d_I<\diam E$ we
may take a cube $Q_I\in\cD(E)$ with $d_I\le\ell(Q_I)<d_I/\gamma$
so that
\begin{equation}\label{eq:association}
 \ell(Q_I)\simeq d_I \quad \text{ and } \quad \dist(p_I,Q_I)\lesssim d_I.
\end{equation}
This is done by choosing a nearest boundary point and the cube containing
it at the indicated generation. At each generation, only a bounded
number of Whitney indices can have the same associated cube, by
disjointness of the core balls. Neighboring indices for which both cubes are defined satisfy
\begin{equation}\label{eq:neighborcubes}
 \ell(Q_I) \simeq \ell(Q_J) \quad \text{ and } \quad
 \dist(Q_I,Q_J) \lesssim \ell(Q_I).
\end{equation}

\begin{lemma}\label{geom:lem:volume}
For each fixed $C\ge1$ and $s$-ADR set $E$ one has
\begin{equation}\label{eq:tubular}
 |\{p\in B(q,CR):\delta_E(p)<t\}|
 \leq C' tR^s, \quad q\in E,\ 0<t\leq R.
\end{equation}
\end{lemma}

\begin{proof}
For $t<\diam E$, choose a maximal $t$-separated collection on
$E\cap B(q,(C+2)R)$. The lower ADR estimate and disjoint balls on $E$
give at most $C(R/t)^s$ centers. Ambient balls of radius $3t$ cover the
tube and have volume $C t^D$. If $E$ is bounded and $t\geq\diam E$,
one ambient ball of radius $C t$ suffices, and $t^D\leq tR^s$.
\end{proof}

\subsection{Potential theory}

Let $\Omega$ be an open set with boundary $E$. The fundamental solution
of $-\Delta_H$ is
\[
 \mathcal G(X)=c_n\|X\|_K^{2-D}.
\]
We use the interior Harnack inequality, local boundedness, and
interior derivative estimates for $\Delta_H$ in the form obtained
by translation and dilation from a fixed ball \cite{BLU07}.
In particular, for $u$ harmonic on $2B$ and any constant $a$,
\[
 \sup_B |u-a|+r(B)\sup_B|\nH u|
 \lesssim \bigg( \fint_{2B}|u-a|^2\,dp \bigg)^{1/2}.
\]

We shall need the horizontal Poincar\'e inequality both for $m=2$
and for $m=1$ \cite{Jer86,HKo}. With a fixed $\Lambda>2$,
\begin{equation}\label{eq:cor-poincare}
 \fint_B |v-v_B|^m\,dp
 \lesssim r(B)^m\fint_{\Lambda B}|\nH v|^m\,dp,
\end{equation}
where $v_B=\fint_Bv\,dp$. Here is a direct verification for the balls used in this paper.
Write $r=r(B)$ and take $h\in B(0,2r)$. Join $0$ to $h$ by a
unit-speed horizontal curve $\gamma$ of length $\ell \lesssim r$.
All the translates $p\gamma$, $p\in B$, are contained in
$\Lambda B$ for a fixed sufficiently large $\Lambda$. For smooth
$v$, integration along the curve and right invariance of Haar
measure give
\[
 \int_{B\cap Bh^{-1}}|v(ph)-v(p)|^m\,dp
 \le \ell^{m-1}\int_0^\ell\int_B|\nH v(p\gamma(t))|^m\,dp\,dt
 \lesssim (r)^m\int_{\Lambda B}|\nH v|^m\,dp .
\]
Writing the second endpoint as $ph$, Jensen's inequality gives
\[
 \fint_B|v-v_B|^m\,dp
 \le\frac{1}{|B|^2}
 \int_{B(0,2r)}\int_{B\cap Bh^{-1}}|v(ph)-v(p)|^m\,dp\,dh
 \lesssim r^m\fint_{\Lambda B}|\nH v|^m\,dp .
\]
For $v\in W^{1,m}_{H,\mathrm{loc}}(\Omega)$ and
$\Lambda B\Subset\Omega$, multiply $v$ by a cutoff equal to one
near $\overline{\Lambda B}$ and convolve on the left with a
smooth approximate identity. The functions and their horizontal
derivatives converge in $L^m(\Lambda B)$ since left convolution
commutes with the left-invariant derivatives. This proves
\eqref{eq:cor-poincare}, including the endpoint $m=1$.

\medskip
\noindent\textit{Harmonic measure.}
Let $Z_t$ be the horizontal diffusion with generator $\Delta_H$,
and let $\tau_V=\inf\{t>0:Z_t\notin V\}$ for an open set $V$.
Its law started at $X$ is the left translate by $X$ of the law
started at the identity. In the latter case
\[
 Z_t=(B_t,A_t),\quad A_t=\tfrac12\int_0^t\omega(B_s,dB_s),
\]
where $B_t$ is Brownian motion with generator $\Delta_z$.
It\^o's formula and \eqref{eq:fields} give the asserted generator.
We take minimal harmonic measure, so that, for $X\in\Omega$,
\[
 \omega_\Omega^X(F)=
 \mathbb P_X\{\tau_\Omega<\infty,\ Z_{\tau_\Omega}\in F\},
 \quad F\subset E\ \text{Borel}.
\]
A path starting at $X$ stays in the component of $X$ up to its
exit. In particular,
\begin{equation}\label{eq:cor-subprobability}
 0\le\omega_\Omega^X(E)\le1 .
\end{equation}
For bounded $V$ the exit time has finite mean, by comparison with
the exit time of the horizontal Brownian projection from a Euclidean
ball. The strong Markov property gives the usual composition law on
stopping first at $\tau_V$ for $V\Subset\Omega$.

We recall why $u(X)=\int_E f\,d\omega_\Omega^X$ is harmonic for
bounded Borel $f$, even when $\partial\Omega$ is irregular.
Extend $u$ by zero off $\Omega$, and denote by $P_t$ the whole-group
heat semigroup. For $K\Subset\Omega$ the Markov property gives
\[
 \sup_K|P_tu-u|\le 2\|f\|_\infty
        \sup_{X\in K}\mathbb P_X(\tau_\Omega\le t)=O_K(t^2).
\]
Indeed, for $d_K=\dist(K,\Hn\setminus\Omega)>0$, the maximal
inequality for martingales and It\^o's isometry give
\[
 \sup_{X\in K}\mathbb P_X(\tau_\Omega\le t)
 \le d_K^{-4}\mathbb E_0\sup_{s\le t}(|B_s|^4+16|A_s|^2)
 \lesssim d_K^{-4}\left(t^2+\int_0^t\mathbb E_0|B_s|^2\,ds\right)
 \lesssim d_K^{-4}t^2.
\]
For $\psi\in \mathscr{C}_c^\infty(\Omega)$, symmetry and the heat equation give
\begin{align*}
\int u\,\Delta_H\psi\,dp
& = \lim_{t \to 0^+}\int \psi (P_tu-u) t^{-1}\,dp=0,
\\
(P_t\psi-\psi) t^{-1} 
& = t^{-1}\int_0^t P_s\Delta_H\psi\,ds \longrightarrow\Delta_H\psi\quad\text{in }L^1.
\end{align*}
Hypoellipticity gives a smooth representative. Since $P_tu$ is
continuous for $t>0$, the local uniform limit identifies this
representative with the pointwise formula above. For the heat
kernel and the harmonic-space formulation see \cite{FoS,BLU07}.

\medskip
\noindent\textit{Green functions.}
For an open set $V$ we use the Green function given by the
occupation density of $Z_t$ before $\tau_V$. We verify that this
is the minimal nonnegative Green function, normalized by
$-\Delta_HG_V(X,\cdot)=\delta_X$ in $V$, and that
\begin{equation}\label{eq:app-green-basic}
 0\le G_V(X,Y)\le G_{D_0}(X,Y)
       \le c_n d(X,Y)^{2-D},
 \quad X,Y\in V\subset D_0,\quad X\ne Y.
\end{equation}
We give the occupation formula, including the case of an unbounded
open set. Take a nonnegative
$\psi\in \mathscr{C}_c^\infty(\Hn)$ and put
$F(X)=\int\mathcal G(Y^{-1}X)\psi(Y)\,dY$.
Then $-\Delta_H F=\psi$ and $F$ is smooth, bounded, and tends to zero
at infinity. Dynkin's formula up to $t\wedge\tau_V$ gives, on letting
$t\to\infty$,
\begin{equation}\label{eq:occupation}
 \mathbb E_X\int_0^{\tau_V}\psi(Z_s)\,ds
 = F(X)-\int_{\partial V}F\,d\omega_V^X
 = \int_V G_V(X,Y)\psi(Y)\,dY .
\end{equation}
For the first equality, localize Dynkin's formula on large balls
and then let their radii tend to infinity. For fixed $t$ this is
justified by boundedness of $F$ and $\psi$. As $t\to\infty$ the
term on $\{\tau_V>t\}$ tends to zero, since
$\mathbb E_X|F(Z_t)|\to0$ by the horizontal Gaussian bound and
decay of $F$ at infinity. The integral of $\psi$ converges by
monotonicity. For the second equality, Fubini identifies the
occupation density on $V$, for $Y\ne X$, as
\[
 G_V(X,Y)=\mathcal G(Y^{-1}X)
       -\int_{\partial V}\mathcal G(Y^{-1}Z)\,d\omega_V^X(Z).
\]
Indeed both potentials are locally integrable, and the occupation
measure is supported on $V$ in the sense that it assigns no mass
to $\Hn\setminus V$. This formula gives the required distributional
Laplacian in $V$ and a smooth representative off $X$. Path continuity
makes it zero on components other than the one containing $X$.
Monotonicity of occupation times yields \eqref{eq:app-green-basic},
first almost everywhere and then by continuity off the pole. The
equality between the first and last terms of \eqref{eq:occupation}
extends to nonnegative Borel functions by equality of measures.

If $V_j\Subset V_{j+1}$ exhaust $V$, path continuity gives
$\tau_{V_j}\uparrow\tau_V$. By \eqref{eq:occupation} we have
$G_{V_j}(X,\cdot)\uparrow G_V(X,\cdot)$ a.e.,
extending the kernels by zero outside $V_j$. On each ball compactly
contained in $V\setminus\{X\}$ these functions are eventually
harmonic and locally uniformly bounded by \eqref{eq:app-green-basic}.
Interior convergence gives the identity everywhere off $X$.

We shall also use symmetry of $G_V$. Here is a justification
which requires no regularity of $\partial V$. For a compact
exhaustion $K_j\subset\operatorname{int}K_{j+1}$ of $V$ and $t>0$,
continuity of the paths gives
\[
 \{\tau_V>t\}
 =\bigcup_j\bigcap_{m\ge1}
    \bigcap_{k=0}^{2^m}\{Z_{kt/2^m}\in K_j\}.
\]
For fixed $j,m$ the operator obtained by imposing the innermost
conditions is
$(\one_{K_j}P_{t/2^m}\one_{K_j})^{2^m}$, which is self-adjoint
on $L^2(dp)$. Test against two nonnegative compactly supported
bounded functions on $V$ and let $m\to\infty$ and then $j\to\infty$.
This proves symmetry of the killed semigroup. Integrating in $t$
gives $G_V(X,Y)=G_V(Y,X)$ for almost every pair.
The representation above is continuous in $Y$ away from $X$.
For fixed $Y$, its integral term is harmonic in $X$, since the
boundary data $Z\mapsto\mathcal G(Y^{-1}Z)$ are bounded on
$\partial V$. Separate continuity and Fubini therefore give the
identity for every $X\ne Y$ in $V$.

Finally suppose $K\ge0$ and $-\Delta_H K=\delta_X$ in $V$.
Then $H=\mathcal G(X^{-1}\cdot)-K$ is harmonic across $X$ by
hypoellipticity. For $j$ large enough that $X,Y\in V_j$, stop $H$
on leaving $V_j$. Since $H\le\mathcal G(X^{-1}\cdot)$ on
$\partial V_j$, the representation above gives
\[
 K(Y)\ge\mathcal G(X^{-1}Y)
      -\int_{\partial V_j}\mathcal G(X^{-1}Z)\,d\omega_{V_j}^Y(Z)
 =G_{V_j}(Y,X).
\]
Here the stopping identity follows directly from Dynkin's formula,
since $H$ is smooth near $\overline V_j$ and $\tau_{V_j}$ is finite
almost surely. Letting $j\to\infty$ and using symmetry proves
minimality.

\subsection{Interior oscillation}

Let $u$ be a bounded real harmonic function on $\Hn\setminus E$.
If $V\Subset\Hn\setminus E$ is any bounded open set containing
$X$, the exit distribution of the horizontal diffusion gives,
for every real $a$,
\begin{equation}\label{eq:app-green-identity}
 \int_{\partial V}|u-a|^2\, d\omega_V^X-|u(X)-a|^2
 =2\int_V |\nH u(Y)|^2G_V(X,Y)\, d Y.
\end{equation}
Write $\zeta=\tau_V$. Since $u$ is smooth
near $\overline V$ and $\Delta_H|u-a|^2=2|\nH u|^2$, Dynkin's
formula gives
\[
 \mathbb E_X|u(Z_{\zeta\wedge N})-a|^2-|u(X)-a|^2
 =2\mathbb E_X\int_0^{\zeta\wedge N}|\nH u(Z_s)|^2\,ds .
\]
Let $N\to\infty$, using dominated convergence on the left and
monotone convergence and \eqref{eq:occupation} on the right.
This proves \eqref{eq:app-green-identity}. The same argument applied to $H$ in place of $|u-a|^2$
gives
\[
 H(X)=\int_{\partial V}H\,d\omega_V^X
\]
for $H$ harmonic in a neighborhood of $\overline V$. This last
identity also holds for bounded $H$ harmonic in $V$ and continuous
on $\overline V$, by stopping on an interior exhaustion and passing
to the limit.

Finally, interior estimates and horizontal Poincar\'e yield
\begin{equation}\label{eq:app-interior-oscillation}
 (\operatorname{osc}_Uu)^2 r^{D-1}
 \lesssim \int_{\widetilde U}|\nH u|^2\delta_E\, d p
\end{equation}
whenever $U$ is the union of a connected chain of a uniformly bounded
number of interior balls $B$ of radii comparable to $r$, the
dilates $2\Lambda B$ are contained
in $\widetilde U\Subset\Hn\setminus E$, and
$\delta_E \simeq r$ there. For each smaller ball $B$ in the chain,
interior local boundedness and the Poincar\'e inequality give
\[
  (\operatorname{osc}_{B}u)^2
  \lesssim \fint_{2B}|u-u_{2B}|^2
  \lesssim r^{2-D}\int_{2\Lambda B}|\nH u|^2\,dp
\]
with $2\Lambda B\subset\widetilde U$. Consecutive balls intersect
and their number is bounded. Summing the oscillations, squaring and
using $r^{D-1}r^{2-D}=r\lesssim\delta_E$ on $\widetilde U$ gives
\eqref{eq:app-interior-oscillation}. The requisite Poincar\'e and
interior estimates are \cite{Jer86,BLU07}. We also use
$|\nH u(X)|\lesssim \|u\|_\infty/\delta_E(X)$, obtained by
scaling the interior derivative estimate on a ball of radius
comparable to $\delta_E(X)$.

\subsection{Boundary decay and interior poles}

Suppose now that $E=\partial\Omega$ is $s$-ADR and has positive
diameter. In the boundary decay estimate the constants depend only on
$n$ and the ADR constant.

\begin{lemma}
\label{lem:cor-boundary-decay}
There are structural $M_0>2$, $c_0>0$, $C<\infty$ and
$\alpha>0$ as follows. For $q\in E$, $0<r<\diam E$, and
$X\in\Omega\cap B(q,r)$, the probability of exiting
$\Omega\cap B(q,M_0r)$ through $E\cap B(q,M_0r)$ is at
least $c_0$. Consequently,
\begin{equation}\label{eq:cor-boundary-decay}
 1-\omega_\Omega^X(E\cap B(q,R))
 \le\mathbb P_X(\tau_{B(q,R)}\le\tau_\Omega)
 \le C\left(d(X,q) R^{-1}\right)^\alpha
\end{equation}
for $0<R<\diam E$ and $X\in\Omega\cap B(q,R)$.
In particular, finite boundary points are regular for bounded continuous
Dirichlet data. No boundary Harnack principle or global chain
condition is used.
\end{lemma}

\begin{proof}
Put $\mu_{q,r}=\sigma|_{E\cap\overline B(q,r)}$ and
$V_{q,r}(X)=r^{-1}\int\mathcal G(Z^{-1}X)\,d\mu_{q,r}(Z)$.
ADR and $s=D-1$ give
\begin{equation}\label{eq:cor-potential-bounds}
 0\le V_{q,r}\le C_1\quad\hbox{on }\Hn \quad \text{ and } \quad
 V_{q,r}\ge c_1>0\quad\hbox{on }B(q,r).
\end{equation}
In fact, if $d(X,\supp\mu_{q,r})\ge r$, the potential is bounded
by $C r^{-1}r^{2-D}r^s=C$. Otherwise the support is contained
in $B(X,3r)$, and the upper growth bound for arbitrary centers gives
\[
 \int\mathcal G(Z^{-1}X)\,d\mu_{q,r}(Z)
 \lesssim\sum_{k\ge0}(2^{-k}r)^{2-D}
             \sigma(B(X,3\cdot 2^{-k}r))
 \lesssim \sum_{k\ge0}2^{-k}r\lesssim r.
\]
The lower bound uses $d(X,Z)\le2r$ and
$\mu_{q,r}(E)\ge cr^s$.

The same argument gives the uniform estimate
$\int_{d(X,Z)<h}\mathcal G(Z^{-1}X)\,d\mu_{q,r}(Z)\lesssim h$.
Split into this neighborhood and its complement to obtain
continuity of $V_{q,r}$ everywhere. It is harmonic away from
the compact source. On $\partial B(q,Mr)$ it is at most
$C_2(M-1)^{2-D}$. Fix $M_0$ so large that this is at most
$c_1/2$. Optional stopping for this continuous bounded harmonic
function in $\Omega\cap B(q,M_0r)$ gives
\[
 c_1\le C_1\,\mathbb P_X
 \{\text{exit through }E\cap B(q,M_0r)\}+c_1/2.
\]
This proves the hitting estimate with $c_0=c_1/(2C_1)$.
The potential is continuous at every possible exit point, so the
argument does not require boundary regularity.

Let $H_R(X)=\mathbb P_X(\tau_{B(q,R)}\le\tau_\Omega)$,
with $\tau_V$ as above. An eventual exit outside $E\cap B(q,R)$,
or escape without a finite exit, requires this event. Thus
$1-\omega_\Omega^X(E\cap B(q,R))\le H_R(X)$.
Put $L=2M_0$. For $Lt<R$ and $X\in B(q,t)\cap\Omega$ stop
at $\tau=\tau_{B(q,M_0t)}$. In order to reach the outer sphere
of radius $R$ before or at $\tau_\Omega$, one must have
$\tau<\tau_\Omega$. In particular an exit at the intersection
of $E$ with the intermediate sphere contributes nothing. The
strong Markov property and the hitting estimate give
\[
 H_R(X)=\mathbb E_X[\one_{\{\tau<\tau_\Omega\}}H_R(Z_\tau)]
 \le(1-c_0)\sup_{\Omega\cap B(q,Lt)}H_R .
\]
Start with $t=2d(X,q)$ and iterate while $Lt<R$. The bound
$H_R\le1$ at the last step yields \eqref{eq:cor-boundary-decay}
with $\alpha=-\log(1-c_0)/\log L$. If $2Ld(X,q)\ge R$, the
same estimate holds by increasing $C$.
The estimate forces exit
distributions near $q$ to concentrate in every neighborhood of
$q$, and their total finite mass to tend to one. This also
proves regularity for bounded continuous data in unbounded
components. In fact, for each fixed $r$ with $0<r<\diam E$,
\[
 \bigg| \int_E f\,d\omega_\Omega^X-f(q) \bigg|
 \le \sup_{E\cap B(q,r)}|f-f(q)|
      +2\|f\|_\infty\big(1-\omega_\Omega^X(E\cap B(q,r))\big).
\]
First let $X\to q$ and then $r\downarrow0$.
\end{proof}

\begin{remark}\label{rem:capacity}
Boundary decay was proved directly from ADR. The argument also
gives capacity density. Indeed, $\mu_{q,r}/(C_1r)$ has potential at
most one and mass at least $cr^{s-1}=cr^{D-2}$. Thus the
kernel capacity of $E\cap\overline B(q,r)$ is at least
$cr^{D-2}$ under the potential definition of capacity
\cite{BLU07}.
\end{remark}

\begin{lemma}
\label{lem:cor-shallow}
Assume that $\Omega$ satisfies the interior corkscrew condition.
Suppose the Borel cube $Q$ contains
$E\cap B(x_Q,c_d\ell(Q))$ pointwise, and, for bounded $E$,
$\ell(Q)\le C_d\diam E$, with fixed $C_d$.
For every sufficiently small fixed $\eta>0$ there is
$p_Q\in\Omega\cap B(x_Q,\eta\ell(Q))$ such that
\[
 c\eta\ell(Q)\le\delta(p_Q)\le\eta\ell(Q) \quad \text{ and } \quad
 \omega_\Omega^{p_Q}(Q)\ge1-C\eta^\alpha.
\]
For fixed $\eta$ the poles are independent of the density
stopping rules used below.
\end{lemma}

\begin{proof}
Use the corkscrew in $B(x_Q,\eta\ell(Q))$, reducing $\eta$
so that this radius is below $\diam E$ if necessary.
This gives the distance bounds. Apply
Lemma~\ref{lem:cor-boundary-decay} with
\[
 R_Q=\min\{c_d\ell(Q)/2,\diam E/4\},
\]
omitting the second term when $E$ is unbounded. The scale restriction ensures
$R_Q \simeq \ell(Q)$, so we may arrange $d(p_Q,x_Q)<R_Q/2$.
Since $E\cap B(x_Q,R_Q)\subset Q$, we have
\[
 1-\omega_\Omega^{p_Q}(Q)
 \lesssim \big(d(p_Q,x_Q)/R_Q\big)^\alpha
 \lesssim \eta^\alpha .
\]
A closest point to $p_Q$ lies in
$E\cap B(x_Q,2\eta\ell(Q))\subset Q$ after decreasing $\eta$
again.
\end{proof}

\subsection{Bilateral approximation}
\label{geom:prelim}
In this subsection $\cD=\cD(E)$ is the grid
in \eqref{eq:dyadic} and $\sigma=\sigma_E$. We first record how
Carleson packing behaves under fixed changes of scale and location.

\begin{lemma}\label{geom:lem:transfer}
Suppose $\mathcal B$ is Carleson. For fixed $k\in\mathbb Z$ and
$L<\infty$, the cubes $Q$ having a witness $T\in\mathcal B$ with
\[
 \ell(T)=\gamma^k\ell(Q) \quad \text{ and } \quad
 d(x_T,x_Q)\le L\max\{\ell(T),\ell(Q)\}
\]
form a Carleson family with constant at most
$C_{k,L}(1+C_{\mathcal B})$.
\end{lemma}
\begin{proof}
We use the fixed-scale neighbor argument of
\cite[Part~I, Lemma~3.27]{DS93}. Choose one witness $T(Q)$.
Separation of dyadic centers and ambient doubling give
\[
 \#\{Q:T(Q)=T\}\le N_{k,L}
 \quad \text{ and } \quad
 \sigma(Q)\lesssim \gamma^{-ks}\sigma(T(Q)).
\]
Fix a root $R$. Witnesses of scale at most $\ell(R)$ have
ancestors at the generation of $R$ in a bounded family
$\mathcal R$ of neighbors, with
$\sum_{R'\in\mathcal R}\sigma(R')\le C_{k,L}\sigma(R)$.
Witnesses of larger scale are possible only in the first
$\max(0,-k)$ generations below $R$. Consequently
\[
 \sum_{Q\subset R:\,Q\text{ has a witness}}\sigma(Q)
 \le C_{k,L}\sum_{R'\in\mathcal R}
       \sum_{T\subset R',\ T\in\mathcal B}\sigma(T)
       +\max(0,-k)\sigma(R)
 \le C'_{k,L}(1+C_{\mathcal B})\sigma(R).
\]
Only available ancestors are used. In the bounded case, any
specified finite collection of top generations is itself Carleson.
\end{proof}

\subsubsection{A dyadic formulation of BWGL}
The bilateral numbers in Definition~\ref{def:BWGL} are measurable.
Indeed, the two suprema are jointly lower semicontinuous in $(x,r)$
and the plane parameters. The balls are open, and each point of a
limiting plane is a limit of points on the approximating planes.
For $x\in E$ a plane through $x$ gives a sum at most $2r$, so we
may restrict the infimum to planes with $d(x,P)\le3r$. Their
parameters lie locally in a fixed compact set. Passing to a
convergent subsequence of nearly minimizing planes now gives lower
semicontinuity of $b\beta_{v,E}$.

\begin{lemma}\label{geom:lem:dyadicbw}
For each fixed $M>C_d+2$, $\BWGL$ is equivalent
to the Carleson property of
\[
 \{Q\in\cD:b\beta_{v,E}(x_Q,M\ell(Q))>\tau\},
 \quad \forall \tau>0.
\]
\end{lemma}
\begin{proof}
Write $d_E=\diam E$, possibly $+\infty$. When $d_E<\infty$, the BWGL bound
extends to test radii $R\ge d_E$. Cover $E$ by a bounded
number of balls centered on $E$ of radius $d_E/2$ to handle $0<t<d_E/2$.
For $d_E/2\le t\le R$ use $\sigma(E)\log(2R/d_E)\lesssim R^s$.
For $y\in Q$ and $(M+C_d+1)\ell(Q)\le t\le2(M+C_d+1)\ell(Q)$,
ball inclusion gives
\[
 b\beta_{v,E}(y,t)\ge
M\ell(Q) t^{-1} b\beta_{v,E}(x_Q,M\ell(Q)).
\]
If the cube is above threshold $\tau$, the left side exceeds
$c_M\tau$ at every $(y,t)$ in this product, where
$c_M=M/[2(M+C_d+1)]$. The interval has
$dt/t$-length $\log 2$. These intervals overlap a bounded number of times
across generations, and the cubes in each generation are disjoint.
Summing below a root $S$ and applying $\BWGL$ in a ball
of radius $C_M\ell(S)$ gives the dyadic estimate.

Conversely, for $0<t<d_E$ take the smallest available dyadic
scale $h\ge t/(M-C_d)$. This exists even on the bounded grid, since its
top length is at least $d_E$ in that case. Then $h<t/[\gamma(M-C_d)]$.
For $y\in Q$, $\ell(Q)=h$, one has
\[
 B(y,t)\subset B(x_Q,Mh),\quad
 b\beta_{v,E}(y,t)\le (Mh/t)\,b\beta_{v,E}(x_Q,Mh).
\]
Fix $B(x,R)$, $x\in E$, $0<R<d_E$. For $t\le R$ all contributing
generations have ancestors at the generation chosen for $R$.
Those ancestors that meet
$B(x,R)$ have scale comparable to $R$ and total measure $\lesssim R^s$,
by \eqref{eq:dyadic} and upper regularity. The $t$-interval assigned to
each scale has logarithmic length at most $\log(1/\gamma)$.
The dyadic estimate below these ancestors, at threshold
$\tau\gamma(M-C_d)/M$, bounds the integral over all the assigned
scales by $C_{M,\tau}R^s$. This proves $\BWGL$.
\end{proof}

\subsubsection{Horizontal lines and their projections}
For a horizontal unit vector $v$, write $V_v=\{\exp(tv):t\in\R\}$,
$W_v=v^\perp\times\R$, and $m_v=\cH^s\lfloor W_v$.
Each $p=(z,t)$ belongs to a unique line $wV_v$, $w\in W_v$.
Writing $\xi=\langle z,v\rangle$, its parameter is
\[
 w=\pi_{W_v}(p)=p\exp(-\xi v)
    =\big(z-\xi v,t-\tfrac{\xi}{2}\omega(z,v)\big).
\]
Use the measure on horizontal lines defined by
\begin{equation}\label{geom:eq:lines}
 \int_{\mathcal L}g\,d\mathfrak h
 =\int_{\mathbb S^{2n-1}}\int_{W_v}g(wV_v)\,dm_v(w)\,dv.
\end{equation}
Counting both orientations changes only a dimensional factor.
This agrees, up to that factor, with the convention in
\cite[Section~2.3]{FOR}.

The map $\Phi_{a,v}(w)=\pi_{W_v}(aw)$ preserves $m_v$.
Indeed, in coordinates $w=(u,\theta)$ on $W_v$, it has the
form $(u,\theta)\mapsto(u+u_a,\theta+c_a+\ell_a(u))$ with
$\ell_a$ linear, and thus Jacobian one. Haar measure on $W_v$
is a dimensional multiple of $\cH^s\lfloor W_v$.
This is also the calculation in \cite[Lemma~2.11]{FOR}.
The projection of $B(0,r)$ contains $W_v\cap B(0,r)$ and is
contained in a box $|u|\lesssim r$, $|\theta| \lesssim r^2$.
Consequently
\begin{equation}\label{geom:eq:projectionball}
 m_v(\pi_{W_v}(B(a,r))) \simeq r^s
\end{equation}
uniformly in $a,v,r$, by left translations and unitary rotations.

Write $|V|$ for the Haar volume of a Borel set $V\subset\Hn$. In coordinates
$w=(u,\theta)\in W_v$ the map
$(u,\theta,t)\mapsto w\exp(tv)=(u+tv,\theta+t\omega(u,v)/2)$
has absolute Jacobian one. Consequently, for every Borel set $V$,
\begin{equation}\label{geom:eq:fiber}
 \int_{W_v}\int_{\R}\one_V(w\exp(tv))\,dt\,dm_v(w)=\kappa_n|V|.
\end{equation}

We record a consequence for the cutoffs used below. If $f$ is
$1$-Lipschitz in the Kor\'anyi metric, then
\begin{equation}\label{eq:lip-bound}
 |\nH f|\le1\quad\text{a.e.}
\end{equation}
In fact, by \eqref{geom:eq:horizontal}, $t\mapsto f(w\exp(tv))$
is $1$-Lipschitz for every horizontal unit vector $v$. Integration by
parts in $t$ and \eqref{geom:eq:fiber} show that its line derivative
represents the distributional derivative in direction $v$. Applying
this first to the coordinate directions and then to a countable
dense set of unit vectors gives \eqref{eq:lip-bound}.

\subsubsection{Horizontal width and the area of spheres}
For a closed set $F$, define
\[
 \width_{B(x,t)}(F)=t^{-(s+1)}
 \int_{\mathcal L}\diam(F\cap B(x,t)\cap\ell)\,d\mathfrak h(\ell),
\]
with diameter zero for an empty set or a singleton.

\begin{lemma}\label{geom:lem:width}
If $\lambda$ is a positive Borel measure with $\lambda(B(x,r))\le C_\lambda r^s$ for all ambient balls and $F\subset\Hn$ is
closed, then, with constants depending on $n,C_\lambda$,
\begin{equation}\label{geom:eq:widthcontinuous}
 \int_0^\infty\int_{\Hn}\width_{B(x,t)}(F)\,d\lambda(x)\,
       t^{-1} dt \lesssim \cH^s(F).
\end{equation}
In particular, for each fixed $J>1$,
\begin{equation}\label{geom:eq:widthdyadic}
 \sum_{Q\subset R}\width_{B(x_Q,J\ell(Q))}(F)\sigma(Q)
 \le C_J\cH^s(F).
\end{equation}
\end{lemma}
\begin{proof}
Estimate \eqref{geom:eq:widthcontinuous} is
\cite[Theorem~5.2]{FOR}, applied to the set $F$ and the
separate measure $\lambda$. To obtain the dyadic form, let
$I_Q=[(J+C_d+1)\ell(Q),2(J+C_d+1)\ell(Q)]$.
For $x\in Q$ and $t\in I_Q$,
\[
 B(x_Q,J\ell(Q))\subset B(x,t),\quad
 \width_{B(x_Q,J\ell(Q))}(F)
 \le t^{s+1} (J\ell(Q) )^{-s-1}\width_{B(x,t)}(F).
\]
Integrate over $Q\times I_Q$ and use
$\int_{I_Q}dt/t=\log2$. Since $\ell(Q)$ runs through powers of $\gamma$, a given $t$
belongs to intervals from at most $2+\log 2/|\log\gamma|$
generations. At each generation the cubes are disjoint.
Summing and applying \eqref{geom:eq:widthcontinuous} with $\lambda=\sigma$
proves \eqref{geom:eq:widthdyadic}.
\end{proof}

\begin{lemma}\label{geom:lem:spheres}
For every $a\in\Hn$ and $r>0$,
$\cH^s(\partial B(a,r))\le C_nr^s$.
\end{lemma}
\begin{proof}
For $0<\delta<1$, cover $B(0,4)$ by at most
$C\delta^{-(s+1)}$ balls of radius $\delta$. Each ball can meet
the spheres $\partial B(0,t)$ only for $t$ in an interval of
length at most $2\delta$. Let $g_\delta(t)$ be the sum of
$(2\delta)^s$ over the balls for which these intervals contain $t$.
For $2<t<3$, these balls cover the sphere, and therefore
\[
 \mathcal H^s_{2\delta}(\partial B(0,t))\le g_\delta(t),
 \quad \int_2^3g_\delta(t)\,dt \lesssim 1.
\]
For a sequence $\delta_j\downarrow0$, Fatou's lemma gives
$\int_2^3\liminf_j g_{\delta_j}(t)\,dt \lesssim 1$, whereas the definition
of Hausdorff measure gives
$\cH^s(\partial B(0,t))\le\liminf_jg_{\delta_j}(t)$.
There is thus a $t\in(2,3)$ with sphere measure at most a
dimensional constant. The exact dilation identity
$\cH^s(\partial B(0,t))=t^s\cH^s(\partial B(0,1))$ bounds the unit
sphere. Translate and dilate to obtain the assertion.
\end{proof}

\section{UR implies CME}\label{sec:URCME}

\begin{theorem}\label{thm:URCME}
Let $n \ge 2$ and $E \subset \Hn$ be UR. Then every bounded harmonic function satisfies Carleson measure estimates in every open set $\Omega$ with $\pom = E$. 
\end{theorem}

\subsection{Reductions}
The natural weight for the energy integral is the distance to $E$.
Integrating by parts pairs the gradient of this weight with
$u\nH u$. To estimate that term we replace the distance by a
comparable smooth function $H$ and split $\nH H$ into two fields.
A weighted square integral controls one of the fields, so we can
apply Cauchy--Schwarz and absorb part of the energy integral.
The other field has integrable horizontal divergence. Pairing it
with $\frac12\nH(u^2)$ allows us to integrate by parts once more.
This suggests the following condition on $E$.

\begin{definition}\label{def:cal}
An $s$-ADR set $E$ has $\Cal(K)$ if, for every $q\in E$ and $R>0$, on
$U=B(q,4R)\setminus E$ there are smooth functions $H>0$, $g$ and smooth
horizontal vector fields $N,B$ such that
\begin{align}
&K^{-1}\delta_E\leq H\leq K\delta_E,
\quad |\nH H|+|N| \leq K,\label{eq:calpoint}
\\\label{eq:calid}
&\nH H=N+B,\quad \dH N=g,
\\\label{eq:calint}
&\int_U \Big( |B|^2 H^{-1} +|g| \Big) \, d p \leq K R^s.
\end{align}
We allow the functions and fields to depend on $q$ and $R$ and
require smoothness only on $U$. Divergence is computed in the frame
\eqref{eq:fields}.
\end{definition}

We first establish the condition for graphs. We then show that it
passes to sets having big pieces of such models. The error $g$ in
\eqref{eq:calid} enters only in this second step, when derivatives
fall on the partition of unity.

\begin{proposition}\label{prop:graph}
Every graph in $\iLG(L)$ has $\Cal(K)$ with $K=K(n,L)$ when $n\geq2$.
Its data can be chosen globally on the complement, with $g=0$.
\end{proposition}

\begin{proposition}\label{prop:transfer}
Let $\mathcal A$ be a family of $s$-ADR sets with common ADR
constant $A_*$, each satisfying $\Cal(K_*)$. If $E$ is $s$-ADR
with constant $A$ and $E\in\BP(\mathcal A;\theta)$, then $E$ has
$\Cal(K)$, where $K$ depends only on $n,A,A_*,K_*,\theta$.
\end{proposition}

\begin{proposition}\label{prop:energy}
If $E$ is $s$-ADR with constant $A$ and has $\Cal(K)$, then CME holds in every
open set $\Omega$ with $\partial\Omega=E$.
\end{proposition}

\begin{proof}[Proof of Theorem~\ref{thm:URCME} assuming the propositions]
By Lemma~\ref{lem:inputs} and Proposition~\ref{prop:graph} the graphs
in $\iLG(L)$ have uniform ADR and $\Cal$ constants.
We apply Proposition~\ref{prop:transfer} twice. In the notation of
Section~\ref{sec:intro}, the first application, with $A_1,\theta_1$,
gives $\Cal$ uniformly on $\mathcal A_1$. The second, with
$A_0,\theta_2$, gives $\Cal$ on $E$. Here it matters that the
transfer preserves the full condition
\eqref{eq:calpoint}--\eqref{eq:calint}, including the bound on $g$.
Proposition~\ref{prop:energy} now gives CME.
\end{proof}

\subsection{A regularized height with square-integrable defects}
Fix $\Gamma\in\iLG(L)$ in the direction $X_1$, and let
$\Omega^+=\{(x,w):x>\varphi(w)\}$. Put $\delta=\delta_\Gamma$.
The height measured along the $X_1$-fibers is comparable to
$\delta$ and has derivative one in the $X_1$ direction. We shall
smooth this height by fitting affine functions to the graph.
The error in the $X_1$ derivative will be controlled by the same
square integral as the horizontal Hessian. Throughout the construction
$C_L$ and $c_L$ may also depend on $n$.

\begin{lemma}\label{lem:height}
There exists $h \in \mathscr{C}^{\infty}(\Omega^+)$ such that
\begin{align}
\label{eq:heightpoint}
h\simeq\delta,\quad
|\nH h|+\delta|\nH^2h|&\lesssim 1,\quad \text{ and}
\\
\label{eq:heightenergy}
\int_{\Omega^+\cap B(q,R)} \left( |E_0h-1|^2 \delta^{-1}
+ \delta|\nH^2h|^2\right)\, d p
& \lesssim R^s,
\end{align}
where $q\in\Gamma$ and $R>0$.
\end{lemma}

\begin{proof}
\emph{Step 1. Heights and footpoints.}
In the adapted coordinates, write $p=(x,w)$ for $w\exp(xX_1)$.
Left translations preserve the graph convention. Indeed, if
$q=(a,b,c,d)$ in the coordinates of \eqref{eq:adaptedlaw}, then
\[
 \pi_W(q^{-1}p)
 =\bigl(0,y-b,v-c,\vartheta-d+ab-ay-\tfrac12\omega(c,v)\bigr).
\]
This is an affine bijection in $w=(y,v,\vartheta)$ independent of
$x$, and the new $x$ coordinate is $x-a$. By continuity of
$\varphi$, both $\Omega^+$ and
$\Omega^-=\{(x,w):x<\varphi(w)\}$ are open.

For $p=(x,w)\in\Omega^+$, define
\[
 r(p)=x-\varphi(w) \quad \text{ and } \quad q(p)=p\exp(-r(p)X_1)\in\Gamma.
\]
Then
\begin{equation}\label{eq:fiberheight}
 c_Lr(p)\leq\delta(p)\leq r(p).
\end{equation}
The upper bound follows by using $q(p)$. To prove the lower bound,
left translate $q(p)$ to the identity and write a point of
$B(p,\varepsilon r(p))$ as $\exp(r(p)X_1)a$ with
$\|a\|_K<\varepsilon r(p)$. Its $x$ coordinate is at least
$(1-C\varepsilon)r(p)$, while \eqref{eq:adaptedlaw} gives
\[
 \|\pi_W(\exp(r(p)X_1)a)\|_K
 \lesssim (\varepsilon+\sqrt\varepsilon)r(p).
\]
For $\varepsilon=c_L$ small enough this violates \eqref{eq:cone}.
The ball therefore contains no point of $\Gamma$, proving the claim.

We also need to compare the footpoints of nearby points. If
$p,p'\in\Omega^+$, $d_0=\delta(p)$ and
$d(p,p')\le\varepsilon d_0$ with $0<\varepsilon<1$, then
\begin{equation}\label{eq:footpoint}
 d(q(p),q(p'))\leq C_L\sqrt\varepsilon\,d_0 .
\end{equation}
In fact, writing $a=p^{-1}p'=(\xi,\zeta,v_a,\vartheta_a)$, we have
\begin{align*}
 q(p)^{-1}q(p')&=\exp(r(p)X_1)a\exp(-r(p')X_1),\\
 \pi_W(q(p)^{-1}q(p'))&=(0,\zeta,v_a,\vartheta_a+r(p)\zeta).
\end{align*}
Since $\|a\|_K\le\varepsilon d_0$, the horizontal entries are
$O(\varepsilon d_0)$ and $|\vartheta_a|\lesssim\varepsilon^2d_0^2$.
In particular, \eqref{eq:fiberheight} yields
\[
 |\vartheta_a+r(p)\zeta|\lesssim_L
      (\varepsilon^2+\varepsilon)d_0^2 \quad \text{ and } \quad
 \|\pi_W(q(p)^{-1}q(p'))\|_K\le C_L\sqrt\varepsilon\,d_0 .
\]
For every $g\in\Hn$, $\|g\|_K\le\|\pi_W(g)\|_K+|x(g)|$
by the triangle inequality. Thus \eqref{eq:cone} bounds the full
distance as claimed.

\emph{Step 2. Fitting an affine function on each graph box.}
Let
\[
 \mathcal R_a=\{(y,v,\vartheta)\in W:
 |y|<a,\ |v_j|<a\ (1\leq j\leq2n-2),\ |\vartheta|<a^2\}.
\]
We restrict the Whitney partition of Lemma~\ref{lem:whitney} for
$\Hn\setminus\Gamma$ to $\Omega^+$. Indeed, $I^*$ is connected and
misses $\Gamma$, so every ball meeting $\Omega^+$ lies in that side.
We shall choose $\tau$ shortly. For each such $I$ put
$q_I=q(p_I)$ and $\rho_I=\kappa d_I$, with $\kappa>0$ small depending
only on $n,L$. Write the graph
$\delta_{1/\rho_I}(q_I^{-1}\Gamma)$ as $x=f_I(w)$.
It satisfies $f_I(0)=0$ and
\begin{equation}\label{eq:fitbound}
 \|f_I\|_{L^\infty(\mathcal R_4)}\leq C_L.
\end{equation}
Indeed \eqref{eq:cone} at the identity gives
$|f_I(w)|\leq L\|w\|_K$. Let $a_I(w)=a_{I,0}+a_{I,h}\cdot(y,v)$
be the least-squares affine function, independent of $\vartheta$, and put
\begin{equation}\label{eq:fiterror}
 b_I^2=\fint_{\mathcal R_4}|f_I(w)-a_I(w)|^2\, d w.
\end{equation}
Orthogonal projection onto this finite-dimensional space and
\eqref{eq:fitbound} imply
\begin{equation}\label{eq:coeffbound}
 |a_{I,0}|+|a_{I,h}|+b_I\leq C_L.
\end{equation}
To use the strong geometric lemma we need
\begin{equation}\label{eq:reversebeta}
 b_I\leq C_L\beta_\Gamma(q_I,C_1\rho_I)
\end{equation}
for a fixed $C_1=C_1(n,L)$. The issue here is that a plane in the
infimum defining $\beta_\Gamma$ need not be a graph over $W$.

Work first at unit scale on
$\Gamma_I=\delta_{1/\rho_I}(q_I^{-1}\Gamma)$. By \eqref{eq:fitbound}
the part of $\Gamma_I$ above $\mathcal R_4$ lies in $B(0,C_1)$.
For a vertical plane $P=\{\nu_x x+\nu_h\cdot(y,v)=c\}$ with unit
normal, \eqref{geom:eq:affine} and \eqref{eq:projectionmeasure} yield
\[
 e(P)^2:=\fint_{\mathcal R_4}|\nu_x f_I+\nu_h\cdot(y,v)-c|^2\, d w
 \le C_L\int_{\Gamma_I\cap B(0,C_1)}d(p,P)^2\, d\sigma_{\Gamma_I}(p).
\]
If $|\nu_x|\ge c_L>0$, the minimizing property of $a_I$ gives
$b_I\le e(P)/|\nu_x|$. For the other planes use the triangle
inequality and the symmetry of $\mathcal R_4$ to get
\[
 e(P)\ge\bigl(c^2+\tfrac{16}{3}|\nu_h|^2\bigr)^{1/2}
               - C_L|\nu_x|.
\]
Taking $c_L$ sufficiently small makes this lower bound at least one
whenever $|\nu_x|<c_L$. In that case \eqref{eq:coeffbound} gives
$b_I\le C_L e(P)$ as well. Since the normalization of $\Gamma_I$
preserves the class of vertical planes and scales surface measure
by $\rho_I^{-s}$, we obtain
\[
 b_I^2\lesssim_L\inf_P\int_{\Gamma_I\cap B(0,C_1)}
         d(p,P)^2\, d\sigma_{\Gamma_I}(p)
 = C_1^{s+2}\beta_\Gamma(q_I,C_1\rho_I)^2 .
\]
This proves \eqref{eq:reversebeta}.

\emph{Step 3. Comparing the affine heights on overlaps.}
Define the global affine function $\ell_I$ by
\[
 \ell_I(q_I\delta_{\rho_I}(x,w))
       =\rho_I(x-a_I(w)).
\]
Left translation acts by addition in the horizontal variables.
Thus $\ell_I$ is affine in these variables and independent of the
central coordinate. In particular,
\[
 E_0\ell_I=1,\quad \nH^2\ell_I=0 \quad \text{ and } \quad |\nH\ell_I|\leq C_L.
\]
Since $\ell_I(p_I)=r(p_I)-\rho_I a_{I,0}$, choose $\kappa$ so small
that $\kappa C_L<1/4$. Equations~\eqref{eq:fiberheight} and
\eqref{eq:coeffbound}, followed by a sufficiently small choice of
$\tau$, give
\begin{equation}\label{eq:positiveaffine}
 c_Ld_I\leq\ell_I(p)\leq C_Ld_I, \quad p\in I^*.
\end{equation}

For neighboring $I,J$ we claim
\begin{equation}\label{eq:compatibility}
 \sup_{I^*\cap J^*} |\ell_I-\ell_J| d_I^{-1}
       +|\nH\ell_I-\nH\ell_J|
 \leq C_L(b_I+b_J).
\end{equation}
Choose $\tau$ after $\kappa$ so that
$C_L\sqrt\tau/\kappa$ is sufficiently small. The constant here
comes from \eqref{eq:footpoint} and is independent of both choices.
For neighbors the inequalities
\[
 |d_I-d_J|\le d(p_I,p_J)\le C_0\tau(d_I+d_J)
\]
give $\rho_I/\rho_J=1+O(\tau)$. By \eqref{eq:footpoint},
$d(q_I,q_J)\le C_L\sqrt\tau\,d_I$.
Write $q_I^{-1}q_J=(a,b,c,d)$ in adapted coordinates.
The change from the $I$ coordinates to the $J$ coordinates on $W$ is
\[
 \mathcal A_{JI}(y,v,\vartheta)=
 \bigg(\frac{\rho_Iy-b}{\rho_J},\frac{\rho_Iv-c}{\rho_J},
 \frac{\rho_I^2\vartheta-d+ab-a\rho_Iy
                   -\frac12\rho_I\omega(c,v)}{\rho_J^2} \bigg).
\]
It is independent of the graph value $x$, has Jacobian
$(\rho_I/\rho_J)^s$, and satisfies
$f_J(\mathcal A_{JI}(w))=(\rho_If_I(w)-a)/\rho_J$.
Equation~\eqref{eq:footpoint} bounds its translation and shear errors
by $C_L\sqrt\tau/\kappa$ (or its square for the central translation).
Thus it maps $\mathcal R_2$ into $\mathcal R_4$ and has Jacobian
bounded above and below. At $p=q_I\delta_{\rho_I}(f_I(w),w)$,
\[
 (\ell_I-\ell_J)(p)
 =\rho_I(f_I-a_I)(w)-\rho_J(f_J-a_J)(\mathcal A_{JI}(w)).
\]
By the change of variables on this common box and \eqref{eq:fiterror},
\[
 \bigg(\fint_{\mathcal R_2}
  |(\ell_I-\ell_J)(q_I\delta_{\rho_I}(f_I(w),w))|^2\, d w \bigg)^{1/2}
 \leq C_L\rho_I(b_I+b_J).
\]
The difference $\ell_I-\ell_J$ has zero $x$ coefficient, is independent
of $\vartheta$, and is affine in $(y,v)$. For an affine function
$A_0+A_h\cdot(y,v)$ on $\mathcal R_2$, symmetry gives
\[
 \fint_{\mathcal R_2}|A_0+A_h\cdot(y,v)|^2\, d w
       =|A_0|^2+\tfrac43|A_h|^2.
\]
In the $I$ coordinates write the difference as
$A_0+\rho_I A_h\cdot(y,v)$, where $A_h$ is its physical horizontal
slope in the transverse variables. The identity yields
\[
 |A_0|+\rho_I|A_h|\le C_L\rho_I(b_I+b_J).
\]
The transverse horizontal coordinates of $p_I$ equal those of $q_I$.
Consequently for every $p\in I^*$ its normalized transverse
horizontal coordinates have norm at most $C_0\tau d_I/\rho_I$.
This proves the value and slope bounds in \eqref{eq:compatibility}.

\emph{Step 4. Constructing the smooth height.}
Set
\[
 h=\sum_{I\in\W}\eta_I\ell_I.
\]
The sum is locally finite and \eqref{eq:positiveaffine} proves
$h \simeq \delta$. At a point in the support of $\eta_J$ use
$\sum_I E_k\eta_I=\sum_I E_kE_j\eta_I=0$ to obtain
\begin{align*}
 E_0h-1&=\sum_I(\ell_I-\ell_J)E_0\eta_I,\\
 E_kE_jh
 &=\sum_I(\ell_I-\ell_J)E_kE_j\eta_I\\
 &\quad+\sum_I(E_k\ell_I-E_k\ell_J)E_j\eta_I
       +\sum_I(E_j\ell_I-E_j\ell_J)E_k\eta_I.
\end{align*}
For the other first derivatives we have
\[
 \nH h=\sum_I\eta_I\nH\ell_I+\sum_I(\ell_I-\ell_J)\nH\eta_I.
\]
Only neighbors of $J$ contribute to these formulas. Set
$\widetilde b_J=\sum_{I:I\sim J}b_I$, including $J$ in the sum.
By \eqref{eq:whitneyderiv}, \eqref{eq:coeffbound} and
\eqref{eq:compatibility},
\begin{equation}\label{eq:heightdefect}
 |E_0h-1|+d_J|\nH^2h|\leq C_L\widetilde b_J, 
 \quad |\nH h|\leq C_L.
\end{equation}
This also proves the pointwise Hessian bound, since $b_I\leq C_L$ and
the number of neighbors is bounded.

\emph{Step 5. Summing the errors over the Whitney balls.}
Fix $A=2C_1+2$. For a dyadic $t$ and $t\le d_I<2t$, the surface balls
$\Gamma\cap B(q_I,\kappa t)$ have bounded overlap. To see this, if
one such ball contains $q$, then $p_I\in B(q,C_Lt)$ by
\eqref{eq:fiberheight}. The disjoint core balls, all of radius
comparable to $\tau t$, give a bound depending only on the fixed
parameters. Moreover, for $p\in\Gamma\cap B(q_I,\kappa t)$ and
$r\in[A\kappa t,2A\kappa t]$ we have
$B(q_I,C_1\rho_I)\subset B(p,r)$. Thus \eqref{eq:beta} gives
\[
 \beta_\Gamma(q_I,C_1\rho_I)^2
 \le r^{s+2} (C_1\rho_I)^{-s-2} \beta_\Gamma(p,r)^2
 \leq C_L\beta_\Gamma(p,r)^2.
\]
Averaging over the surface ball and the interval of radii, and
using \eqref{eq:reversebeta} and graph ADR, gives
\begin{equation}\label{eq:betadiscrete}
 d_I^s b_I^2\leq C_L
 \int_{\Gamma\cap B(q_I,\kappa t)}
 \int_{A\kappa t}^{2A\kappa t}
 \beta_\Gamma(p,r)^2 r^{-1} d r\, d\sigma_\Gamma(p).
\end{equation}
The intervals of radii in \eqref{eq:betadiscrete} have bounded
overlap as $t$ ranges over the dyadic scales.
If $I^*\cap B(q,R)\neq\varnothing$, then $d_I\leq C R$ and
$q_I\in B(q,C_LR)$. The same statements hold for its neighbors.
By Cauchy--Schwarz and the uniform bound on the number of
neighbors, $\widetilde b_J^{\,2}\lesssim\sum_{I\sim J}b_I^2$.
Hence \eqref{eq:betadiscrete} and \eqref{eq:sgl} give
\begin{align}\label{eq:heightpacking}
\sum_{J:J^*\cap B(q,R)\ne\varnothing}d_J^s\widetilde b_J^{\,2}
 &\lesssim \sum_{\substack{I:\,d_I\le CR\\q_I\in B(q,C_LR)}} d_I^s b_I^2
 \lesssim\int_{\Gamma\cap B(q,C'_LR)}\int_0^{C'_LR}
       \beta_\Gamma(p,r)^2 r^{-1} d r\, d\sigma_\Gamma(p)
 \lesssim R^s.
 \end{align}

\emph{Step 6. Integration.}
The pointwise choice of $J$ in \eqref{eq:heightdefect} requires
$p\in\supp\eta_J$. These supports cover $\Omega^+$ and are contained
in $J^*$, where $\delta \simeq d_J$ and $|J^*| \lesssim  d_J^D$. Thus
\[
 \int_{\supp\eta_J}
 \Big( |E_0h-1|^2 \delta^{-1}+\delta|\nH^2h|^2 \Big)\, d p
 \leq C_L d_J^{D-1}\widetilde b_J^{\,2}.
\]
Summing and using $D-1=s$ and \eqref{eq:heightpacking} proves
\eqref{eq:heightenergy}.
\end{proof}

\subsection{An exact commutator cancellation}
We have used $n\ge2$ to obtain the strong geometric lemma.
Here is the second reason for this restriction. The pair $(X_1,Y_1)$
introduces a central derivative into the divergence of the field
we want to construct. We use $(X_2,Y_2)$ to cancel it exactly.

\begin{lemma}\label{lem:flux}
Let $h>0$ be smooth, with $|\nH h|+h|\nH^2h|\leq C_0$, on an open set
in $\Hn$, $n\geq2$. There are smooth $H>0$ and horizontal fields $N,B$
such that
\begin{equation}\label{eq:fluxbound}
\begin{aligned}
& H \simeq h, \quad \nH H = N+B, \quad \dH N = 0,
\\
& |\nH H|+|N| \lesssim 1, \quad |B| \lesssim |E_0h-1| + h|\nH^2h|.
\end{aligned}
\end{equation}
\end{lemma}

\begin{proof}
Write $m=2n-1$, $p_j=E_jh$ and set
\begin{alignat*}{3}
 &b=\bigg(1+\sum_{j=1}^m p_j^2 \bigg)^{-1},
 &&\quad a_1=bp_1,
 &&\quad a_2=b(p_2-p_1p_3),
 \\
 &a_3=b(p_3+p_1p_2),
 &&\quad a_j=bp_j,
 &&\quad 4\leq j\leq m.
\end{alignat*}
The last range is empty for $n=2$. Define $f_j=ha_j$ and
\[
 N=E_0+\sum_{j=1}^m\bigl((E_0f_j)E_j-(E_jf_j)E_0\bigr)
       +(E_3f_1)E_2-(E_2f_1)E_3.
\]
Each $E_j$ has zero Haar divergence, and
\[
 [E_0,E_1]=[E_2,E_3]=T,
 \quad [E_0,E_j]=0,\quad j\geq2.
\]
Taking the divergence in this order gives
\begin{equation}\label{eq:divcancel}
 \dH N=-\sum_{j=1}^m[E_0,E_j]f_j+[E_2,E_3]f_1
        =-Tf_1+Tf_1=0.
\end{equation}
Separating the terms in which the derivative falls on $h$ gives $N=N_0+hV$, where
\begin{equation}\label{eq:N0}
\begin{aligned}
 N_0&=\bigg(1-\sum_{j=1}^m a_jp_j\bigg)E_0
       +p_0\sum_{j=1}^m a_jE_j+p_3a_1E_2-p_2a_1E_3, \\
 V&=\sum_{j=1}^m\bigl((E_0a_j)E_j-(E_ja_j)E_0\bigr)
       +(E_3a_1)E_2-(E_2a_1)E_3.
\end{aligned}
\end{equation}
The definitions give the three algebraic identities
\begin{equation}\label{eq:algebra}
 \sum_{j=1}^ma_jp_j=1-b,
 \quad a_2+p_3a_1=bp_2
 \quad \text{ and } \quad a_3-p_2a_1=bp_3.
\end{equation}
Combining \eqref{eq:N0} and \eqref{eq:algebra}, coefficient by
coefficient, yields
\[
 b\nH h-N_0=(p_0-1)\bigg(bE_0-\sum_{j=1}^ma_jE_j \bigg).
\]
Now set
\begin{equation}\label{eq:HB}
 H=bh \quad \text{ and } \quad
 B=(p_0-1) \bigg(bE_0-\sum_{j=1}^ma_jE_j \bigg)+h(\nH b-V).
\end{equation}
Thus $\nH H=N+B$ with $\dH N=0$ by \eqref{eq:divcancel}.
Since $|p|\leq C_0$, the coefficients
$a_j,b$ and their derivatives as functions of $p$ are bounded by
$C(C_0,n)$, while $b\geq(1+C_0^2)^{-1}$. The chain rule gives
\[
 |\nH b|+\sum_{j=1}^m|\nH a_j|+|V|
 \leq C(C_0,n)|\nH^2h|.
\]
Equations~\eqref{eq:N0} and \eqref{eq:HB} now give
\[
 |N|+|\nH H|\lesssim 1+h|\nH^2h| \quad \text{ and } \quad
 |B|\lesssim |p_0-1|+h|\nH^2h|.
\]
In particular no lower bound for $E_0h$ is required.
\end{proof}

\begin{proof}[Proof of Proposition~\ref{prop:graph}]
Apply Lemma~\ref{lem:flux} to the height of Lemma~\ref{lem:height}.
Equations~\eqref{eq:heightpoint} and \eqref{eq:fluxbound} imply
\[
|B|^2 H^{-1}\leq C_L
 \left(|E_0h-1|^2 \delta_\Gamma^{-1}
             +\delta_\Gamma|\nH^2h|^2\right).
\]
The integral bound follows from \eqref{eq:heightenergy}, with $4R$ in
place of $R$. On $\Omega^- =\{x<\varphi(w)\}$ apply the same
construction after the unitary rotation
$(x_1,y_1)\mapsto(-x_1,-y_1)$, so that the positive graph direction
points into $\Omega^-$. Transform the fields back. The two constructions
define smooth data on $\Hn\setminus\Gamma$ and have $g=0$.
Left translations and unitary rotations preserve all the identities and
estimates. This proves the proposition for every graph in the class.
\end{proof}

\subsection{Proof of Proposition~\ref{prop:transfer}}\label{subsec:transfer}
The stopping argument
follows the general strategy of \cite{HMM16,HMM24}. In our setting
we only have to combine the heights and the horizontal fields.
The essential point is to use the same data throughout each stopping
region. The derivatives of the partition of unity then cancel except
near its boundary and near those Whitney balls that come too close
to the model set. 

\subsubsection{The stopping cubes}
Fix $q_0\in E$ and $R>0$, and write $U=B(q_0,4R)\setminus E$.
Use the Whitney partition of Lemma~\ref{lem:whitney}, with
$2C_0\tau<1/32$. We consider only the indices in
$\mathcal I=\{I:\supp\eta_I\cap U\ne\varnothing\}$. Two such
indices are neighbors when their supports intersect. If
$p\in\supp\eta_I\cap U$, then
$(1-C_0\tau)d_I\le\delta_E(p)\le4R$, so $d_I\lesssim R$.

Call an index \emph{macroscopic} if $d_I\ge D_E=\diam E$.
Such indices occur only for bounded $E$. At a dyadic scale
$t\le d_I<2t$ a nearest point in $E$ gives
\[
 d(p_I,q_0)\le d_I+D_E\le 2d_I<4t.
\]
The disjoint core balls therefore bound the number of macroscopic
indices by $C_\tau$ at each scale. Consequently
\begin{equation}\label{eq:macropacking}
 \sum_{I\text{ macroscopic}}d_I^s
 \lesssim \sum_{\substack{t\text{ dyadic}\\
          D_E/2<t\leq CR}}t^s
 \lesssim R^s.
\end{equation}
The same bound holds for their neighbors, since the number of
neighbors per index is bounded and neighboring scales are comparable.

If $d_I<D_E$, choose $Q_I$ as in \eqref{eq:association}.
By \eqref{eq:dyadic} and the bound on $d_I$,
\[
 \ell(Q_I)\le C R \quad \text{ and } \quad Q_I\subset E\cap B(q_0,C R).
\]
Take a generation of side length $r_0$ with
$CR\le r_0<\gamma^{-1}CR$. If that generation lies above the top
of a bounded grid, use the top instead. Let $\mathcal R_0$ consist
of the distinct ancestors of the $Q_I$ at the chosen generation.
These cubes are pairwise disjoint and lie in $B(q_0,C'R)$.
Since the upper ADR bound holds also for radii larger than $\diam E$,
we have
\begin{equation}\label{eq:initialmass}
 \sum_{S\in\mathcal R_0}\sigma_E(S)\lesssim R^s.
\end{equation}
Here and below the collection can be empty if only macroscopic
indices occur.

For each root $S$, starting with $S\in\mathcal R_0$, choose
$M_S\in\mathcal A$ by applying the big-pieces condition at $x_S$
with radius $c_1\ell(S)$. By \eqref{eq:dyadic} we can fix
$c_1>0$ so that the surface ball is in $S$ and
$c_1\ell(S)<\diam E$ even for the top cube. By inner regularity
choose a compact set $F_S$ such that
\begin{equation}\label{eq:FS}
 F_S\subset E\cap M_S\cap S
 \quad\text{ and }\quad \sigma_E(F_S)\geq\theta_0\sigma_E(S),
 \end{equation}
where we can take $\theta_0>0$ so small that
$\theta_0\sigma_E(S)\le \tfrac12\theta c_1^s\ell(S)^s$.
The stopping children of $S$ are the maximal strict dyadic subcubes
$P\subsetneq S$ for which $P\cap F_S=\varnothing$.
They are disjoint and
\begin{equation}\label{eq:childmass}
 \sum_{P\text{ stopping child of }S}\sigma_E(P)
 \leq(1-\theta_0)\sigma_E(S).
\end{equation}
Repeat the same construction with each stopping child as a new root.
Write $\mathcal R$ for all roots so obtained. At stopping depth $j$
the total mass is at most
$(1-\theta_0)^j\sum_{S\in\mathcal R_0}\sigma_E(S)$, by induction
using \eqref{eq:childmass}. Summing in $j$ and using
\eqref{eq:initialmass} gives
\begin{equation}\label{eq:rootpacking}
 \sum_{S\in\mathcal R}\sigma_E(S)
 \leq\theta_0^{-1}\sum_{S\in\mathcal R_0}\sigma_E(S)
 \lesssim R^s.
\end{equation}
The same geometric-series estimate holds below any root.

Assign to each cube $Q$ below an initial root the deepest root
$S(Q)$ containing it. There are finitely many dyadic generations
between $Q$ and the initial root. If $Q\ne S(Q)$ were disjoint from
$F_{S(Q)}$, a maximal $F_{S(Q)}$-disjoint cube on this finite chain
would be a stopping child containing $Q$. At $Q=S(Q)$,
\eqref{eq:FS} supplies the intersection. Consequently
\begin{equation}\label{eq:meetingF}
 Q\subset S(Q) \quad \text{ and } \quad Q\cap F_{S(Q)}\neq\varnothing.
\end{equation}
We label each nonmacroscopic index $I$ by $S(I)=S(Q_I)$.
Put $I^{**}=B(p_I,2C_0\tau d_I)$.
For $f\in Q_I\cap F_{S(I)}$, \eqref{eq:association} gives
\[
 \delta_{M_{S(I)}}(p)\le d(p,f)
 \le 2C_0\tau d_I+\dist(p_I,Q_I)+\diam Q_I
 \lesssim d_I, \quad p\in I^{**}.
\]
Moreover, if $\gamma_S\in F_S$ and $S(I)=S$, then
$d(f,\gamma_S)\le\diam S$ and $d_I \simeq \ell(Q_I)\le\ell(S)$.
Thus every $I^{**}$ with label $S$ lies in $B(\gamma_S,C\ell(S))$.

\subsubsection{Bad indices and changes of label}
Choose $0<a<1/32$, so $a+2C_0\tau<1/16$. A nonmacroscopic index with label $S$ is
\emph{bad} if
\begin{equation}\label{eq:baddefinition}
 \dist(I^{**},M_S)<a d_I.
\end{equation}
Otherwise it is \emph{good}. For a good index,
\begin{equation}\label{eq:gooddistance}
 a d_I\leq\delta_{M_S}(p)\leq C d_I, 
 \quad p\in I^{**}.
\end{equation}

\begin{lemma}\label{lem:badpacking}
For every root $S$,
\begin{equation}\label{eq:badpacking}
 \sum_{\substack{I\text{ bad}\\S(I)=S}}d_I^s
 \lesssim \ell(S)^s\lesssim \sigma_E(S).
\end{equation}
\end{lemma}

\begin{proof}
For each such $I$, \eqref{eq:baddefinition} supplies
$\gamma_I\in M_S$ with $d(p_I,\gamma_I)<d_I/8$.
Then
\[
 B(\gamma_I,d_I/32)\subset B(p_I,d_I/4)
 \subset\Hn\setminus E.
\]
The lower ADR estimate on $M_S$ applies at radius $d_I/32$, even when
$M_S$ is bounded. Indeed take $f\in F_S\subset M_S\cap E$. Then
\[
 d_I\leq d(p_I,f)
 \leq d(p_I,\gamma_I)+\diam M_S
 <d_I/8+\diam M_S,
\]
so $\diam M_S>7d_I/8$. Hence
\begin{equation}\label{eq:badlower}
 d_I^s\lesssim \sigma_{M_S}(M_S\cap B(\gamma_I,d_I/32)).
\end{equation}
The larger balls $B(p_I,d_I/4)$ have bounded overlap by
Lemma~\ref{lem:whitney}. They lie in $B(\gamma_S,C\ell(S))$,
since $d(p_I,\gamma_S)\lesssim\ell(S)$ and
$d_I\le\ell(Q_I)\le\ell(S)$. Summing \eqref{eq:badlower} gives
\[
 \sum_{\substack{I\text{ bad}\\S(I)=S}}d_I^s
 \lesssim \int_{M_S}\sum_{\substack{I\text{ bad}\\S(I)=S}}
         \one_{B(p_I,d_I/4)}\,d\sigma_{M_S}
 \lesssim \sigma_{M_S}(B(\gamma_S,C\ell(S)))\lesssim\ell(S)^s.
\]
The last inequality uses the upper ADR estimate, with the total
measure bound $\sigma_{M_S}(M_S)\lesssim(\diam M_S)^s$ if the
radius exceeds $\diam M_S$. This proves \eqref{eq:badpacking}.
\end{proof}

Let $\mathcal T$ be the family consisting of bad and macroscopic
indices, their neighbors in $\mathcal I$, and both endpoints of every
neighboring pair of good indices with distinct labels.

\begin{lemma}\label{lem:transition}
The transition family satisfies
\[
 \sum_{I\in\mathcal T}d_I^s\lesssim R^s.
\]
\end{lemma}

\begin{proof}
The contribution of the bad indices, the macroscopic indices and
their neighbors is at most
\[
 C\bigg(\sum_{S\in\mathcal R}\sigma(S)
          +\sum_{I\text{ macroscopic}}d_I^s \bigg)\lesssim R^s
\]
by Lemma~\ref{lem:badpacking}, \eqref{eq:rootpacking} and
\eqref{eq:macropacking}.

For each unordered neighboring good pair with distinct labels
choose the endpoint $I$ so that $\ell(S(I))\le\ell(S(J))$, breaking
ties arbitrarily. Put $S=S(I)$ and charge $d_I^s+d_J^s\lesssim d_I^s$
to $S$. For fixed
$Q_I$ only a bounded number of pairs can give rise to this charge,
since the multiplicity of $I\mapsto Q_I$ and the number of neighbors
are bounded. For fixed $S$ the distinct $Q_I$ in one generation are
disjoint subsets of $S$, and $d_I^s \simeq \sigma_E(Q_I)$. Thus the
charge from any one generation is at most $C\sigma_E(S)$.

Choose a fixed $c>0$ so small that $\ell(Q_I)<c\ell(S)$ implies
$\ell(Q_J)<\ell(S)$ by \eqref{eq:neighborcubes}. At such a pair
$Q_J\cap S=\varnothing$. Indeed, nesting would otherwise force
$Q_J\subset S$, and the deepest root containing $Q_J$ would be
$S$ or a strict descendant of $S$. The former would give both
indices the same label, the latter $\ell(S(J))<\ell(S(I))$.
By \eqref{eq:neighborcubes},
\[
 d(x,E\setminus S)\le C_b\ell(Q_I), \quad x\in Q_I.
\]
Choose $k_0$ large enough that $\gamma^{k_0}<c$ and
$2C_b\gamma^{k_0}<1$. For $k\ge k_0$ the charge at
$\ell(Q_I)=\gamma^k\ell(S)$ is bounded by
\[
 C\sigma \bigl(\{x\in S:d(x,E\setminus S)
                   <2C_b\gamma^k\ell(S)\}\bigr)
 \lesssim \gamma^{k\eta}\sigma_E(S)
\]
by \eqref{eq:thin}. The first $k_0$ generations cost at most
$C k_0\sigma_E(S)$. A capped top with $S=E$ has no cross-label
pair with $\ell(Q_I)<c\ell(S)$ by the same nesting argument.
The total charge is therefore at most
\[
 C\sum_{S\in\mathcal R}
 \bigg(k_0+\sum_{k\ge k_0}\gamma^{k\eta} \bigg)\sigma(S)
 \lesssim R^s
\]
by \eqref{eq:rootpacking}. This accounts for both endpoints of every
remaining pair.
\end{proof}

\subsubsection{Patching the local decompositions}
For each root $S$, fix $\gamma_S\in F_S$ and choose a single
quadruple $(H_S,N_S,B_S,g_S)$ from $\Cal(K_*)$ on
$B(\gamma_S,4A_2\ell(S))\setminus M_S$, where $A_2$ is fixed so
that even $\overline{I^{**}}\subset B(\gamma_S,2A_2\ell(S))$ for
every index of label $S$. This is possible by \eqref{eq:association}
and \eqref{eq:meetingF}. The same data are used on every good index of that label.
In particular,
\begin{equation}\label{eq:modelbudget}
 \int_{B(\gamma_S,4A_2\ell(S))\setminus M_S}
 \left(|B_S|^2 H_S^{-1}+|g_S|\right)\, d p
 \lesssim \ell(S)^s.
\end{equation}
This choice is valid also for bounded models, since
Definition~\ref{def:cal} admits every $R>0$.

For each $I\in\mathcal I$ assign data on $I^{**}$ by
\[
 (h_I,N_I,B_I,g_I)=
 \begin{cases}
  (H_S,N_S,B_S,g_S),& I\text{ good with label }S,\\
  (d_I,0,0,0),& I\text{ bad or macroscopic}.
 \end{cases}
\]
For good $I$, the whole $I^{**}$ avoids $M_S$ by
\eqref{eq:gooddistance}. Hence these are smooth data on a neighborhood
of $\supp\eta_I$. In both cases
\begin{equation}\label{eq:localbounds}
 h_I \simeq \delta_E,\quad |\nH h_I|+|N_I|\lesssim 1,
 \quad \nH h_I=N_I+B_I \quad \text{ and } \quad \dH N_I=g_I.
\end{equation}
Define, on $B(q_0,4R)\setminus E$,
\begin{align*}
H & =\sum_I\eta_Ih_I, \quad  
B = \sum_I\eta_IB_I+\sum_Ih_I\nH\eta_I,
\\
N & = \sum_I\eta_IN_I, \quad 
g = \sum_I\eta_Ig_I+\sum_I\nH\eta_I\cdot N_I.
\end{align*}
Each sum runs over $\mathcal I$, which still gives a partition
of unity on $U$. Each product extends smoothly by zero outside
$I^{**}$, since its support is contained in $I^*$. Local finiteness
and the product rule give
\begin{equation}\label{eq:patchedidentity}
 \nH H=N+B \quad \text{ and } \quad \dH N=g.
\end{equation}
The bounds $H \simeq \delta_E$ and $|N|\lesssim 1$ follow from
\eqref{eq:localbounds}. For the remaining cutoff terms put
\[
 B^{\mathrm{cut}}=\sum_Ih_I\nH\eta_I,
 \quad g^{\mathrm{cut}}=\sum_I\nH\eta_I\cdot N_I
 \quad \text{ and } \quad V_{\mathcal T}=\bigcup_{I\in\mathcal T}I^*.
\]
At a point of $U\setminus V_{\mathcal T}$, all indices with
$\eta_I>0$ are good and have the same label, since their supports
meet at this point. Smooth nonnegativity gives $\nH\eta_I=0$
wherever $\eta_I=0$. Thus all nonzero derivative terms involve
the same functions $H_S,N_S$, and $\sum_I\nH\eta_I=0$ cancels
both cutoff terms.
On $V_{\mathcal T}$ we use \eqref{eq:whitneyderiv},
\eqref{eq:localbounds} and bounded overlap. It follows that on $U$
\[
 |B^{\mathrm{cut}}|\lesssim \one_{V_{\mathcal T}}
 \quad \text{ and } \quad |g^{\mathrm{cut}}|\lesssim \delta_E^{-1}\one_{V_{\mathcal T}}.
\]
Since $|B_I|\le|\nH h_I|+|N_I|\lesssim 1$, this also gives
$|\nH H|\lesssim 1$. Lemma~\ref{lem:transition} now yields
\[
 \int_{B(q_0,4R)\setminus E}
 \left(|B^{\mathrm{cut}}|^2 H^{-1}+|g^{\mathrm{cut}}|\right)\, d p
 \lesssim \sum_{I\in\mathcal T} |I^*| d_I^{-1}
 \lesssim \sum_{I\in\mathcal T}d_I^s\lesssim R^s.
\]
The model errors are controlled by Cauchy--Schwarz,
\[
 \frac{|\sum_I\eta_I B_I|^2}{\sum_I\eta_Ih_I}
 \le \sum_I\eta_I\,\frac{|B_I|^2}{h_I}.
\]
Here a summand requires the local data only where $\eta_I>0$.
For a root $S$, let $\alpha_S=\sum_{I\ {\rm good}:\,S(I)=S}\eta_I$.
Extend this sum by zero outside $U$. Then $0\le\alpha_S\le1$,
and $\alpha_S$ is zero off the union of the supports of its good
indices. This union lies inside the ball in \eqref{eq:modelbudget}
and is disjoint from $M_S$. Together with the triangle inequality
for $\sum_I\eta_I g_I$, this gives
\begin{align}\label{eq:modelintegral}
 & \int_U \bigg(|\sum_I\eta_IB_I|^2 H^{-1}
              + \Big| \sum_I\eta_Ig_I \Big| \bigg)\, d p
              \\ \notag
 &\le \sum_{S\in\mathcal R}
 \int_{B(\gamma_S,4A_2\ell(S))\setminus M_S}
     \alpha_S\left(|B_S|^2 H_S^{-1}+|g_S|\right)\, d p
     \lesssim \sum_{S\in\mathcal R}\ell(S)^s
 \lesssim R^s.
\end{align}
Indeed, the bad and macroscopic indices contribute nothing.
Tonelli's theorem lets us group the nonnegative terms by $S$, so we
use \eqref{eq:modelbudget} only once per root, regardless of the
number of generations with that label. The last inequality is
\eqref{eq:rootpacking}.

Combining the two bounds by
$|B|^2\le2|\sum_I\eta_IB_I|^2+2|B^{\mathrm{cut}}|^2$ and using
\eqref{eq:patchedidentity} and \eqref{eq:modelintegral}, we obtain
\eqref{eq:calpoint}--\eqref{eq:calint} uniformly in $q_0,R$.
This proves Proposition~\ref{prop:transfer}.

\subsection{Proof of Proposition~\ref{prop:energy}}
We now carry out the integration by parts described at the start of
the section. In this version of the weighted energy argument
of \cite{HMM16,HMM24}, all derivatives are horizontal.

Fix $q\in E$, $R>0$ and choose the data $H,N,B,g$ of
Definition~\ref{def:cal} on $B(q,4R)\setminus E$. Let $u$ be a
bounded real harmonic function in $\Omega$ and put
$M=\|u\|_{L^\infty(\Omega)}$. Unless a domain is indicated, we
integrate over $\Omega\cap B(q,4R)$ and often suppress $dp$.

Choose $0\le\zeta\le1$ smooth, compactly supported in $B(q,2R)$,
equal to one on $B(q,R)$, with $|\nH\zeta|\lesssim R^{-1}$. Let
$\rho:[0,\infty)\to[0,1]$ be smooth, zero on $[0,1]$, one on
$[2,\infty)$, with $|\rho'|\lesssim 1$. For $0<\varepsilon<R/4$ put
\[
 \chi_\varepsilon(p)=\zeta(p)\rho(\delta_E(p)/\varepsilon),
       \quad p\in\Omega
\]
and extend it by zero outside $\Omega$. The cutoff is supported in
$\supp\zeta\cap\overline\Omega\cap\{\delta_E\ge\varepsilon\}$,
a compact subset of $\Omega$. Since $\delta_E$ is $1$-Lipschitz,
\eqref{eq:lip-bound} and the chain rule along horizontal lines give
\[
 |\nH\chi_\varepsilon|
 \lesssim R^{-1} \one_{B(q,2R)}
    +\varepsilon^{-1} \one_{B(q,2R)\cap
                          \{\varepsilon<\delta_E<2\varepsilon\}} .
\]
Using \eqref{eq:tubular}, $H\lesssim \delta_E$, and
$\delta_E\leq2R$ on $B(q,2R)$ gives
\begin{equation}\label{eq:cutweighted}
\begin{aligned}
 \int|\nH\chi_\varepsilon|\,dp
 &\lesssim R^{-1}|B(q,2R)|
   +\varepsilon^{-1}|B(q,2R)\cap\{\delta_E<2\varepsilon\}|
 \lesssim R^s, \\
 \int H|\nH\chi_\varepsilon|^2\,dp
 &\lesssim R^{-2}\int_{B(q,2R)\setminus E}\delta_E\,dp
   +\varepsilon^{-2}\int_{B(q,2R)\cap\{\delta_E<2\varepsilon\}}\delta_E\,dp
 \lesssim R^s.
\end{aligned}
\end{equation}
All constants here are independent of $\varepsilon$.

Since $H$ and $u$ are smooth on a neighborhood of
$\supp\chi_\varepsilon$, the products $\chi_\varepsilon^2Hu$ and
$\chi_\varepsilon^2u^2$ belong to $W^{1,2}_{H}$ with compact support in
$\Omega\cap B(q,4R)$. They are admissible tests for $\Delta_Hu=0$
and $\dH N=g$, respectively. To see this, extend either test $f$ by
zero and convolve on the left with a smooth approximate identity
$\psi_t$ supported in $B(0,t)$, as in \cite{FoS}. For small $t$
the supports stay in a fixed compact subset of $\Omega\cap B(q,4R)$,
and left invariance gives
\[
 \psi_t*f\to f, \quad E_j(\psi_t*f)=\psi_t*(E_jf)\to E_jf
 \quad\text{in }L^2.
\]
Write $\chi=\chi_\varepsilon$ and
$\mathcal E_\varepsilon=\int\chi^2H|\nH u|^2$.
Using the decomposition $\nH H=N+B$ in \eqref{eq:calid}, we obtain
\begin{align}
 \mathcal E_\varepsilon
 &=-2\int\chi Hu\,\nH u\cdot\nH\chi
   -\int\chi^2u\,\nH u\cdot B
   -\int\chi^2u\,\nH u\cdot N\label{eq:energyidentity}\\
 &=-2\int\chi Hu\,\nH u\cdot\nH\chi
   -\int\chi^2u\,\nH u\cdot B
   +\int\chi u^2N\cdot\nH\chi
   +\frac12\int\chi^2u^2g.\notag
\end{align}
The second equality follows by testing $\dH N=g$ with $\chi^2u^2$.
Young's inequality bounds the first two terms on the final line by
\begin{align*}
 2\left|\int\chi Hu\,\nH u\cdot\nH\chi\right|
 &\leq\tfrac14\mathcal E_\varepsilon
             +C M^2\int H|\nH\chi|^2,\\
 \left|\int\chi^2u\,\nH u\cdot B\right|
 &\leq\tfrac14\mathcal E_\varepsilon
             +C M^2\int\chi^2 |B|^2 H^{-1}.
\end{align*}
The remaining two terms satisfy
\begin{equation}\label{eq:remainingenergy}
 \Big|\int\chi u^2N\cdot\nH\chi\Big|
 +\frac12\Big|\int\chi^2u^2g\Big|
 \leq C M^2\Big(\int|\nH\chi|+\int_{B(q,4R)\setminus E}|g|\Big)
 \leq C M^2R^s.
\end{equation}
Thus \eqref{eq:energyidentity}, \eqref{eq:remainingenergy},
\eqref{eq:calint} and \eqref{eq:cutweighted} imply
\[
 \mathcal E_\varepsilon
 \le \tfrac12\mathcal E_\varepsilon+C M^2 R^s,
 \quad \mathcal E_\varepsilon\le 2C M^2 R^s .
\]
For each $p\in\Omega\cap B(q,R)$, one has
$\chi_\varepsilon(p)\to1$ as $\varepsilon \to 0^+$.
Fatou's lemma and $H\geq K^{-1}\delta_E$ therefore give
\[
 \int_{\Omega\cap B(q,R)}|\nH u|^2\delta_E\, d p
 \leq K\liminf_{\varepsilon \to 0^+}\mathcal E_\varepsilon
 \leq C M^2R^s.
\]
This proves Proposition~\ref{prop:energy} and completes the proof
of Theorem~\ref{thm:URCME}.

\section{UR implies $\varepsilon$-approximation}\label{sec:URAPP}

\begin{theorem}\label{thm:URAPP}
Let $E \subset \Hn$, $n \ge 2$, be UR, and let $\Omega$ be any open set with $\pom = E$. Then each bounded harmonic function in $\Omega$ is $\varepsilon$-approximable for every $\varepsilon > 0$. 
\end{theorem}

Until the last paragraph of the proof we take $\Omega=\Hn\setminus E$
and fix a real harmonic function $u$ there with $\|u\|_\infty\le1$.
All fixed constants in this section may depend on $n$ and the UR
data.

Following \cite{HMM16}, we assign a constant to each side of a
good tree. We keep $u$ itself on Whitney balls where its oscillation
is large. The main point is to control the number of times we have
to change constants, even when the oscillation on each individual
ball is small. To do so we adapt the stopping argument of
\cite{BPTT24}. We measure a change of size $\varepsilon$ by the
energy of $u$ on a bounded open subset of a graph domain. Only
the graph domain needs to satisfy a boundary comparison principle.
At the end we return to the single dyadic grid on $E$ and estimate
the variation introduced by the partition of unity.

\subsection{Bilateral graph approximation}

Choose the dyadic grids on $E$ and on the graphs with the same
lengths $\gamma^j$ as in Section~\ref{sec:pre}, using common
bounds $c_d,C_d$ in \eqref{eq:dyadic}. This is possible since the
graph constant below is fixed by the UR data. 

\begin{proposition}
\label{prop:app-corona-input}
There is a finite graph constant $L_*$, determined by the UR data,
with the following property. For every $0<\eta<1$ and $K>1$ there is
a decomposition
\[
\cD(E)=\mathcal B\,\dot\cup\!
             \bigsqcup_{\mathcal S\in\mathfrak S}\mathcal S
\]
into bad cubes and coherent trees. Each tree $\mathcal S$ has an
associated entire graph $\Gamma_{\mathcal S}\in\iLG(L_*)$ and,
for every $Q\in\mathcal S$,
\begin{equation}\label{eq:app-bilateral}
 \sup_{x\in E\cap B(x_Q,K\ell(Q))}\dist(x,\Gamma_{\mathcal S})
 +\sup_{y\in\Gamma_{\mathcal S}\cap B(x_Q,K\ell(Q))}\dist(y,E)
 \le\eta\ell(Q).
\end{equation}
Moreover, for every $Q_0\in\cD(E)$,
\begin{equation}\label{eq:app-corona-packing}
 \sum_{\substack{Q\in\mathcal B\\Q\subseteq Q_0}}\sigma_E(Q)
 +\sum_{\substack{\mathcal S\in\mathfrak S\\
Q(\mathcal S)\subseteq Q_0}}
       \sigma_E(Q(\mathcal S))
 \le C_{\eta,K}\sigma_E(Q_0).
\end{equation}
In particular, $L_*$ is independent of $\eta$ and $K$.
\end{proposition}

Here and below $Q(\mathcal S)=Q_{\mathcal S}$ denotes the largest
cube of $\mathcal S$. The global version of the cited theorem
applies directly when $E$ is unbounded. If $E$ is bounded, declare
the single top cube $E$ bad. All finer scales are strictly below
$\diam E$, so the local version applies at each of its children.
At the top we obtain the bound
\[
 \sigma_E(E)+C_{\eta,K}\sum_{Q\in\operatorname{ch}(E)}\sigma_E(Q)
 =(1+C_{\eta,K})\sigma_E(E).
\]
The added top has no effect on the graph constant.

Since $s<D$, the ADR set $E$ has empty interior, so
$\partial(\Hn\setminus E)=E$. Theorem~\ref{thm:URCME} gives
\begin{equation}\label{eq:app-ambient-energy}
 \int_{B(q,r)\setminus E}|\nH u|^2\delta_E\, d p
 \lesssim r^s,\quad q\in E,\quad r>0.
\end{equation}
This single estimate controls the energy on all components at once.

We recall that a chord-arc domain has an ADR boundary, two-sided
corkscrews and interior Harnack chains. In the chain condition, two
points at boundary distance at least $\rho$ and at distance at most
$M\rho$ from one another can be joined by a chain of at most $N(M)$
overlapping interior balls. The radius of each ball is comparable
to its distance to the boundary. The two-sided corkscrew and
chain conditions define a non-tangentially accessible (NTA) domain.

\begin{lemma}
\label{lem:app-graph-side}
Let $\Gamma\in\iLG(L_*)$. Each of the two components $D_+$ and
$D_-$ of $\Hn\setminus\Gamma$ is a chord-arc domain, with constants
depending only on $n,L_*$. Write $\sigma_\Gamma=\cH^s\lfloor\Gamma$.
For $D_0=D_+$ or $D_-$, let $\Delta=\Gamma\cap B(z,r)$ with
$z\in\Gamma$, let $A_\Delta$ be an interior corkscrew in $D_0$
for $\Delta$, and let $F\subset\Delta$ be Borel. Then
\begin{equation}\label{eq:app-graph-ainfty}
 \frac{\omega_{D_0}^{A_\Delta}(F)}
      {\omega_{D_0}^{A_\Delta}(\Delta)}
 \lesssim \left(\frac{\sigma_\Gamma(F)}
                   {\sigma_\Gamma(\Delta)}\right)^\theta.
\end{equation}
Here $\theta>0$ depends only on $n,L_*$, and the
assertion holds for every $r>0$.
\end{lemma}

\begin{proof}
After a translation and a unitary rotation, we may use the
coordinates in \eqref{eq:adaptedlaw}. Write
$\Gamma=\{w\exp(\varphi(w)X_1):w\in W\}$ and put
$h(w\exp(xX_1))=x-\varphi(w)$. By the continuity of $\varphi$
proved after Definition~\ref{def:iLG}, the open sets
$D_\pm=\{\pm h>0\}$ partition the complement.
By \eqref{eq:fiberheight} on the positive side, the same argument
with $-X_1$ on the negative side, and metric comparability,
\begin{equation}\label{eq:app-graph-depth}
c_{L_*}|h(P)|\le\dist_{CC}(P,\Gamma)\le|h(P)|.
\end{equation}
Indeed the $X_1$ segment with fixed $w$ has length $|h(P)|$,
which also gives the upper bound for $d_{CC}$ with constant one.
For $q\in\Gamma$, the points $q\exp(\pm rX_1/2)$ furnish two-sided corkscrews
for CC balls. Metric comparability transfers this conclusion to
Kor\'anyi balls after a fixed decrease in the radius.

We construct a uniform curve in the Carnot--Carath\'eodory metric,
which is a length metric. Given distinct $P,Q\in D_+$, put
$r=d_{CC}(P,Q)$, $H=Ar$, $P_H=P\exp(HX_1)$ and $Q_H=Q\exp(HX_1)$.
If $P^{-1}Q=(z,t)$ in the original coordinates and $e_1$ is the
first horizontal coordinate vector, then
\[
P_H^{-1}Q_H=(z,t-H\omega(e_1,z)),\quad
 |z|\lesssim r \quad\text{ and }\quad |t|\lesssim r^2.
\]
Consequently,
\[
d_{CC}(P_H,Q_H)\le C(1+\sqrt A)r
 \quad\text{ and }\quad \dist_{CC}(P_H,\Gamma)\ge c_{L_*}Ar.
\]
Choose $A=A(n,L_*)$ so large that the first upper bound is at
most $c_{L_*}Ar/2$. An ambient CC geodesic joining $P_H$ to $Q_H$
then stays at depth at least $c_{L_*}Ar/2$ and remains in $D_+$.
Adjoin the two $X_1$ segments. At distance $t$ along the segment
starting at $P$, \eqref{eq:app-graph-depth} gives depth at least
$c_{L_*}(h(P)+t)$. The same holds for the segment starting at $Q$.
If $\xi:[0,L]\to D_+$ is this curve parametrized by CC arclength,
we have proved
\[
L\lesssim d(P,Q) \quad\text{ and }\quad
 \delta_\Gamma(\xi(t))\gtrsim\min\{t,L-t\},\quad 0\le t\le L.
\]
We used metric comparability to express these bounds in $d$.
For endpoints of depth at least $\rho$, the $1$-Lipschitz property
of $\delta_\Gamma$ in $d$ gives depth at least $\rho/2$ within
CC arclength $\rho/(2C_{\rm met})$ of either endpoint, where
$d\le C_{\rm met}d_{CC}$. On the remaining part the curve
inequality gives depth $\gtrsim\rho$. Thus the whole curve has
depth at least $c\rho$. Fix $0<\lambda<1/4$ and subdivide the
curve into $\lceil 2C_{\rm met}L/(c\lambda\rho)\rceil$ equal arcs.
At the division points $Z_i$, including the endpoints, take
$B_i=B(Z_i,\lambda\delta_\Gamma(Z_i))$. Consecutive balls intersect,
$\dist(B_i,\Gamma)\simeq r(B_i)$, and there are at most $C(1+M)$
balls when $d(P,Q)\le M\rho$. Negative shifts work
in $D_-$. In particular, both sides are connected with boundary $\Gamma$.
See also \cite{FPS14}. By Lemma~\ref{lem:inputs}, $\Gamma$ is ADR,
so both sides are chord-arc.

Propositions~\ref{prop:graph} and~\ref{prop:energy} now give, for
every bounded harmonic $v$ in $D_0$,
\[
 \int_{D_0\cap B(z,r)}|\nH v|^2\,\delta_\Gamma\,dp
 \le C(n,L_*)r^s\|v\|_\infty^2, 
 \quad z\in\Gamma, \quad r>0.
\]
The only analytic hypothesis of that lemma is the
energy estimate for every bounded real harmonic function on the
chord-arc domain in question. In particular this step uses only
the graph case of Section~\ref{sec:URCME} and requires no
comparison of harmonic measures on the original $\Omega$.
\end{proof}

\subsection{Green function estimates}

We record the precise comparison estimates needed below. Write
$2\Delta=\Gamma\cap B(z,2r)$ for $\Delta=\Gamma\cap B(z,r)$.
For $X\in D_0\setminus B(z,C_0r)$, with $C_0$ large enough to
apply doubling also at scale $2r$, we have
\begin{equation}\label{eq:app-change-pole}
 \begin{aligned}
 \omega_{D_0}^{A_\Delta}(\Delta)&\ge c,\\
 \omega_{D_0}^{X}(\Delta)& \simeq r^{D-2}G_{D_0}(X,A_\Delta),\\
 \frac{\omega_{D_0}^{X}(F)}{\omega_{D_0}^{X}(\Delta)}
 &\simeq\frac{\omega_{D_0}^{A_\Delta}(F)}
              {\omega_{D_0}^{A_\Delta}(\Delta)},
 \quad F\subset\Delta\ \text{Borel}, \\
 \omega_{D_0}^{X}(2\Delta)&\lesssim\omega_{D_0}^{X}(\Delta).
 \end{aligned}
\end{equation}
For the related NTA estimates see \cite[Theorems~8.5--8.7]{CGN08}. The hypotheses
hold by Lemma~\ref{lem:app-graph-side}, and the scale restriction
$r<c_*\diam\Gamma$ is automatic. In the rest of the section
$\omega^X$ denotes $\omega_{D_0}^X$ whenever the side is fixed.

For a model dyadic cube $P$ of length $t$, write
$\Delta_i=B(x_P,c_dt)\cap\Gamma\subset P\subset
\Delta_o=B(x_P,C_dt)\cap\Gamma$ and let $A_P$ be a corkscrew at
$\Delta_i$. For $X$ outside a sufficiently large enlargement of $P$,
iteration of doubling gives $\omega^X(\Delta_i)\simeq\omega^X(P)
\simeq\omega^X(\Delta_o)$. For Borel $F\subset P$, use the
change of pole in \eqref{eq:app-change-pole} at $\Delta_o$
for both $F$ and $P$. Comparison of the two corkscrews by
Harnack then gives
\[
 \frac{\omega^X(F)}{\omega^X(P)}
 \simeq\frac{\omega^{A_{\Delta_o}}(F)}{\omega^{A_{\Delta_o}}(P)}
 \simeq\frac{\omega^{A_P}(F)}{\omega^{A_P}(P)}.
\]
The denominators at the two corkscrews are bounded below since
$\omega^{A_P}(\Delta_i)\gtrsim1$. Harnack also gives
$\omega^X(P)>0$ throughout $D_0$.
Suppose $Y\in D_0$, $\delta_\Gamma(Y)\simeq t$ and
$\dist(Y,P)\lesssim t$. The curve construction above connects
$Y$ to $A_P$ inside $B(x_P,Ct)$. Take $X$ beyond this ball and
the larger ball required by \eqref{eq:app-change-pole}. Harnack
and the Green comparison at $\Delta_i$ give
\[
G_{D_0}(X,Y)\lesssim G_{D_0}(X,A_P)
 \lesssim t^{2-D}\omega^X(\Delta_i).
\]
Since $t^{2-D}\simeq t/\sigma_\Gamma(P)$, we obtain
\begin{equation}\label{eq:app-dyadic-green}
G_{D_0}(X,Y)\lesssim
    \frac{\ell(P)}{\sigma_\Gamma(P)}\omega_{D_0}^{X}(P)
\end{equation}
under these scale and separation assumptions. The same chain gives
$\omega^Y(P)\gtrsim\omega^{A_P}(\Delta_i)\gtrsim1$.
The constants may depend on the fixed depth and distance ratios.

\subsection{Admissible model grids and observation regions}
\label{subsec:app-model-geometry}

We use the nested Borel partitions of \eqref{eq:dyadic}--\eqref{eq:thin}
on $E$ and on each graph. In particular, the two-sided strip
estimate \eqref{eq:app-two-sided-strip} holds on both grids.
The boundaries of graph cubes are surface-null and have zero harmonic
measure for any pole on either side, by \eqref{eq:app-graph-ainfty}
and Harnack's inequality.

Fix a coherent tree $\mathcal S$ of the bilateral corona on $E$, with
top $Q_{\mathcal S}$ and model graph $\Gamma_{\mathcal S}$.
We suppress the subscript on the graph in the next construction.
For each $Q\in\mathcal S$ choose $y_Q\in\Gamma$ such that
\begin{equation}\label{eq:app-nearest-model-point}
d(x_Q,y_Q)\leq 2\eta\ell(Q),
 \quad y_Q\in P_Q\in\cD_\Gamma \quad\text{ and } \quad
 \ell(P_Q)=\ell(Q).
\end{equation}
Only a bounded number of graph cubes of scale $\ell(Q_{\mathcal S})$
contain one of the cubes $P_Q$. Under each such cube take all $P_Q$
and their ancestors up to that scale, and add all children of any node which
has a strictly finer $P_Q$ below it. These cubes form a forest of coherent trees, possibly of
infinite depth. Denote it by $\mathcal A_{\mathcal S}$. We call its cubes
\emph{admissible}. Write $\operatorname{Top}(\mathcal A_{\mathcal S})$
for its largest cubes and $\operatorname{Exit}(\mathcal A_{\mathcal S})$
for the children of its leaves. In what follows all dyadic
containments include equality unless otherwise indicated.

\begin{lemma}
\label{lem:app-admissible-geometry}
Every $P\in\mathcal A_{\mathcal S}$ has a witness $Q(P)\in\mathcal S$
such that
\begin{equation}\label{eq:app-witness}
 \ell(Q(P))=\ell(P) \quad\text{ and }\quad d(x_P,x_{Q(P)})\lesssim \ell(P).
\end{equation}
Each fixed witness can be assigned to only a bounded number of model
cubes. The model tops and maximal missing children satisfy
\begin{equation}\label{eq:app-model-top-exit}
 \sum_{P\in\operatorname{Top}(\mathcal A_{\mathcal S})}
       \sigma_\Gamma(P)\lesssim \sigma_E(Q_{\mathcal S}),\quad \text{ and }\quad
 \sum_{P\in\operatorname{Exit}(\mathcal A_{\mathcal S}),\,P\subset R}
       \sigma_\Gamma(P)\leq \sigma_\Gamma(R).
\end{equation}
The second assertion holds for every graph cube $R$.

Given any fixed $0<c_1<C_1<\infty$, the corona parameters can be
chosen so that, for every admissible $P$,
\begin{equation}\label{eq:app-admissible-comparison}
 \begin{gathered}
Y\in B(x_P,C_1\ell(P)),\quad
c_1\ell(P)\leq\delta_\Gamma(Y)\leq C_1\ell(P)
 \\\Longrightarrow\quad
Y\in\Hn\setminus E,\quad
 \delta_E(Y)\simeq\delta_\Gamma(Y)\simeq\ell(P).
 \end{gathered}
\end{equation}
For each side $D_0$ there are connected open observation regions
$\mathcal O_P\subset\mathcal O'_P\Subset D_0\setminus E$ such
that $\mathcal O_P$ contains the whole part of $D_0$ satisfying
the first line of \eqref{eq:app-admissible-comparison}, and
\begin{equation}\label{eq:app-observation-energy}
\begin{aligned}
 \mathcal O'_P\subset &B(x_P, C_2\ell(P)),\quad
c_2\ell(P)\leq\delta_E,\delta_\Gamma\leq C_2\ell(P)
                  \quad\hbox{on }\mathcal O'_P,\\
 &(\operatorname{osc}_{\mathcal O_P}u)^2\sigma_\Gamma(P)
       \lesssim \int_{\mathcal O'_P}|\nH u|^2\delta_E\,dp.
\end{aligned}
\end{equation}
The sets $\mathcal O'_P$ have bounded overlap even when we sum
over both sides and all original trees.
\end{lemma}

\begin{proof}
If $P$ is an ancestor of $P_Q$, use the ancestor of $Q$ at the scale
of $P$ as a witness. It belongs to $\mathcal S$ by coherence.
The diameter bounds for both grids and
\eqref{eq:app-nearest-model-point} give \eqref{eq:app-witness}.
For an added sibling $P$ choose $P_Q\subsetneq\widehat P$,
so that $\ell(Q)=\ell(P_Q)\le\ell(P)$. Now $x_P,y_Q\in\widehat P$,
and the ancestor of $Q$ at scale $\ell(P)$ is again a witness,
with an extra factor $\gamma^{-1}$ in the diameter estimate.
At a fixed scale, separation of graph cube centers in the ball
about a given witness proves the multiplicity assertion. The model
tops lie in a bounded multiple of the top ball and are at its scale.
The maximal missing children form an antichain. These facts and ADR
give \eqref{eq:app-model-top-exit}.

Let $t=\ell(P)$ and let $C_w$ denote the constant in
\eqref{eq:app-witness}. For $Y\in B(x_P,C_2t)$ with $C_2$ fixed,
\[
 \max\{\delta_E(Y),\delta_\Gamma(Y)\}\le(C_2+C_w)t.
\]
Thus $K>2(C_2+C_w)+1$ puts nearest points on both sets in
the window of \eqref{eq:app-bilateral} at $Q(P)$. Applying its two
inequalities to these points gives
\[
 |\delta_E(Y)-\delta_\Gamma(Y)|\le\eta t.
\]
In particular, a lower bound on either distance passes to the
other with at most a factor of two loss if $\eta$ is sufficiently
small. We will use this also for points with a known lower bound
on $\delta_E$.

It remains to determine $C_2$ and a lower depth before we choose
$K$ and $\eta$. In $D_0$ cover the indicated set by balls of
radius $\lambda t$ centered in it. We may include a fixed
corkscrew at $x_P$ of scale $t$ so the set of centers is nonempty.
Each center can be joined to that corkscrew by a curve of CC
length at most $Ct$ and depth at least $ct$, by the proof of
Lemma~\ref{lem:app-graph-side}. Here $c,C$ depend only on $c_1,C_1$
and the graph data. Fix $\lambda>0$ so small that the dilates
needed in \eqref{eq:app-interior-oscillation} of balls of radius
$\lambda t$ on the curves stay at depth at least $ct/2$.
By volume comparison we need at most $C\lambda^{-D}$ covering
balls, and at most $C/\lambda$ more along each curve, spaced
so that consecutive balls overlap. Take their union for $\mathcal O_P$
and the union of the prescribed dilates for $\mathcal O'_P$.
Choose $C_2>C_1$ so that all closed dilates lie in
$B(x_P,(C_2-C_w)t)$, so $\delta_E,\delta_\Gamma\le C_2t$
there. With $K>2(C_2+C_w)+1$
and $\eta<\min(c/4,c_1/2)$ we have $\delta_E\ge ct/4$ on
$\overline{\mathcal O'_P}$. This proves
\eqref{eq:app-admissible-comparison} and gives
\[
 (\operatorname{osc}_{\mathcal O_P}u)^2 t^{D-1}
 \lesssim\int_{\mathcal O'_P}|\nH u|^2\delta_E\,dp
\]
by \eqref{eq:app-interior-oscillation}. Since
$\sigma_\Gamma(P)\simeq t^{D-1}$, this is
\eqref{eq:app-observation-energy}.

Finally, if $Y\in\mathcal O'_P$, then
$\ell(P)\simeq\delta_E(Y)$ and its witness lies in
$B(Y,C\delta_E(Y))$. There are only a bounded number of possible
generations and a bounded number of original $E$ cubes at those
generations in that ball. Each possible witness
belongs to exactly one original corona tree and occurs for only
a bounded number of model cubes. This proves the asserted overlap bound.
\end{proof}

We specify next which points the observations will have to cover.
In each graph domain $D_0$ fix a Whitney covering as in
Lemma~\ref{lem:whitney}. Denote the Whitney parameter there by
$\tau_W$ to distinguish it from the number $\tau$ in the thin
part estimate below. Fix $\tau_W$ so small that
$\overline{I^*}\subset D_0$ for each inflated ball $I^*$, and
make sure the open uninflated balls $I$ cover $D_0$. For each $I$
choose a nearest point $\xi_I\in\Gamma$ to its center $z_I$. Let
$q(I)$ be the unique graph cube containing $\xi_I$ in the first
generation with $\ell(q(I))\le\delta_\Gamma(z_I)$. Then
\[
 \gamma\delta_\Gamma(z_I)<\ell(q(I))\le\delta_\Gamma(z_I)
 \quad \text{ and }\quad d(Y,\xi_I)\lesssim\delta_\Gamma(Y)\simeq\ell(q(I)),
 \quad Y\in\overline{I^*}.
\]
Only a bounded number of balls can have a given $q(I)$, by
disjointness of their cores. The assignment is fixed for the
whole side. In particular, if $q(I)=P$ is admissible, we can
include $\overline{I^*}$ in $\mathcal O_P$ by taking $c_1$ small
and $C_1$ large.

We will make the same choice for several more sets at scale
$\ell(P)$, including a ball about a corkscrew, a union of Whitney
balls near the root of a tree, and portions of the boundary of
an auxiliary domain. All these sets lie at controlled distances
from $\Gamma$ and $x_P$. We specify the bounds as they arise,
and give the order of choice of the constants at the end of the
proof of Proposition~\ref{prop:app-model-packing}.

\subsection{Density trees and oscillation stopping}
\label{subsec:app-model-stopping}

Fix one admissible model forest $\mathcal A=\mathcal A_{\mathcal S}$
and one side $D_0$ of its graph $\Gamma$. Write
$\mu=\sigma_\Gamma$ and $\delta_0=\delta_\Gamma$. We evaluate
$u$ only in $\Hn\setminus E$. The functions $\omega^X(F)$ and
$G_{D_0}(X,Y)$, on the other hand, are defined using the entire
graph domain $D_0$.

We fix the reference points that will be used on this side.
Let $c_d\ell(R)$ be the radius of the inner surface ball of a model
cube $R$. Choose $b>0$ sufficiently small relative to $c_d$ and the
Whitney constants. Next choose $\kappa>0$ sufficiently small relative
to $b$, and then $a>0$ sufficiently small relative to $\kappa$.
Choose $A$ large. The remaining upper bound on $\kappa$ is
given in \eqref{eq:app-central-mass-proof}.
For every model cube $R$, let $X_R$ be a corkscrew for
$\Gamma\cap B(x_R,\kappa\ell(R))$, and let
\[
B_R=B(X_R,c_\kappa\ell(R))\Subset D_0
\]
be a sufficiently small ball about that corkscrew. Here
$c_\kappa$ is a small fixed multiple of $\kappa$, chosen so that
\[
 \inf_{Y\in\overline B_R}\delta_0(Y)\ge c\kappa\ell(R)
 \quad \text{ and }\quad \overline B_R\subset B(x_R,2\kappa\ell(R))
\]
with $c$ independent of $\kappa$. For admissible $R$ we include
$\overline B_R$ in $\mathcal O_R$.

\begin{lemma}
\label{lem:app-density}
Below the tops of $\mathcal A$ the full model grid admits a
partition into coherent trees whose roots $\mathcal R_{\rm den}$
satisfy
\[
 \sum_{T\in\mathcal R_{\rm den}: \, T\subseteq P_0}\mu(T)
 \lesssim \mu(P_0), \quad P_0\in\cD_\Gamma.
\]
If $\mathcal D_*$ is one of these trees,
$R\in\mathcal D_*$ and $P\in\mathcal D_*$ with $P\subset R$, then
\begin{equation}\label{eq:app-density-pole}
 \omega^X(P)\le C_{\rm den}\frac{\mu(P)}{\mu(R)},
 \quad X\in B_R.
\end{equation}
The same assertion holds after restricting a density tree to
$\mathcal A$ and to any further coherent subtree.
\end{lemma}

\begin{proof}
For a root $T$ set
$\nu_T=\omega^{X_T}|_T/\omega^{X_T}(T)$. Since $\kappa<c_d$,
the corkscrew estimate in \eqref{eq:app-change-pole} at scale
$\kappa\ell(T)$ gives $\omega^{X_T}(T)\ge c>0$.
Applying \eqref{eq:app-graph-ainfty} on the outer surface ball
of $T$ and comparing its corkscrew to $X_T$ by Harnack yields
\begin{equation}\label{eq:app-root-density-power}
 \nu_T(F)\le C_A\bigl(\mu(F)/\mu(T)\bigr)^\theta,
 \quad F\subset T.
\end{equation}
The constant $C_A$ may depend on the fixed $\kappa$.

Choose $M>2$ and stop at the maximal proper descendants $P$ for
which
\[
 \frac{\nu_T(P)}{\mu(P)}
 \notin\bigg[\frac{1}{M\mu(T)},\frac{M}{\mu(T)}\bigg].
\]
Write $L$ and $H$ for the unions of the low and high stops. Their
disjointness gives $\nu_T(L)\le M^{-1}$ and
$\mu(H)\le M^{-1}\mu(T)$. Since
$\nu_T(T\setminus L)\ge1-M^{-1}\ge1/2$, applying
\eqref{eq:app-root-density-power} to $T\setminus L$ gives
\[
 \mu(T\setminus L)\ge c_A\mu(T),
 \quad c_A=(2C_A)^{-1/\theta}.
\]
Choose $M\ge 2/c_A$. Denoting the stops by $\mathcal F(T)$,
we obtain
\[
 \sum_{P\in\mathcal F(T)}\mu(P)=\mu(L)+\mu(H)
 \le (1-c_A+M^{-1})\mu(T)\le(1-c_A/2)\mu(T).
\]
Remove the stops and their descendants from the current tree,
and repeat the construction at each stop $P$ with pole $X_P$.
The roots $\mathcal R_0$ so obtained satisfy
\[
 \sum_{\substack{T\in\mathcal R_0\\T\subseteq P_0}}\mu(T)
 \le\sum_{j\ge0}(1-c_A/2)^j\mu(P_0)=2c_A^{-1}\mu(P_0).
\]
Indeed, the maximal roots contained in $P_0$ are disjoint, and
the contraction applies at every subsequent step.

To achieve coherence, whenever a child is removed we start a new
tree at each of its siblings still belonging to the old tree.
These pieces inherit the density bounds with respect to the
pole of the original tree. The total
measure of the added siblings is at most $C\mu(P)$ for one
removed child $P$, by \eqref{eq:dyadic}. Each such $P$ is used
at most once. Within $P_0$ the only possible additional charge
from a parent outside $P_0$ is $P_0$ itself. Hence
\[
 \sum_{\substack{T\in\mathcal R_{\rm den}\\T\subseteq P_0}}
       \mu(T)
 \le \mu(P_0)+C\sum_{\substack{T\in\mathcal R_0\\T\subseteq P_0}}
       \mu(T)\lesssim\mu(P_0).
\]

All cubes $P\subseteq R$ in a resulting tree have the same
original root $T$. Consequently,
\[
 \frac{\omega^{X_T}(P)}{\omega^{X_T}(R)}
       \le M^2\frac{\mu(P)}{\mu(R)}.
\]
Let $C_*$ be a sufficient enlargement factor in the dyadic
change-of-pole estimate following \eqref{eq:app-change-pole}.
For any $X\in B_R$ we argue as follows. If
$C_*\ell(R)<c\kappa\ell(T)$, then
$d(X_T,x_R)\ge\delta_0(X_T)\ge c\kappa\ell(T)$. Change the pole
to a corkscrew for $R$ and then use a bounded Harnack chain to
compare that corkscrew with $X$. Otherwise
$\ell(R)\gtrsim\kappa\ell(T)$, so
\[
 \min\{\delta_0(X_T),\delta_0(X)\}\gtrsim\kappa^2\ell(T)
 \quad\text{ and }\quad d(X_T,X)\lesssim\ell(T).
\]
A Harnack chain now compares the two poles directly, for both
$\omega^\cdot(P)$ and $\omega^\cdot(R)$. In either case,
\[
 \omega^X(P)\lesssim\omega^X(R)
       \frac{\omega^{X_T}(P)}{\omega^{X_T}(R)}
 \lesssim M^2\frac{\mu(P)}{\mu(R)},
\]
using $\omega^X(R)\le1$. This proves
\eqref{eq:app-density-pole}. Restriction only removes cubes,
so it preserves that estimate.
\end{proof}

Fix a small structural $c_{\rm osc}>0$, to be chosen below, and
$0<\varepsilon<1$. A model cube $P\in\mathcal A$ is called
\emph{red} if
\[
 \operatorname{osc}_{\mathcal O_P}u>c_{\rm osc}\varepsilon.
\]
All other admissible cubes are called blue. The regions $\mathcal O_P$ include
all the fixed enlargements specified below. From
\eqref{eq:app-observation-energy}, bounded overlap and
\eqref{eq:app-ambient-energy}, for every model cube $P_0$ we have
\begin{equation}\label{eq:app-red-model-packing}
 \sum_{\substack{P\in\mathcal A\ {\rm red}\\P\subset P_0}}
        \mu(P)\lesssim \varepsilon^{-2}\mu(P_0).
\end{equation}
Indeed, if this family is nonempty, one witness gives a point
$q\in E$ within $C\ell(P_0)$ of $x_{P_0}$. Abbreviating the
family on the left by $\mathcal P$, we obtain
\[
c_{\rm osc}^2\varepsilon^2\sum_{P\in\mathcal P}\mu(P)
 \lesssim\sum_{P\in\mathcal P}
 \int_{\mathcal O'_P}|\nH u|^2\delta_E\,dp
 \lesssim\int_{B(q,C\ell(P_0))\setminus E}|\nH u|^2\delta_E\,dp
 \lesssim\ell(P_0)^s .
\]

Intersect the density trees with $\mathcal A$, splitting at
the admissible tops. Each nonempty piece is coherent, since
membership of the children is all or none in both forests.
Starting at the admissible tops, keep each red cube as a singleton
and continue at its admissible children. At a blue root $R$, set
$a_R=u(X_R)$ and retain the blue descendants along a branch as
long as
\begin{equation}\label{eq:app-oscillation-retain}
 |u(X_P)-a_R|\le\varepsilon/4
\end{equation}
and they remain in the same density tree and in $\mathcal A$.
If one child fails a condition, stop all children of that parent.
Classify this group as follows.

\smallskip
\noindent\emph{Other stops.} If any child lies outside $\mathcal A$,
starts a new density tree, or is red, place all siblings and the
child itself in this class, regardless of their values of $u$.

\smallskip
\noindent\emph{Jump stops.} In every remaining group of stops all
children are admissible and blue, and at least one violates
\eqref{eq:app-oscillation-retain}. Place the entire group in this
class.

\smallskip
Restart the construction at the admissible stopping cubes. This
partitions $\mathcal A$ into coherent blue trees $\mathcal T_R$
and red singletons.

Let $\mathcal F_R$ consist of the cubes outside $\mathcal T_R$
whose parent lies in $\mathcal T_R$. These include the missing
children of the admissible forest. Set
\[
G_R=R\setminus\bigcup_{P\in\mathcal F_R}P.
\]
For a fixed graph forest and a fixed side the $G_R$ are disjoint.
Indeed, a blue root strictly below another must be contained in
one of its stopping cubes. Moreover, the other stops satisfy
\begin{equation}\label{eq:app-other-model-packing}
 \sum_{\substack{R\subset P_0\\R\ {\rm blue\ root}}}
       \ \sum_{P\in\mathcal F_R^{\rm other}}\mu(P)
       \lesssim \varepsilon^{-2}\mu(P_0).
\end{equation}
For each group of other stops choose one child responsible for
that classification. Its measure is comparable to the sum of
the measures of the whole group, and the child occurs as an
immediate stop for only one tree. Therefore the left side of
\eqref{eq:app-other-model-packing} is at most
\[
C\bigg(
 \sum_{\substack{P\in\operatorname{Exit}(\mathcal A)\\P\subseteq P_0}}\mu(P)
 +\sum_{\substack{P\in\mathcal R_{\rm den}\\P\subseteq P_0}}\mu(P)
 +\sum_{\substack{P\ {\rm red}\\P\subseteq P_0}}\mu(P) \bigg)
 \lesssim\varepsilon^{-2}\mu(P_0)
\]
by \eqref{eq:app-model-top-exit}, Lemma~\ref{lem:app-density} and
\eqref{eq:app-red-model-packing}. On the other hand, at any node
$P\in\mathcal T_R$ the oscillation bound and
\eqref{eq:app-oscillation-retain} give
\begin{equation}\label{eq:app-model-approximation}
 |u-a_R|\le(1/4+c_{\rm osc})\varepsilon
                    \quad\text{on }\mathcal O_P.
\end{equation}

\subsection{Energy estimates}
\label{subsec:app-root-cap}

Consider a blue tree $\mathcal T_R$. If most of $R$ is covered
by jump stops, we shall show that the change of constants forces
an energy of order $\varepsilon^2\mu(R)$ in a bounded open set
$V_R$. The boundary of $V_R$ need not be regular. The comparison
estimates will always be applied in the original graph domain $D_0$.

Let $\mathcal W_0$ be the fixed Whitney balls of $D_0$, with
inflations $I^*$, centers $z_I$ and canonical assignments $q(I)$
from the end of Subsection~\ref{subsec:app-model-geometry}.
Their radii, $\delta_0(z_I)$ and $\ell(q(I))$ are comparable,
with fixed constants. To ensure that the reference ball $B_R$
is included in $V_R$, we add the following cap at the root:
\[
 \mathcal C_R=\bigcup\{I^*:d(z_I,x_R)<A\ell(R),\quad
a\ell(R)\le\delta_0(z_I)\le A\ell(R)\}.
\]
For $Y\in\overline B_R$, any covering Whitney ball has center within
$C\kappa\ell(R)$ of $x_R$ and depth between $c\kappa\ell(R)$ and
$C\kappa\ell(R)$. Thus $a<c\kappa$ and $A>C$ imply
$\overline B_R\subset\mathcal C_R$. There are finitely many cap balls, since
their centers are in a bounded ball and their disjoint Whitney cores
have radii bounded below by a fixed multiple of $a\ell(R)$.
Their inflated closures lie at depths between $c a\ell(R)$ and
$C A\ell(R)$ and within distance $C A\ell(R)$ of $x_R$.
By \eqref{eq:app-admissible-comparison} the cap closure stays in
$D_0\cap(\Hn\setminus E)$. The observation region of $R$ contains it.

For an integer $m\ge1$, let $\mathcal T$ consist of the nodes of
$\mathcal T_R$ of depth $<m$, with $R$ at depth zero, and put
\[
V_R=\text{the component containing }B_R\text{ of }
       \bigg(\mathcal C_R\cup
                       \bigcup_{q(I)\in\mathcal T}I^* \bigg).
\]
Call the balls indexed by $q(I)\in\mathcal T$ ordinary selected
balls. By finite multiplicity there are finitely many of them.
Their inflated closures and the closure of the cap are contained
in the corresponding observation regions, so
$V_R\Subset D_0\setminus E$. The maximal descendants of $R$
omitted from $\mathcal T$ form the disjoint family
\[
 \mathcal F
 =\{P\in\mathcal F_R:\ell(P)\ge\gamma^m\ell(R)\}
 \,\dot\cup\,
 \{P\in\mathcal T_R:\ell(P)=\gamma^m\ell(R)\}.
\]
Keep the original classification of the first family. Add the
second family to the other stops.

\begin{lemma}
\label{lem:app-central-boundary}
There are structural $c_0>0$, $C<\infty$, $\alpha>0$ such that the
averaged exit distribution
\[
 \overline\omega_R=\fint_{B_R}\omega_{V_R}^X\, d X
\]
satisfies the following assertions, uniformly in the finite
truncation. Every point of
$\partial V_R\cap B(x_R,b\ell(R))$ is assigned to a unique
cube $P\in\mathcal F$ by a Borel rule. For a parameter $\tau>0$
call such a point thin if $\delta_0(Y)<\tau\ell(P)$,
and thick otherwise. Write $F_{\rm thin}$ for the thin part
and $F_{\rm thick,other}$ for the thick part assigned to other
stops. For all sufficiently small $\tau$ we have
\begin{align}
 \overline\omega_R(\partial V_R\cap B(x_R,b\ell(R)))
       &\ge c_0,\label{eq:app-central-mass}\\
 \overline\omega_R(F_{\rm thin})&\le C\tau^\alpha,
                         \label{eq:app-thin-mass}\\
 \overline\omega_R(F_{\rm thick,other})
       &\le C_\tau\sum_{P\in\mathcal F^{\rm other}}
                              \mu(P) \mu(R)^{-1}.
                         \label{eq:app-other-face-mass}
\end{align}
Fix such a $\tau$ and take the observation regions large enough
to include the thick portions described below. Then every thick
point assigned to a jump cube satisfies
\begin{equation}\label{eq:app-jump-face-value}
 |u(Y)-a_R|\ge\varepsilon/8,
\end{equation}
provided $c_{\rm osc}$ is sufficiently small.
\end{lemma}

\begin{proof}
Write $r=\ell(R)$. The closure of the selected union is compactly
contained in $D_0\cap(\Hn\setminus E)$, so every central boundary
point $Y$ belongs to an uninflated Whitney ball $J$ in $D_0$.
If $J^*$ were selected, it would meet $V_R$ and be contained in it,
since $J^*$ is connected and open. This would give $Y\in V_R$.
Hence $J$ is unselected. Its anchor $\xi_J\in q(J)$ satisfies
\[
d(\xi_J,x_R)\le d(Y,x_R)+C\delta_0(Y)\le (1+C)br
 \quad \text{ and }\quad \ell(q(J))\le Cbr .
\]
Choose $(1+C)b<c_d$ and $Cb<1$. Then $\xi_J$ belongs to the inner
surface ball of $R$, and $\ell(q(J))<\ell(R)$.
Consequently $q(J)\subsetneq R$. It is not retained, for otherwise
$J$ would be selected. There is therefore a unique
$P\in\mathcal F$ containing $q(J)$.

There is also a selected ball $I$ with $I^*\subset V_R$ and
$Y\in\overline{I^*}$, since finitely many selected balls form $V_R$.
The radii of $I,J$ are comparable to $\delta_0(Y)$. Only finitely
many such $J$ meet $\partial V_R$, by compactness in $D_0$ and local
finiteness. Order the available pairs, preferring ordinary selected
witnesses to cap-only witnesses, and take the first eligible pair.
This partitions the central boundary into Borel sets $F_{I,J}$.
Assign $F_{I,J}$ to the unique omitted ancestor of $q(J)$ that lies
in $\mathcal F$. This prescription also applies on exposed cap faces.

Put $h(Y)=\omega^Y(\Gamma\cap B(x_R,\kappa\ell(R)))$.
Nondegeneracy at the scale $\kappa\ell(R)$ and Harnack on $B_R$
give $h\ge h_0$ there. The constant $h_0$ is independent of
$\kappa$, since $X_R$ is a corkscrew at that very scale and the
radius of $B_R$ is a fixed fraction of it.
Comparison with the fundamental-solution barrier centered at
$x_R$ gives
\begin{equation}\label{eq:app-central-mass-proof}
h(Y)\le \bigg(\frac{\kappa\ell(R)}{d(Y,x_R)}\bigg)^{D-2}
       \le h_0/2
\quad\text{if }d(Y,x_R)\ge b\ell(R).
\end{equation}
Indeed, the function $W(Y)=(\kappa r/d(Y,x_R))^{D-2}$ is harmonic
outside $\overline B(x_R,\kappa r)$ and equals one on the sphere.
For the horizontal diffusion started outside that closed ball,
let $T$ be its first hitting time of the closed ball and $\zeta$
its exit time
from $D_0$. Stopping $W$ at $T\wedge\zeta\wedge N$ gives
\[
 \mathbb P_Y(T\le\zeta,\ T\le N)\le W(Y).
\]
Continuity of paths and passage to the limit as $N\to\infty$ show
that $h(Y)\le W(Y)$. We fix $\kappa$ so that
$(\kappa/b)^{D-2}\le h_0/2$.
Apply optional stopping to $h$ in $V_R$ and use
\eqref{eq:app-central-mass-proof} outside $B(x_R,b\ell(R))$ to obtain
\[
h_0\le\int_{\partial V_R}h\, d\overline\omega_R
 \le\overline\omega_R(\partial V_R\cap B(x_R,b\ell(R)))+h_0/2.
\]
This proves \eqref{eq:app-central-mass}, with $c_0=h_0/2$.

First suppose $I$ is an ordinary selected ball, so that
$Q=q(I)\in\mathcal T$. On $F_{I,J}$ we have
$\delta_0(Y)\simeq\ell(Q)$ and $\dist(Y,Q)\lesssim\ell(Q)$,
hence $\omega^Y(Q)\gtrsim1$ by the nondegeneracy estimate following
\eqref{eq:app-dyadic-green}. The function $Y\mapsto\omega^Y(Q)$ is
bounded and harmonic in a neighborhood of $\overline V_R$.
By the stopped representation following \eqref{eq:app-green-identity}
and Lemma~\ref{lem:app-density},
\begin{equation}\label{eq:app-atom-bound}
 \overline\omega_R(F_{I,J})
 \lesssim \fint_{B_R}\omega^X(Q)\, d X
 \lesssim C_{\rm den}\frac{\mu(Q)}{\mu(R)}.
\end{equation}
Here the intermediate bound follows by integrating
$\one_{F_{I,J}}(Y)\lesssim\omega^Y(Q)$ against $\overline\omega_R$.

Suppose that $F_{I,J}$ has a thin point $Y$ and is assigned to
$P$. Then $\ell(Q)\simeq\delta_0(Y)<C\tau\ell(P)$. Choose $\tau$
so small that $\ell(Q)<\ell(P)$. The retained $Q$ cannot be a
descendant of $P$ and is therefore disjoint from $P$. On the other
hand, $\xi_J\in P$. For $z\in Q$,
\[
d(z,P)\le d(z,\xi_I)+d(\xi_I,Y)+d(Y,\xi_J)
 \lesssim\ell(Q).
\]
Thus $Q\subset\partial_{C\ell(Q)}P$, where we take $\tau$
small enough that $C\ell(Q)<\ell(P)$ for all these pairs.
At a fixed scale the distinct cubes $Q$ are disjoint. Each
occurs for boundedly many $I$, and for each $I$ the eligible
$J$ have comparable radii and disjoint cores near $I^*$.
Only boundedly many generations satisfy
$2^{-k-1}\ell(P)<\ell(Q)\le2^{-k}\ell(P)$. Summing first at
each generation, \eqref{eq:app-two-sided-strip} gives
\[
 \sum_{\substack{(I,J)\ \text{with a thin part}\\
F_{I,J}\ \text{assigned to }P}}
        \mu(q(I))
 \lesssim \sum_{2^{-k}\le C\tau}2^{-k\alpha}\mu(P)
 \lesssim \tau^\alpha\mu(P).
\]
If $I$ belongs only to the cap, then $\delta_0(Y)\ge ca\ell(R)
\ge ca\ell(P)$ throughout $F_{I,J}$. Taking $\tau<ca$ excludes
such pairs from the thin part. Summing \eqref{eq:app-atom-bound}
and using disjointness of $\mathcal F$ proves
\[
 \overline\omega_R(F_{\rm thin}) \lesssim
 \tau^\alpha\sum_{P\in\mathcal F}\frac{\mu(P)}{\mu(R)}
 \lesssim \tau^\alpha,
\]
as required in \eqref{eq:app-thin-mass}.

For any thick point assigned to $P$, including one on the cap,
the unselected ball $J$ with $q(J)\subseteq P$ gives
\[
 \tau\ell(P)\le\delta_0(Y)\lesssim \ell(P) \quad\text{ and }\quad
 \dist(Y,P)\lesssim \ell(P).
\]
Only $C_\tau$ pairs can occur here. Indeed, their centers are in
$B(x_P,C\ell(P))$, and the disjoint Whitney cores have radii at
least $c\tau\ell(P)$. For ordinary selected $I$ we have
$\ell(q(I))\lesssim\ell(P)$, so \eqref{eq:app-atom-bound} gives
\[
 \sum_{\substack{(I,J)\ \text{assigned to }P\\
I\ \text{ordinary},\ F_{I,J}\ \text{meets the thick part}}}
 \overline\omega_R(F_{I,J})\le C_\tau\frac{\mu(P)}{\mu(R)} .
\]
If a cap-only pair occurs, then $ca\ell(R)\le\delta_0(Y)\lesssim
\ell(P)$. In that case the entire cap-only part assigned to $P$
has mass at most $1\le C_a\mu(P)/\mu(R)$. Summing these bounds over
the other stops proves \eqref{eq:app-other-face-mass}.

Finally let $P$ be a jump stop. In its sibling group there is a
blue cube $P_*$ with $|u(X_{P_*})-a_R|>\varepsilon/4$.
For any thick $Y$ assigned to $P$ we have
\[
 \tau\ell(P_*)\le\delta_0(Y)\lesssim \ell(P_*) \quad\text{ and }\quad
d(Y,x_{P_*})\le\dist(Y,P)+\diam\widehat P\lesssim\ell(P_*).
\]
Hence $Y\in\mathcal O_{P_*}$ if we take $c_1\le\tau$ and $C_1$
large enough in Lemma~\ref{lem:app-admissible-geometry}. Since
$X_{P_*}\in\mathcal O_{P_*}$ as well,
\[
 |u(Y)-a_R|\ge |u(X_{P_*})-a_R|-|u(Y)-u(X_{P_*})|
 \ge(1/4-c_{\rm osc})\varepsilon.
\]
Taking $c_{\rm osc}\le1/8$ proves \eqref{eq:app-jump-face-value}.
This explains why a jump group must consist entirely of admissible
blue cubes.
\end{proof}

\begin{lemma}
\label{lem:app-averaged-green}
With $V_R$ as above, put
$\overline G_R(Y)=\fint_{B_R}G_{V_R}(X,Y)\, d X$.
Then
\begin{equation}\label{eq:app-averaged-green}
 \mu(R)\overline G_R(Y)\lesssim \delta_E(Y),\quad Y\in V_R.
\end{equation}
\end{lemma}

\begin{proof}
Put $\rho=c_\kappa\ell(R)$. If $d(Y,X_R)\ge2\rho$, the integrand
$d(X,Y)^{2-D}$ is at most $\rho^{2-D}$ on $B_R$.
Otherwise $B_R\subset B(Y,3\rho)$ and
\[
 \fint_{B_R}d(X,Y)^{2-D}\,dX
\lesssim \rho^{-D}\int_0^{3\rho}t^{2-D}t^{D-1}\,dt
\lesssim \rho^{2-D}.
\]
Set $r=\ell(R)$. By \eqref{eq:app-green-basic},
\[
 \mu(R)\overline G_R(Y)\lesssim r^{D-1}(\kappa r)^{2-D}
 =\kappa^{2-D}r.
\]
This proves the bound by $C\delta_0(Y)$ whenever
$\delta_0(Y)\ge c'\kappa r$ or $Y$ lies in the cap, since on
the cap $\delta_0(Y)\gtrsim ar$. Here $c'>0$ may be taken as
small as necessary. At any remaining $Y$ there is an ordinary
selected ball $I$ with $Y\in I^*$ and $Q=q(I)\in\mathcal T$.
Let $C_G$ be the enlargement required by \eqref{eq:app-dyadic-green}
for its Whitney geometry. We have
\[
C_G\ell(Q)\le C_G C\delta_0(Y)<C_G Cc'\kappa r
 <c\kappa r\le\delta_0(X)\le d(X,x_Q),
 \quad X\in B_R
\]
if $c'$ is small enough. Domain monotonicity,
\eqref{eq:app-dyadic-green} and \eqref{eq:app-density-pole} give
\[
G_{V_R}(X,Y)\le G_{D_0}(X,Y)
\lesssim \frac{\ell(Q)}{\mu(Q)}\omega^X(Q)
\lesssim \frac{\delta_0(Y)}{\mu(R)}.
\]
Average in $X$ and use $\delta_0(Y)\simeq\delta_E(Y)$ on both
the cap and all ordinary selected balls. This proves
\eqref{eq:app-averaged-green}.
\end{proof}

\begin{lemma}
\label{lem:app-energy-alternative}
There is a structural $c_{\rm stop}>0$ with the following property.
If a blue root $R$ satisfies
\begin{equation}\label{eq:app-small-other-residual}
 \mu(G_R)<c_{\rm stop}\mu(R) \quad\text{ and }\quad
 \sum_{P\in\mathcal F_R^{\rm other}}\mu(P)<c_{\rm stop}\mu(R),
\end{equation}
then a finite truncation can be chosen so that
\begin{equation}\label{eq:app-root-energy}
 \varepsilon^2\mu(R)
\lesssim \int_{V_R}|\nH u|^2\delta_E\, d p.
\end{equation}
The sets $V_R$ arising from any finite collection of distinct
blue roots have bounded overlap, with a bound independent
of the chosen truncations and of any root-packing estimate.
\end{lemma}

\begin{proof}
Fix $\tau>0$ so that $C\tau^\alpha\le c_0/4$ in
\eqref{eq:app-thin-mass}. Then choose $c_{\rm stop}>0$ so that
$3C_\tau c_{\rm stop}\le c_0/4$ in \eqref{eq:app-other-face-mass}.
Write $A_m$ for the union of the members of $\mathcal T_R$ of depth
$m$. The exact Borel partitions give
\[
A_m=R\setminus
 \bigcup_{\substack{P\in\mathcal F_R\\
                    \ell(P)\ge\gamma^m\ell(R)}}P
 \ \downarrow\ G_R .
\]
By \eqref{eq:app-small-other-residual} we can choose $m$ with
$\mu(A_m)<2c_{\rm stop}\mu(R)$. Truncating at that depth gives
\[
 \sum_{P\in\mathcal F^{\rm other}}\mu(P)
 \le \sum_{P\in\mathcal F_R^{\rm other}}\mu(P)+\mu(A_m)
 <3c_{\rm stop}\mu(R).
\]
Consequently the thick portion assigned to jump stops has averaged
exit probability at least $c_0-c_0/4-c_0/4=c_0/2$ by
Lemma~\ref{lem:app-central-boundary}. From \eqref{eq:app-jump-face-value}
we conclude that
\[
 \int_{\partial V_R}|u-a_R|^2\, d\overline\omega_R
       \ge(c_0/128)\varepsilon^2.
\]
The root is blue and $B_R\subset\mathcal O_R$, so
$\fint_{B_R}|u-a_R|^2\le c_{\rm osc}^2\varepsilon^2$.
Choose $c_{\rm osc}$ small enough that $c_{\rm osc}^2\le c_0/256$.
Averaging \eqref{eq:app-green-identity} gives
\[
 2\int_{V_R}|\nH u|^2\overline G_R\, d p
 =\int_{\partial V_R}|u-a_R|^2\, d\overline\omega_R
       -\fint_{B_R}|u-a_R|^2\, d p
 \ge(c_0/256)\varepsilon^2.
\]
Multiplication by $\mu(R)$ and
Lemma~\ref{lem:app-averaged-green} prove
\eqref{eq:app-root-energy}.

For a fixed graph forest and a fixed side, distinct blue trees
have no nodes in common. Every ordinary selected ball with
$q(I)=P$ lies, after inflation, in $\mathcal O_P$. The cap at
$R$ also lies in $\mathcal O_R$. Hence for any finite family of roots
and any truncations,
\[
 \sum_R\one_{V_R}
 \le\sum_R\ \sum_{P\in\mathcal T_R}\one_{\mathcal O_P}
\lesssim 1
\]
by Lemma~\ref{lem:app-admissible-geometry}. Its overlap bound
even allows us to sum over both sides and all original trees.
\end{proof}

\begin{proposition}
\label{prop:app-model-packing}
For either side of any admissible model forest there is a
partition into red singletons and coherent blue trees
$\{\mathcal T_R\}$. With $a_R=u(X_R)$, these satisfy
\eqref{eq:app-model-approximation} and, for every model cube $P_0$,
\begin{equation}\label{eq:app-model-packing}
 \sum_{\substack{R\subset P_0\\R\ {\rm blue\ root}}}\mu(R)
 +\sum_{\substack{P\subset P_0\\P\ {\rm red}}}\mu(P)
\lesssim \varepsilon^{-2}\mu(P_0).
\end{equation}
All parameters depend only on the quantitative
data, apart from the displayed dependence on $\varepsilon$.
\end{proposition}

\begin{proof}
The construction gives \eqref{eq:app-model-approximation}, and
\eqref{eq:app-red-model-packing} deals with the red cubes.
For a blue root satisfying \eqref{eq:app-small-other-residual}
take $V_R$ as in Lemma~\ref{lem:app-energy-alternative}. For
every other blue root put $V_R=\varnothing$. Thus
\[
 \mu(R)\le c_{\rm stop}^{-1}
 \bigg[\mu(G_R)+\sum_{P\in\mathcal F_R^{\rm other}}\mu(P)\bigg]
 +C\varepsilon^{-2}\int_{V_R}|\nH u|^2\delta_E\,dp.
\]
Let $\mathcal R$ be any finite family of blue roots below $P_0$.
If $\mathcal R$ is nonempty, a witness gives $q\in E$ with
$d(q,x_{P_0})\lesssim\ell(P_0)$. All the $V_R$ in the sum lie in
$B(q,C\ell(P_0))$. Disjointness of the $G_R$,
\eqref{eq:app-other-model-packing}, and bounded overlap yield
\[
 \begin{aligned}
 \sum_{R\in\mathcal R}\mu(R)
 &\lesssim \mu(P_0)+\varepsilon^{-2}\mu(P_0)
 +\varepsilon^{-2}\int_{B(q,C\ell(P_0))\setminus E}
             |\nH u|^2\delta_E\,dp
 \lesssim \varepsilon^{-2}\mu(P_0)
 \end{aligned}
\]
by \eqref{eq:app-ambient-energy}. Taking the supremum over finite
families proves \eqref{eq:app-model-packing}.

We collect the choices of constants. First fix $L_*$,
the grid and Whitney parameters, $b,\kappa,a,A$, and the density
threshold $M$. The thin part estimate uses only these constants,
the strip estimate on $\Gamma$, and comparison on $D_0$. In
particular, its constant is independent of how the blue trees
are chosen. It determines $\tau$, after which we choose
$c_{\rm stop}$ and $c_{\rm osc}$. Take $c_1$ small and $C_1$
large in Lemma~\ref{lem:app-admissible-geometry} to include the
ordinary balls, the cap, the thick parts for all siblings, and
the Whitney balls on $\Hn\setminus E$ used below. For the last
family the required distance and depth ratios use only the Whitney
and dyadic constants, as we verify below. The curves in the graph
domains now fix the corresponding $c_2,C_2$. Finally choose $K$
large and $\eta$ small in terms of these constants. Require also that
$\eta$ be less than one eighth of the separation constant of the
boundary grid.
Apply Proposition~\ref{prop:app-corona-input} at this choice of
parameters.
The independence of $L_*$ from this pair is essential here.
All choices are independent of $\varepsilon$.
\end{proof}

\subsection{Pullback of model labels}

We next transfer the two families of model trees to the original
grid. The assignment $Q\mapsto P_Q$ preserves scales but need
not preserve containment. Thus even if a model cube and its
parent have the same label, a change of label can occur on the
corresponding edge of the original grid. We will charge these
additional changes to thin strips along the boundaries of
model tree roots.
For each original corona tree $\mathcal S$, apply the model stopping
construction on both sides of $\Gamma_{\mathcal S}$. Write
$\mathcal R_{\mathcal S}^\pm$ for its blue tree roots and
$\mathcal B_{\mathcal S}^\pm$ for its red cubes.
Proposition~\ref{prop:app-model-packing} gives, for every
$P_0\in\cD_{\Gamma_{\mathcal S}}$,
\begin{equation}\label{eq:app-model-budget-used}
 \sum_{\substack{R\in\mathcal R_{\mathcal S}^\pm\\R\subseteq P_0}}
          \sigma_{\Gamma_{\mathcal S}}(R)
 +\sum_{\substack{P\in\mathcal B_{\mathcal S}^\pm\\P\subseteq P_0}}
          \sigma_{\Gamma_{\mathcal S}}(P)
 \leq A_\varepsilon\sigma_{\Gamma_{\mathcal S}}(P_0),
 \quad A_\varepsilon \lesssim \varepsilon^{-2}.
\end{equation}
Take $A_\varepsilon\ge1$. An admissible top below $P_0$ is counted
as a red cube or a blue root. Give each blue node the identity of its
model tree and the corresponding value $a_R$. For $Q\in\mathcal S$,
mark $Q$ red if $P_Q$ is red on either side. Otherwise use the
ordered pair of the two tree identities at $P_Q$ as its label.
Two different trees may give the same numerical value.

\begin{lemma}
\label{lem:app-label-transfer}
The original corona can be refined into a family $\mathfrak T$ of
coherent blue trees and a family $\mathcal B_*$ of red cubes such that
\begin{equation}\label{eq:app-common-grid-packing}
 \sum_{\substack{T\in\mathfrak T\\Q(T)\subseteq Q_0}}
       \sigma_E(Q(T))
 +\sum_{\substack{Q\in\mathcal B_*\\Q\subseteq Q_0}}
       \sigma_E(Q)
 \lesssim A_\varepsilon\sigma_E(Q_0),
 \quad Q_0\in\cD(E).
 \end{equation}
Every $T\in\mathfrak T$ lies in one original tree $\mathcal S$ and
has two constants $a_T^+,a_T^-$. On the prescribed observation
region on either side at every $Q\in T$,
\begin{equation}\label{eq:app-pulled-approximation}
 |u-a_T^\pm|\leq\varepsilon/2.
\end{equation}
The family $\mathcal B_*$ includes the original geometrically bad
cubes.
\end{lemma}

\begin{proof}
Fix first one $\mathcal S$ and suppress its subscript. At scale
$t$, the points $x_Q$ are $c t$-separated. Choosing
$\eta<c/8$ in \eqref{eq:app-nearest-model-point} makes the points
$y_Q$ uniformly $t$-separated as well. Thus the map $Q\mapsto P_Q$
has bounded multiplicity at each scale, and
$\sigma_E(Q)\simeq t^s\simeq\sigma_\Gamma(P_Q)$.

Fix $Q_0\in\mathcal S$ and let $\mathcal P_0$ be the family of
model cubes at scale $\ell(Q_0)$ containing some $P_Q$ with
$Q\in\mathcal S$, $Q\subseteq Q_0$. Since
$d(x_{P_Q},x_{Q_0})\lesssim \ell(Q_0)$ by
\eqref{eq:app-nearest-model-point}, their centers are separated
at scale $\ell(Q_0)$ in a fixed multiple of the ball of $Q_0$.
Hence
\[
 \#\mathcal P_0\lesssim1,\quad
 \sum_{P_0\in\mathcal P_0}\sigma_\Gamma(P_0)\lesssim\sigma_E(Q_0).
\]
For this estimate only, cut each model tree at the level of
$\mathcal P_0$ and give each inherited piece a separate identity,
keeping its numerical constant. Every old distinction persists.
Each $P_0\in\mathcal P_0$ contributes at most one new root per
side, so the added cost is $O(\sigma_E(Q_0))$. For $Q\subsetneq Q_0$
these subgrids contain both $\widehat{P_Q}$ and $P_{\widehat Q}$.
Bounded multiplicity and \eqref{eq:app-model-budget-used} give
\[
 \sum_{\substack{Q\in\mathcal S,\ Q\subseteq Q_0\\ Q\ {\rm red}}}
       \sigma_E(Q)
 \lesssim A_\varepsilon
 \sum_{P_0\in\mathcal P_0}\sigma_\Gamma(P_0)
 \lesssim A_\varepsilon\sigma_E(Q_0).
\]

We check label changes between $Q$ and its parent $\widehat Q$ when
both lie in $\mathcal S$. It is enough to consider one component
of the pair label. Put
\[
I=P_{\widehat Q} \quad\text{ and }\quad J=\widehat{P_Q}.
\]
They have the same scale, and
\[
d(x_I,x_J)\le d(x_I,x_{\widehat Q})+d(x_{\widehat Q},x_Q)
              +d(x_Q,y_Q)+d(y_Q,x_J)\lesssim\ell(\widehat Q).
\]
They belong to the admissible forest since $J$ is an ancestor
of $P_Q$ at or below the admissible top generation. The local
cut retains both for $Q\subsetneq Q_0$.
If any of $P_Q,I,J$ is red, charge $Q$ to one such cube. Scale
comparability, separation, and the uniform bound on the number of children make
each charge bounded in multiplicity. Otherwise, if the labels
of $P_Q$ and $J$ differ, $P_Q$ is a model tree root. Indeed, a
node other than the root has its parent in the same tree.
Bounded multiplicity again controls this charge.

It remains to consider blue $I,J$ with different tree identities.
Let $R$ be the root of smaller side length, breaking ties by a
fixed ordering. One of $I,J$ lies in $R$. If the other met $R$,
it too would be contained in $R$, and the chain from it to its
own root would contain the node $R$. This contradicts disjointness
of the two trees. As $y_Q\in P_Q\subseteq J$ and both $I$ and $J$
are within distance $C\ell(Q)$ of $y_Q$, we obtain
\[
 \max\{\dist(y_Q,R),\dist(y_Q,\Gamma\setminus R)\}
 \le C\ell(Q).
\]

At a fixed scale $t=\ell(Q)$ the surface balls
$B_\Gamma(y_Q,c't)=\Gamma\cap B(y_Q,c't)$ charged to $R$ are
pairwise disjoint for small fixed $c'>0$. Each lies in the strip
$\partial_{(C+2c')t}R$ when $(C+2c')t<\ell(R)$. At the remaining
comparable scales ordinary ADR packing suffices. Thus by
\eqref{eq:app-two-sided-strip},
\[
 \sum_{\substack{Q\text{ charged to }R\\
                 2^{-k-1}\ell(R)<\ell(Q)\le 2^{-k}\ell(R)}}
       \sigma_E(Q)
 \lesssim 2^{-k\alpha}\sigma_\Gamma(R),\quad k\ge0,
\]
since each interval contains only boundedly many generations.
Summing the geometric series for each root in the localized subgrids, then
applying \eqref{eq:app-model-budget-used}, gives a bound
$C A_\varepsilon\sigma_E(Q_0)$ for the changes in this component.
Repeat for the other side, and let $\mathcal L$ denote the family
of blue children of blue parents in $\mathcal S$ whose original
pair labels differ from those of their parents. We have proved
\[
 \sum_{\substack{Q\in\mathcal L\\Q\subsetneq Q_0}}\sigma_E(Q)
 \lesssim A_\varepsilon\sigma_E(Q_0).
\]

Refine $\mathcal S$ as follows. Start a blue tree at each available
blue top. Continue below a blue node only if all its children in
$\mathcal S$ are blue and have the same pair label as the node.
Otherwise stop all its children. Start new blue trees at the blue
children and keep red children as singletons. Below a red node,
its available blue children also start new trees. This produces
coherent trees. A node with no children in $\mathcal S$ creates no new root in
$\mathcal S$. At each stopped internal blue node, an offending child
is red or changes identity. The sum of the measures of all its
siblings and itself is its parent's measure, at most a fixed multiple
of the offending child's measure by ADR and the fixed scale ratio.
Blue children of a red node cost at most the measure of that red
node. For a local test at $Q_0$ the only exceptional edge enters
$Q_0$ itself. Writing $\mathfrak T(\mathcal S)$ for the resulting
trees, we get
\[
 \begin{aligned}
 \sum_{\substack{T\in\mathfrak T(\mathcal S)\\Q(T)\subseteq Q_0}}
       \sigma_E(Q(T))
 &\lesssim \sigma_E(Q_0)
 +\sum_{\substack{Q\in\mathcal S,\ Q\subseteq Q_0\\Q\ {\rm red}}}
      \sigma_E(Q)
 +\sum_{\substack{Q\in\mathcal L\\Q\subsetneq Q_0}}\sigma_E(Q)
 \lesssim A_\varepsilon\sigma_E(Q_0).
 \end{aligned}
\]
Each refined tree has one pair of labels. Equation
\eqref{eq:app-model-approximation} and $c_{\rm osc}\le1/8$ give
\eqref{eq:app-pulled-approximation}.

Finally, let $Q_0\in\cD(E)$ be arbitrary. By coherence, an
original tree meeting the descendants of $Q_0$ either has top
in $Q_0$ or contains $Q_0$ itself. At most one tree of the latter
kind has top strictly above $Q_0$. Use the preceding local estimate
for that tree and the estimate at the respective tops for the
others. Including the original bad cubes, the left side of
\eqref{eq:app-common-grid-packing} is bounded by
\[
C A_\varepsilon \bigg[
 \sigma_E(Q_0)+
 \sum_{Q_{\mathcal S}\subseteq Q_0}\sigma_E(Q_{\mathcal S})+
 \sum_{\substack{Q\in\mathcal B\\Q\subseteq Q_0}}\sigma_E(Q)
 \bigg]\lesssim A_\varepsilon\sigma_E(Q_0)
\]
by \eqref{eq:app-corona-packing}.
\end{proof}

\subsection{Whitney balls and changes of tree}

Apply Lemma~\ref{lem:whitney} to $\Omega=\Hn\setminus E$ with
a fixed small Whitney parameter $\tau_W$. Write $r_I=\tau_W d_I$
and $I^*=B(p_I,2r_I)$. On $I^*$ we have $\delta_E\simeq r_I$ and,
by \eqref{eq:whitneyderiv}, $|\nH\eta_I|\lesssim r_I^{-1}$.
If $E$ is bounded, declare all balls with $r_I\ge c_b\diam E$
red, where $0<c_b<1$ is fixed. They will be estimated separately.
For every remaining ball choose a nearest point $e_I\in E$
to its center and take
$Q(I)$ to be the cube containing $e_I$ in the first generation with
side length at most $r_I$. Thus $\ell(Q(I))\simeq r_I$. All centers
with the same carrier $Q(I)$ lie in $B(x_{Q(I)},C\ell(Q(I)))$.
Their disjoint Whitney cores have radii comparable to $\ell(Q(I))$,
so each carrier receives at most a fixed number of balls.

If $Q(I)\in\mathcal B_*$, call $I$ red. Otherwise let $T(I)$ be
its refined blue tree. Put $Q=Q(I)\in\mathcal S$ and $\Gamma=\Gamma_{\mathcal S}$.
For $Y\in I^*$, $d(Y,x_Q) \lesssim \ell(Q)$ and
$c\ell(Q)\le\delta_E(Y)\le C\ell(Q)$. A nearest point of $E$ to $Y$
lies in the bilateral comparison ball. By \eqref{eq:app-bilateral}
it has distance at most $\eta\ell(Q)$ from $\Gamma$. Thus
$\delta_\Gamma(Y)\le\delta_E(Y)+\eta\ell(Q)$, so a nearest graph
point also lies in that comparison ball for the fixed large $K$.
The other half of \eqref{eq:app-bilateral} gives
$\delta_E(Y)\le\delta_\Gamma(Y)+\eta\ell(Q)$. With $\eta<c/2$ we
obtain, uniformly on $I^*$,
\[
 (c/2)\ell(Q)\le\delta_\Gamma(Y)\le(C+1)\ell(Q) \quad\text{ and }\quad
d(Y,x_{P_Q})\lesssim \ell(Q).
\]
Consequently the connected ball $I^*$ lies on a single side of
$\Gamma$ and in the prescribed observation region on that side at
$P_Q$. Set $a_I$ equal to the corresponding $a_{T(I)}^+$ or
$a_{T(I)}^-$. Lemma~\ref{lem:app-label-transfer} now yields
\begin{equation}\label{eq:app-physical-blue-error}
 |u-a_I|\leq\varepsilon/2\quad\hbox{on }I^*,
 \quad I\text{ blue}.
\end{equation}

Let $\mathcal J$ consist of every red ball, every ball whose
enlargement meets a red enlargement, and both members of every
pair of blue balls with intersecting enlargements and distinct
refined trees. The caps served only to estimate the energy on
the graph domains. They have no role in this partition of unity.

\begin{lemma}
\label{lem:app-physical-interfaces}
For $q\in E$ and $r>0$,
\begin{equation}\label{eq:app-interface-packing}
 \sum_{\substack{I\in\mathcal J\\I^*\cap B(q,r)\ne\varnothing}}
r_I^s\lesssim A_\varepsilon r^s.
\end{equation}
At every point outside $\bigcup_{I\in\mathcal J}I^*$, all indices
with $\eta_I>0$ are blue and their constants $a_I$ coincide.
\end{lemma}

\begin{proof}
We first dispose of the large red balls when $E$ is bounded. At
each scale $t\le r_I<2t$ with $2t\ge c_b\diam E$, all their
centers lie in $B(q,Ct)$, so there are at most $C$ such balls by
Whitney separation. The same bound holds for their neighbors.
If an enlarged ball meets $B(q,r)$, its radius is at most $Cr$
by the depth bound, and the same holds for its neighbors. Thus
the additional cost from these balls and their neighbors is
\[
C\sum_{\substack{t\in 2^{\mathbb Z}\\
c_b\diam E/2\le t\le Cr}}t^s\lesssim r^s.
\]
For all other balls we can use the associated dyadic cubes.
Each red ball has only boundedly many neighbors, of comparable
size, and each carrier receives boundedly many balls. Their cost
is therefore controlled by the red cubes in
\eqref{eq:app-common-grid-packing}, localized as explained below.

Consider two intersecting blue enlargements with different refined
roots. Their radii are comparable, say to $t$, their anchors are
at distance at most $Ct$, and their dyadic carrier cubes have scales
comparable to $t$. Charge the pair to the smaller root $R$, breaking
ties by a fixed ordering.
One carrier is contained in $R$, hence $t\lesssim \ell(R)$. When
$t\ge c_{\rm sep}\ell(R)$, there are a bounded number of generations and
both centers lie in $B(x_R,C'\ell(R))$. Whitney separation and the
bounded number of neighbors give total cost $C\sigma_E(R)$. Choose
$c_{\rm sep}$ small enough that for $t<c_{\rm sep}\ell(R)$ both carriers are strictly
finer than $R$. If the other carrier met $R$, it would be contained
in $R$, and its ancestor path to its own root would contain $R$.
Distinct trees are disjoint, so this is impossible even if the
carriers have different generations.
In particular, each of the two anchors $e$ satisfies
\[
 \max\{\dist(e,R),\dist(e,E\setminus R)\}\le Ct.
\]
Decrease $c_{\rm sep}$ if necessary so that $(C+1)t<\ell(R)$ in the
fine-scale case. The surface balls of radius $ct$ around these
anchors lie in $\partial_{(C+1)t}R$ and have bounded overlap at
scale $t$. Indeed, the Whitney centers associated to balls
covering a fixed boundary point are $ct$-separated in an ambient
ball of radius $Ct$. ADR and \eqref{eq:app-two-sided-strip} give
\begin{equation}\label{eq:app-physical-strip-charge}
 \sum_{\substack{I\text{ charged to }R\\r_I\simeq2^{-k}\ell(R)}}
r_I^s\lesssim 2^{-k\alpha}\sigma_E(R).
\end{equation}
Each ball has boundedly many neighbors, so the sum over pairs
has the same bound. Summing in $k$ gives cost $C\sigma_E(R)$.

To localize, $Y\in I^*\cap B(q,r)$ has $\delta_E(Y)\le r$, hence
$r_I \lesssim r$ and $d(e_I,q) \lesssim r$. These bounds, with adjusted
constants, hold also for any neighbor used to classify $I$. Balls at
scales from $c r$ to $Cr$ cost $O_c(r^s)$ by ambient separation.
To handle smaller balls, choose a generation with side length
between $r$ and $\gamma^{-1}r$, using the top if $E$ is bounded
and this scale exceeds $\ell(E)$. Denote by $\mathcal Q_r$ all
cubes at that generation meeting $B(q,C'r)$. Taking $c$ small
and $C'$ large ensures that the carriers of all remaining balls
and their relevant neighbors lie below these cubes. At the top
this is automatic. The cubes are disjoint, so
$\sum_{S\in\mathcal Q_r}\sigma_E(S)\lesssim r^s$.
Cut the trees at this generation for counting purposes, giving
each inherited piece a separate identity. Different trees remain
distinct. Apply the preceding charging rule anew to the cut trees.
A pair is now charged to a root below a member of $\mathcal Q_r$,
even if both original roots were much larger than $r$.
Summing \eqref{eq:app-physical-strip-charge} and adding the red
balls and their neighbors gives
\[
 \begin{aligned}
 \sum_{\substack{I\in\mathcal J\\ I^*\cap B(q,r)\ne\varnothing}}r_I^s
 &\lesssim r^s+\sum_{S\in\mathcal Q_r} \bigg[
 \sigma_E(S)+\sum_{Q(T)\subseteq S}\sigma_E(Q(T))
       +\sum_{\substack{Q\in\mathcal B_*\\Q\subseteq S}}\sigma_E(Q) \bigg]
\lesssim A_\varepsilon r^s.
 \end{aligned}
\]
The first term in brackets allows for the cut itself, and the
last line follows from \eqref{eq:app-common-grid-packing}. This
proves \eqref{eq:app-interface-packing}.

Finally, suppose that two blue balls in the same refined tree
have intersecting enlargements $I^*$ and $J^*$. Both enlargements
miss the graph associated with the tree. Since $I^*\cup J^*$ is
connected, they lie on the same side of the graph and are assigned
the same constant.
At a point outside the indicated union there are no red supports
and no different refined tree identities among the active supports.
This proves the last assertion.
\end{proof}

\subsection{Proof of Theorem~\ref{thm:URAPP}}
Define on $\Omega$
\[
 \Phi=\sum_{I\ {\rm blue}}\eta_I a_I
             +\sum_{I\ {\rm red}}\eta_I u.
\]
The sum is locally finite, so $\Phi\in\mathscr{C}^\infty(\Omega)$.
By \eqref{eq:app-physical-blue-error},
\[
 |u-\Phi|\le\sum_{I\ {\rm blue}}\eta_I|u-a_I|
 \le(\varepsilon/2)\sum_{I\ {\rm blue}}\eta_I
 \le\varepsilon/2.
\]

Set $\theta_{\rm red}=\sum_{I\ {\rm red}}\eta_I$. Differentiating
$\Phi=u+\sum_{I\ {\rm blue}}\eta_I(a_I-u)$ gives the exact identity
\[
 \nH\Phi=\theta_{\rm red}\nH u
              +\sum_{I\ {\rm blue}}(a_I-u)\nH\eta_I.
\]
Only indices with $\eta_I>0$ contribute, since a smooth
nonnegative function has zero derivative at every zero. If all
such indices are blue with a common constant, the sum on the
right vanishes because $\sum_I\nH\eta_I=0$. Otherwise each
contributing blue ball meets, after enlargement, either a red
one or a blue one with a different constant. The latter must
belong to a different tree by the proof of
Lemma~\ref{lem:app-physical-interfaces}. In both cases the
contributing blue indices lie in $\mathcal J$. Thus
\eqref{eq:app-physical-blue-error} and
\eqref{eq:whitneyderiv} give
\begin{equation}\label{eq:app-final-pointwise}
 |\nH\Phi|
 \leq \one_{\bigcup_{I\ {\rm red}}I^*}|\nH u|
       +C\varepsilon\sum_{I\in\mathcal J}r_I^{-1}\one_{I^*}.
\end{equation}

Fix $q\in E$ and $r>0$, and write
$\mathcal W_r=\{I:I^*\cap B(q,r)\ne\varnothing\}$.
Their enlargements lie in $B(q,Cr)$.
On a Whitney enlargement, $\delta_E\simeq r_I$ and
$|I^*|\simeq r_I^D$, whence
\[
 \int_{I^*}\delta_E^{-1}\,dp \lesssim r_I^{D-1}= r_I^s.
\]
Cauchy--Schwarz, the ambient energy estimate
\eqref{eq:app-ambient-energy}, and
\eqref{eq:app-interface-packing} imply
\begin{align*}
 \int_{B(q,r)\cap\bigcup_{I\ {\rm red}}I^*}|\nH u|\,dp
 &\leq
 \biggl(\int_{B(q,Cr)\setminus E}|\nH u|^2\delta_E\,dp\biggr)^{1/2}
 \biggl(\sum_{\substack{I\in\mathcal W_r\\I\ {\rm red}}}
                    \int_{I^*}\delta_E^{-1}\,dp\biggr)^{1/2}\\
 &\lesssim A_\varepsilon^{1/2}r^s
 \lesssim \varepsilon^{-1}r^s.
\end{align*}
The other term in \eqref{eq:app-final-pointwise} satisfies
\[
 \varepsilon\int_{B(q,r)\setminus E}
             \sum_{I\in\mathcal J}r_I^{-1}\one_{I^*}\,dp
\lesssim \varepsilon
          \sum_{I\in\mathcal J\cap\mathcal W_r}r_I^s
\lesssim \varepsilon A_\varepsilon r^s
\lesssim \varepsilon^{-1}r^s.
\]
This proves the two bounds of Definition~\ref{def:CME} on $\Hn\setminus E$ after applying the construction to
$u/\|u\|_\infty$ and multiplying the result by $\|u\|_\infty$.
For $u=0$ take $\Phi=0$.

Finally, if $\Omega_0$ is any open set with $\partial\Omega_0=E$,
then $\Omega_0$ is both open and relatively closed in $\Hn\setminus E$.
The extension by zero of a bounded harmonic function on $\Omega_0$
is therefore locally harmonic at every point of $\Hn\setminus E$
and has the same supremum norm. Restricting its approximant to
$\Omega_0$ can only decrease the variation integral in each ball.
This proves Theorem~\ref{thm:URAPP}.

\section{Corona decomposition}\label{sec:corona}

\begin{theorem}\label{thm:corona}
Let $\Omega \subset \Hn$, $n \ge 2$, be an open set with ADR boundary satisfying the corkscrews condition. Then there exists
$\varepsilon_0 \in(0, 1)$ such that the harmonic measure admits a corona decomposition under either of the following hypotheses:
\begin{enumerate}
\item \label{cor:hyp-cme} every bounded harmonic function satisfies Carleson measure estimates;

\item \label{cor:hyp-app} every bounded harmonic function is $\varepsilon_0$-approximable.
\end{enumerate}
\end{theorem}

Following the strategy of \cite[Proposition~3.1]{GMT}, we first
consider poles whose harmonic measures concentrate on pairwise
disjoint boundary sets. Lemmas~\ref{lem:cor-two-ball} and
\ref{lem:cor-localization} produce a single bounded harmonic
function with a prescribed oscillation near each pole. These lemmas
use neither analytic hypothesis. In Lemma~\ref{lem:cor-concentration}
we obtain the same packing estimate in two ways, using either the
energy of this function or the variation of a Sobolev approximant.
From that point on, Proposition~\ref{prop:cor-from-packing} uses only
the packing estimate and the geometric hypotheses on $\Omega$.

\subsection{A test function at a single pole}

Fix $\Lambda$ in \eqref{eq:cor-poincare} for both exponents.
By interior Harnack we may choose $0<b_0<1/(8\Lambda)$ and
$C_{\rm Har}\ge1$ so that, for every $p\in\Omega$ and every
nonnegative harmonic function $h$ on $B(p,\delta(p)/2)$,
\[
 \sup_{B(p,\Lambda b_0\delta(p))}h\le C_{\rm Har}h(p).
\]

\begin{lemma}
\label{lem:cor-two-ball}
There are constants $0<a<1$ and $0<\beta<b_0$, depending only on
the structural parameters, with the following property. For $p\in\Omega$
write $d_p=\delta(p)$ and assume $d_p\le\diam E$ if $E$ is
bounded. There is $g_p\in \mathscr{C} (\Hn)$, $0\le g_p\le1$, harmonic
in $\Omega$, vanishing at infinity, and satisfying
\begin{equation}\label{eq:cor-potential-representation}
 g_p(X)=\int_Eg_p\,d\omega_\Omega^X, \quad X\in\Omega.
\end{equation}
Two balls $W_p^\pm\subset W_p=B(p,b_0d_p)$, each of radius
$\beta d_p$, satisfy
\begin{equation}\label{eq:cor-two-ball-gap}
 (g_p)_{W_p^+}-(g_p)_{W_p^-}\ge a.
\end{equation}
The constants are uniform over the components of $\Omega$.
\end{lemma}

\begin{proof}
Choose $y\in E$ with $d(p,y)=d_p$. We shall fix $0<\rho<1/2$
at the end of the proof.
Put $\mu=\sigma|_{E\cap\overline B(y,\rho d_p)}$ and
\[
 g_p(X)=c_*\rho^{D-2}d_p^{D-2}\frac1{\mu(E)}
              \int\mathcal G(Z^{-1}X)\,d\mu(Z).
\]
As in \eqref{eq:cor-potential-bounds},
\[
 \mu(E)\simeq(\rho d_p)^s \quad \text{ and }\quad
 \sup_X\int\mathcal G(Z^{-1}X)\,d\mu(Z)\lesssim\rho d_p.
\]
Since $D-2+1=s$, we may choose $c_*>0$ independently of $\rho$
so that $0\le g_p\le1$. The same annular estimate gives continuity.
The source is a compact subset of $E$, so $g_p$ is harmonic in
$\Omega$ and vanishes at infinity. For $X\in\Omega$ stop the
diffusion on leaving $\Omega\cap B(y,R)$, with $R>d(X,y)$.
Counting simultaneous exits with exits through the outer sphere
gives
\[
 0\le g_p(X)-
 \mathbb E_X[g_p(Z_{\tau_\Omega})\one_{\{\tau_\Omega<\tau_{B(y,R)}\}}]
 \le\sup_{\partial B(y,R)}g_p.
\]
The right-hand side tends to zero and the events increase to
$\{\tau_\Omega<\infty\}$. This proves
\eqref{eq:cor-potential-representation}, allowing for escape to infinity.

Translate $y$ to the identity and dilate by $d_p^{-1}$.
Write $p'=\delta_{1/d_p}(y^{-1}p)$ and let $\nu$ be the image of
$\mu/\mu(E)$ under the same map. Thus $\|p'\|_K=1$ and
$\supp\nu\subset\overline B(0,\rho)$. Homogeneity gives
\[
 \bigg|\frac{g_p(y\delta_{d_p}X)}{c_*\rho^{D-2}}-\mathcal G(X)\bigg|
 \le\int|\mathcal G(Z^{-1}X)-\mathcal G(X)|\,d\nu(Z)\le C\rho,
 \quad X\in B(p',b_0).
\]
The last bound follows from smoothness in Euclidean coordinates
on a compact set separated from the singularity. In fact,
$|z(Z)|\le\rho$ and $|t(Z)|\le\rho^2/4$.

The formula for $\mathcal G$ shows that it is nonconstant
on every nonempty open ball avoiding the identity. Therefore
the continuous function
$p'\mapsto\operatorname{osc}_{\overline B(p',b_0/4)}\mathcal G$
has a positive minimum $2a_0$ on the unit sphere. (The balls are
left translates of one fixed compact ball.) Take two balls of radius
$\beta<b_0/4$ centered at points attaining the maximum and the
minimum on this compact ball. Both lie in $B(p',b_0)$. By uniform continuity we may fix $\beta$ so that the oscillation
on either new ball is at most $a_0/2$, uniformly in $p'$. The
difference of the two averages is then at least $a_0$.
Choose $\rho$ so that $2C\rho\le a_0/2$. The normalized
potential has an average gap at least $a_0/2$ on those balls.
Undoing translation and dilation gives the lemma with
$a=c_*\rho^{D-2}a_0/2$, decreased if necessary. Using oscillation
here allows $p'$ to lie on the central axis, where the horizontal
gradient of the fundamental solution vanishes.
\end{proof}

\subsection{Localization and packing of poles}

\begin{lemma}
\label{lem:cor-localization}
There is a structural $\nu_*>0$ with the following property.
Fix $q\in E$ and $R>0$. Let $p_j\in\Omega\cap B(q,R)$ be
finitely many poles with $d_j=\delta(p_j)$, where $d_j\le\diam E$
if $E$ is bounded. Suppose that $F_j\subset E$ are pairwise
disjoint Borel sets and
\begin{equation}\label{eq:cor-concentration-hypothesis}
 \omega_\Omega^{p_j}(F_j)\ge 1-\nu_*, \quad\forall j.
\end{equation}
With $W_j=B(p_j,b_0d_j)$ and $W_j^\pm$ as in
Lemma~\ref{lem:cor-two-ball}, the balls $\Lambda W_j$ are
pairwise disjoint and contained in $B(q,2R)\cap\Omega$.
There is a harmonic function $0\le U\le 1$ on $\Omega$ such
that $U_{W_j^+}-U_{W_j^-}\ge a/2$ for every $j$.
\end{lemma}

\begin{proof}
Put $\nu_*=a/(4C_{\rm Har})$, with $a$ from
\eqref{eq:cor-two-ball-gap}. Write $g_j=g_{p_j}$ and set
\[
 h_j(X)=1-\omega_\Omega^X(F_j),\quad
 u_j(X)=\int_{F_j}g_j\,d\omega_\Omega^X,\quad U=\sum_j u_j .
\]
By the Borel data result in Section~\ref{sec:pre}, $h_j$ and
$u_j$ are harmonic. Since $\omega_\Omega^X$ has mass at most one,
$h_j\ge0$, even in a component from which the diffusion can escape.
Harnack's inequality and \eqref{eq:cor-concentration-hypothesis} give
\[
 \sup_{\Lambda W_j}h_j\le C_{\rm Har}h_j(p_j)
       \le C_{\rm Har}\nu_*=a/4 .
\]
The balls $\Lambda W_j$ are disjoint.
Indeed, membership of $X$ in two of them would imply
$\omega_\Omega^X(F_i)+\omega_\Omega^X(F_j)>1$, contrary to
\eqref{eq:cor-subprobability} and the disjointness of $F_i,F_j$.
The test $U$ is harmonic and $0\le U\le1$ because the functions
$g_j$ take values in $[0,1]$ and the sets $F_j$ are disjoint.
Equation~\eqref{eq:cor-potential-representation} gives
\[
 0\le g_j-u_j\le h_j \quad\text{ and }\quad
 0\le U-u_j\le h_j .
\]
Consequently,
\[
 \sup_{\Lambda W_j}|U-g_j|\le C_{\rm Har}\nu_*,
 \quad
 U_{W_j^+}-U_{W_j^-}\ge a-2C_{\rm Har}\nu_*\ge a/2 .
\]
Since $q\in E$ and $p_j\in B(q,R)$, we have $d_j<R$.
As $\Lambda b_0<1/8$, we have
$\overline{\Lambda W_j}\subset B(q,2R)\cap\Omega$ and
\[
 (1-\Lambda b_0)d_j\le\delta(X)\le(1+\Lambda b_0)d_j,
 \quad X\in\Lambda W_j.
\]
\end{proof}

For the approximation hypothesis fix $\varepsilon_0=a/16$.
Thus both $\varepsilon_0$ and $\nu_*$ depend only on the structural
parameters.

\begin{lemma}\label{lem:cor-concentration}
Under either hypothesis of Theorem~\ref{thm:corona},
every finite or countable family of poles and sets as in
Lemma~\ref{lem:cor-localization} satisfying
\eqref{eq:cor-concentration-hypothesis} obeys
\begin{equation}\label{eq:cor-concentration-packing}
 \sum_j d_j^s\lesssim  R^s
 \begin{cases}
 M_2 & \text{in case \textup{(\ref{cor:hyp-cme})}},\\
 C_{\varepsilon_0} & \text{in case \textup{(\ref{cor:hyp-app})}}.
 \end{cases}
\end{equation}
\end{lemma}

\begin{proof}
Consider first a finite family. Let $m\in\{1,2\}$ and suppose
$v\in W^{1,m}_{H,\mathrm{loc}}(\Omega)$ satisfies
$v_{W_j^+}-v_{W_j^-}\ge a/4$ for all $j$. Since
$|W_j^\pm|=(\beta/b_0)^D|W_j|$, subtracting $v_{W_j}$ from
each average and applying Jensen's inequality gives
\[
 (a/4)^m\le |v_{W_j^+}-v_{W_j^-}|^m
 \le 2^m(b_0/\beta)^D\fint_{W_j}|v-v_{W_j}|^m\,dp
\lesssim d_j^{m-D}\int_{\Lambda W_j}|\nH v|^m\,dp .
\]
In the last step we used \eqref{eq:cor-poincare}, which applies
since $\Lambda W_j\Subset\Omega$. Multiply by $d_j^s$ and sum.
As $s+m-D=m-1$ and $\delta\simeq d_j$ on the disjoint balls
$\Lambda W_j$, we obtain
\[
 \sum_j d_j^s
\lesssim \sum_j d_j^{m-1}\int_{\Lambda W_j}|\nH v|^m\,dp
\lesssim \int_{B(q,2R)\cap\Omega}|\nH v|^m\delta^{m-1}\,dp .
\]
We apply this estimate to the function $U$ of
Lemma~\ref{lem:cor-localization} in case \textup{(\ref{cor:hyp-cme})} and to its
Sobolev approximant in case \textup{(\ref{cor:hyp-app})}.

\smallskip
\noindent\emph{Case \textup{(\ref{cor:hyp-cme})}.}
Take $m=2$ and $v=U$. The average gap is at least $a/2$.
Since $U$ is harmonic and $\|U\|_\infty\le1$, CME gives
\[
 \sum_j d_j^s \lesssim \int_{B(q,2R)\cap\Omega}|\nH U|^2\delta\,dp
\lesssim M_2(2R)^s.
\]

\smallskip
\noindent\emph{Case \textup{(\ref{cor:hyp-app})}.}
Take $m=1$ and let $v$ be an $\varepsilon_0$-approximant to $U$
from Definition~\ref{def:CME}. The essential
supremum bound suffices for the averages. Indeed,
\[
 v_{W_j^+}-v_{W_j^-}
 \ge U_{W_j^+}-U_{W_j^-}-2\|v-U\|_\infty
 \ge a/2-2\varepsilon_0\ge a/4 .
\]
Consequently,
\[
 \sum_j d_j^s\lesssim \int_{B(q,2R)\cap\Omega}|\nH v|\,dp
\lesssim C_{\varepsilon_0}(2R)^s.
\]
This argument uses no estimate for $\nH U$.

In either case the bound is uniform over all finite subfamilies,
even though $U$ may depend on the subfamily. Taking the supremum
over them gives \eqref{eq:cor-concentration-packing}.
\end{proof}

\subsection{Density stopping}
\label{subsec:cor-stopping}

\begin{proposition}
\label{prop:cor-from-packing}
Fix the structural $\nu_*$ of Lemma~\ref{lem:cor-localization}.
Suppose that every finite family of poles and pairwise disjoint
sets as in that lemma satisfying \eqref{eq:cor-concentration-hypothesis}
obeys $\sum_j d_j^s\le M R^s$, with $M\ge1$ independent of the family.
Then the harmonic measure admits a corona decomposition.
\end{proposition}

For the proof of Proposition~\ref{prop:cor-from-packing}, assume
only its stated packing bound with constant $M$, in addition to the
standing ADR and corkscrew hypotheses. We use the Borel grid of
Section~\ref{sec:pre}, in particular \eqref{eq:cor-exact-children}
and \eqref{eq:dyadic}. Put $\kappa_0=\min\{\nu_*,1/8\}$. Choose
$\eta>0$, depending only on the structural data, so small that
Lemma~\ref{lem:cor-shallow} supplies, for every $Q\in\cD(E)$,
a point $p_Q\in\Omega$ satisfying
\begin{equation}\label{eq:cor-shallow-choice}
 \begin{gathered}
 c\eta\ell(Q)\le\delta_E(p_Q)\le C\eta\ell(Q),\quad
 d(p_Q,x_Q)\le C\eta\ell(Q), \quad
 \omega_Q(Q)\ge1-\zeta,
 \end{gathered}
\end{equation}
where $\zeta=\kappa_0/4$ and $\omega_Q=\omega_\Omega^{p_Q}$.
For bounded $E$, choose $\eta$ also so small that
$C\eta C_d<1/2$. Then every pole has depth less than $\diam E/2$.
We keep these poles fixed. Since $\omega_Q$ is minimal harmonic
measure, $\omega_Q(E)\le1$, and \eqref{eq:cor-shallow-choice}
also accounts for escape to infinity.

Fix $\lambda=2C_d/\gamma$ and take $b>1$ large enough that
\begin{equation}\label{eq:cor-fattening-choice}
 \lambda\gamma>C_d,
 \quad b>C_d+\lambda\gamma,
 \quad \lambda>C_d.
\end{equation}
Write
\[
 Q^*=E\cap B(x_Q,\lambda\ell(Q)) \quad\text{ and }\quad
 Q^{[b]}=E\cap B(x_Q,b\ell(Q)).
\]
Whenever $Q$ has a parent, the triangle inequality gives
\begin{equation}\label{eq:cor-parent-fattening}
 \widehat Q\subset Q^*\subset\widehat Q^{[b]}.
\end{equation}
Indeed $x_Q\in\widehat Q$ and
$\diam\widehat Q\le C_d\ell(\widehat Q)$, while
$\ell(Q)=\gamma\ell(\widehat Q)$, even when $\widehat Q$ is the
single top cube of a bounded grid. The two strict inequalities in
\eqref{eq:cor-fattening-choice} involving $\gamma$ give the inclusions.

Fix
\begin{equation}\label{eq:cor-low-threshold}
 \delta_{\rm lo}=\min\{\kappa_0/4,(1-\zeta)/4\}.
\end{equation}
The high-density threshold $A_{\rm hi}>2$ will be chosen after
the low-density packing constant has been obtained. For a cube
$R$, let $\mathcal L(R)$ be the maximal proper subcubes $P$ of
$R$ satisfying
\begin{equation}\label{eq:cor-low-stop}
 \omega_R(P)<\delta_{\rm lo}\frac{\sigma(P)}{\sigma(R)},
\end{equation}
and let $\mathcal H(R)$ be the maximal proper subcubes satisfying
\[
 \omega_R(P^{[b]})>
 A_{\rm hi}\frac{\sigma(P)}{\sigma(R)}.
\]
Here and below maximality is in the dyadic ancestor order.
At this stage it is taken separately in each family. Each family
is pairwise disjoint. Every cube satisfying its stopping
inequality is contained in a maximal one, because it has only
finitely many ancestors between itself and $R$. Neither
stopping inequality holds at $R$ itself.

\begin{lemma}\label{lem:cor-density-mass}
There is a structural constant $C_H$ such that
\begin{equation*}
\sum_{P\in\mathcal H(R)}\sigma(P)
\le\frac{C_H}{A_{\rm hi}}\sigma(R) 
\quad \text{ and } \quad
\omega_R \bigg(\bigcup_{P\in\mathcal L(R)}P \bigg)
\le \delta_{\rm lo}, \quad\forall R.
\end{equation*}
\end{lemma}

\begin{proof}
For $P\in\mathcal H(R)$ consider the ambient ball
$B_P=B(x_P,b\ell(P))$. The $5r$ covering lemma selects a
pairwise disjoint subfamily $\{B_P:P\in\mathcal I\}$ such that
the union of all these balls is covered by
$\bigcup_{P\in\mathcal I}5B_P$.
Since the high-density cubes themselves are disjoint, ADR gives
\[
 \sum_{P\in\mathcal H(R)}\sigma(P)
 \le\sum_{P\in\mathcal I}\sigma(E\cap5B_P)
 \lesssim \sum_{P\in\mathcal I}\sigma(P)
 \lesssim \frac{\sigma(R)}{A_{\rm hi}}
             \sum_{P\in\mathcal I}\omega_R(P^{[b]})
 \lesssim \frac{\sigma(R)}{A_{\rm hi}}.
\]
The last step uses disjointness of the selected $P^{[b]}$
and $\omega_R(E)\le1$, even when $P^{[b]}$ extends outside $R$.
If $E$ is bounded, $\sigma(E)\lesssim(\diam E)^s$ gives the ADR
upper bound also for radii at least $\diam E$.
Finally, exact disjointness of $\mathcal L(R)$ and
\eqref{eq:cor-low-stop} imply
\[
 \omega_R\bigg(\bigcup_{P\in\mathcal L(R)}P\bigg)
 =\sum_{P\in\mathcal L(R)}\omega_R(P)
 \le\frac{\delta_{\rm lo}}{\sigma(R)}
          \sum_{P\in\mathcal L(R)}\sigma(P)
 \le\delta_{\rm lo}.
\]
\end{proof}

\begin{lemma}
\label{lem:cor-pure-low}
Define
\[
 \mathcal L^\sharp(Q)
   =\bigcup_{P\in\mathcal L(Q)}\operatorname{ch}(P),
 \quad
 \mathcal L_0(R)=\{R\}\quad\text{ and }\quad
 \mathcal L_{k+1}(R)
   =\bigcup_{Q\in\mathcal L_k(R)}\mathcal L^\sharp(Q).
\]
There is a constant $C_L\lesssim(1+M)$ such that
\begin{equation}\label{eq:cor-pure-low-packing}
 \sum_{k\ge0}\sum_{Q\in\mathcal L_k(R)}\sigma(Q)
 \le C_L\sigma(R),\quad R\in\cD(E).
\end{equation}
This estimate is independent of $A_{\rm hi}$.
\end{lemma}

\begin{proof}
For every cube $Q$ in this auxiliary family put
\[
 F_Q=Q\setminus\bigcup_{P\in\mathcal L(Q)}P
     =Q\setminus\bigcup_{P\in\mathcal L^\sharp(Q)}P.
\]
The equality is an exact Borel equality by
\eqref{eq:cor-exact-children}. Equations
\eqref{eq:cor-shallow-choice}, \eqref{eq:cor-low-threshold},
and Lemma~\ref{lem:cor-density-mass} imply
\[
 \omega_Q(F_Q)\ge1-\zeta-\delta_{\rm lo}\ge1-\kappa_0.
\]
The sets $F_Q$ are pairwise disjoint over all generations.
Indeed, the members of $\mathcal L^\sharp(Q)$ are mutually
disjoint, so two branches that have separated never meet again.
If $S$ is a strict descendant of $Q$ in this recursion, it is
contained in a member of $\mathcal L^\sharp(Q)$ and hence is
disjoint from $F_Q$. In particular $F_S\cap F_Q=\varnothing$.
Since $\kappa_0\le\nu_*$, these sets meet the concentration
requirement \eqref{eq:cor-concentration-hypothesis}.

Let $\mathcal J$ be any finite collection of these indexed
cubes, and set $\delta_Q=\delta_E(p_Q)$.
Every $Q\in\mathcal J$ is contained in $R$. Consequently
\eqref{eq:dyadic} and \eqref{eq:cor-shallow-choice} give
\[
 p_Q\in B(x_R,C\ell(R))\cap\Omega,
 \quad \delta_Q \lesssim \ell(R)
 \quad\text{ and }\quad \sigma(Q) \lesssim \eta^{-s}\delta_Q^s.
\]
Apply the concentration estimate assumed in
Proposition~\ref{prop:cor-from-packing} to the finite family
$\{(p_Q,F_Q):Q\in\mathcal J\}$, with an ambient radius equal
to a sufficiently large fixed multiple of $\ell(R)$. It follows
that
\[
 \sum_{Q\in\mathcal J}\sigma(Q)
\lesssim \eta^{-s}\sum_{Q\in\mathcal J}\delta_Q^s
\lesssim \eta^{-s}M\ell(R)^s
\lesssim \eta^{-s}M\sigma(R).
\]
Taking the supremum over finite $\mathcal J$ proves
\eqref{eq:cor-pure-low-packing}. The parameter $\eta$ has
already been fixed by structural data, and thus its factor is
absorbed in $C_L$. Enlarge $C_L$ to be at least one.
The children of the low-density stops will serve as roots in
the coherent decomposition.
\end{proof}

We now fix
\begin{equation}\label{eq:cor-high-threshold-choice}
 A_{\rm hi}=\max\{3,2C_HC_L\}.
\end{equation}
Given $R$, let $\mathcal S(R)$ consist of the maximal members
of $\mathcal H(R)\cup\mathcal L(R)$, and put
\begin{align*}
 &\mathcal T(R)
   =\{Q\in\cD(R):
        \text{there is no }P\in\mathcal S(R)
                         \text{ with }Q\subsetneq P\},\\
 &\operatorname{Next}(R)
   =\bigcup_{P\in\mathcal S(R)}\operatorname{ch}(P).
\end{align*}
Thus $\mathcal T(R)$ contains every ancestor up to $R$ of any
of its members. All children of a nonstopping member belong to
the tree, while the children of a stopping cube are new roots.
This proves coherence. Starting at an arbitrary cube $R_0$,
iterate $\operatorname{Next}$ to obtain the family of roots
$\mathfrak R(R_0)$. Following the finite ancestor chain from
$R_0$ down to any $Q\in\cD(R_0)$ places $Q$ in exactly one of
the trees $\mathcal T(R)$, $R\in\mathfrak R(R_0)$.

Call a root in $\operatorname{Next}(R)$ \emph{high} if its parent
belongs to $\mathcal H(R)$, even if it belongs to both stopping
families. Every other new root is \emph{low} and belongs to
$\mathcal L^\sharp(R)$.

\begin{lemma}
\label{lem:cor-all-roots}
For every initial cube $R_0$ and every $Q_0\in\cD(R_0)$,
\begin{equation}\label{eq:cor-all-root-packing}
 \sum_{\substack{R\in\mathfrak R(R_0)\\R\subseteq Q_0}}
       \sigma(R)
 \le 2C_L\sigma(Q_0).
\end{equation}
\end{lemma}

\begin{proof}
First prove the estimate with $Q_0=R_0$.
Let $\mathfrak H$ consist of $R_0$ and all high roots of the
full construction. For $R\in\mathfrak H$, let
$\operatorname{Next}_H(R)$ be its maximal proper descendants
in $\mathfrak H$. Along the chain of full roots from $R$ to
such a descendant, all intervening roots are low. Therefore
\[
 \operatorname{Next}_H(R)
 \subset
 \bigcup_{k\ge0}\ \bigcup_{Q\in\mathcal L_k(R)}
       \bigcup_{P\in\mathcal H(Q)}\operatorname{ch}(P).
\]
Here we used the fact that each intervening root is a child of
a low stop for the preceding root, precisely the recursion in
$\mathcal L^\sharp$. By \eqref{eq:cor-exact-children},
Lemmas~\ref{lem:cor-density-mass} and~\ref{lem:cor-pure-low},
and the choice \eqref{eq:cor-high-threshold-choice},
\begin{align*}
 \sum_{S\in\operatorname{Next}_H(R)}\sigma(S)
 &\le\sum_{k\ge0}\sum_{Q\in\mathcal L_k(R)}
                      \sum_{P\in\mathcal H(Q)}\sigma(P)
\le C_H A_{\rm hi}^{-1}
          \sum_{k\ge0}\sum_{Q\in\mathcal L_k(R)}\sigma(Q)
 \le\frac12\sigma(R).
\end{align*}
Write $\mathfrak H_j$ for the $j$th generation of high roots,
starting with $\mathfrak H_0=\{R_0\}$. Induction gives
\[
 \sum_{R\in\mathfrak H_j}\sigma(R)\le2^{-j}\sigma(R_0).
\]
Every high root occurs at a finite generation, since it has only
finitely many ancestors between itself and $R_0$. Hence
\begin{equation}\label{eq:cor-high-root-packing}
 \sum_{R\in\mathfrak H}\sigma(R)\le2\sigma(R_0).
\end{equation}

Assign each full root to its nearest high ancestor, counting
$R_0$ as high and assigning a high root to itself. Such an
ancestor exists, and the chain to it is finite. The roots
assigned to $R\in\mathfrak H$ are a subfamily of
$\bigcup_{k\ge0}\mathcal L_k(R)$. Their total measure is
therefore at most $C_L\sigma(R)$. Sum this estimate over
$\mathfrak H$ and use \eqref{eq:cor-high-root-packing} to get
\[
 \sum_{R\in\mathfrak R(R_0)}\sigma(R)
 \le 2C_L\sigma(R_0).
\]
Monotone convergence justifies passing from finite generations to
the full sum.

Now let $Q_0\subseteq R_0$ be arbitrary. Let $\mathcal M$
be the maximal full roots contained in $Q_0$.
They are disjoint, and each root contained in $Q_0$ lies below
one of them since it has only finitely many ancestors in $Q_0$.
The construction below a full root $P$ is precisely the
construction started at $P$, because all stopping rules use
only $P$, its fixed pole, and its descendants. Apply the
estimate just proved below each $P\in\mathcal M$ to obtain
\[
 \sum_{\substack{R\in\mathfrak R(R_0)\\R\subseteq Q_0}}
       \sigma(R)
 \le 2C_L\sum_{P\in\mathcal M}\sigma(P)
 \le 2C_L\sigma(Q_0).
\]
\end{proof}

\begin{lemma}
\label{lem:cor-tree-density}
For every root $R$ of the construction and every
$Q\in\mathcal T(R)$,
\begin{equation}\label{eq:cor-tree-density}
c \delta_{\rm lo}\frac{\sigma(Q)}{\sigma(R)}
\le \omega_R(Q^*)
\le C A_{\rm hi}\frac{\sigma(Q)}{\sigma(R)}
\quad \text{ and } \quad 
\delta_E(p_R)\simeq d(p_R,R)\simeq\ell(R).
\end{equation}
\end{lemma}

\begin{proof}
If $Q=R$, then $R\subset R^*$ and
$1-\zeta\le\omega_R(R^*)\le1$, which proves
\eqref{eq:cor-tree-density}. Suppose $Q\subsetneq R$.
Neither stopping inequality holds at $\widehat Q$. This is clear
if $\widehat Q=R$. Otherwise, if one holds, choose the largest
dyadic cube $P$ with $\widehat Q\subseteq P\subsetneq R$ satisfying
\emph{either} stopping inequality. This is possible since the
ancestor chain is finite. The cube $P$ is maximal in at least one
of the two families, and no member of their union strictly contains
it. Hence $P\in\mathcal S(R)$. But $Q\subsetneq P$, contrary to
$Q\in\mathcal T(R)$. This argument also covers the case in which
$Q$ itself is a stopping cube.
Thus
\[
 \omega_R(\widehat Q)\ge
       \delta_{\rm lo}\frac{\sigma(\widehat Q)}{\sigma(R)}
 \quad\text{ and }\quad
 \omega_R(\widehat Q^{[b]})\le
       A_{\rm hi}\frac{\sigma(\widehat Q)}{\sigma(R)}.
\]
Now use \eqref{eq:cor-parent-fattening} and
$\sigma(\widehat Q)\simeq\sigma(Q)$.
Finally, $\delta_E(p_R)\le d(p_R,R)$ because $R\subset E$,
while $d(p_R,R)\le d(p_R,x_R) \lesssim \eta\ell(R)$.
The lower depth bound in \eqref{eq:cor-shallow-choice} proves
the pole assertions.
\end{proof}

\subsection{Proof of Proposition~\ref{prop:cor-from-packing}}
For bounded $E$, apply the preceding construction to the single
root $E$. Lemmas~\ref{lem:cor-all-roots} and
\ref{lem:cor-tree-density} give the desired decomposition on
every scale of the bounded grid.

For unbounded $E$, fix $x_*\in E$ and a reference length
$r_*>0$. Fix $C_*=2$, and define the family
\[
 \mathcal A_*=
 \{Q\in\cD(E):\ell(Q)\ge r_*,\
                    \dist(x_*,Q)\le C_*\ell(Q)\}.
\]
This family is ancestor closed. For each $x\in E$, the cubes
containing $x$ at scales below $r_*$ lie outside $\mathcal A_*$.
Their ascending chain eventually enters $\mathcal A_*$, since
their distance to $x_*$ is at most $d(x_*,x)$ and their lengths
tend to infinity. Thus the maximal cubes outside $\mathcal A_*$,
denoted by $\mathcal R_*$, partition $E$. Every cube outside
$\mathcal A_*$ belongs to exactly one $\cD(R)$, $R\in\mathcal R_*$.

Make each $Q\in\mathcal A_*$ a singleton coherent tree,
with pole $p_Q$. For each $R\in\mathcal R_*$ use the local
decomposition already constructed below $R$.
The resulting trees form an exact partition of $\cD(E)$.
Every singleton satisfies the density condition, since
$1-\zeta\le\omega_Q(Q^*)\le1$.

It remains to verify global Carleson packing, including the
singleton roots. At a fixed scale $t$, all cubes of
$\mathcal A_*$ having length $t$ are contained in
$B(x_*,C't)$ for a structural $C'$. They are disjoint, so
\[
 \sum_{\substack{Q\in\mathcal A_*\\\ell(Q)=t}}\sigma(Q)
\lesssim t^s.
\]
Consequently, for any $Q_0\in\cD(E)$, summation of a
geometric series over $r_*\le t\le\ell(Q_0)$ gives
\begin{equation}\label{eq:cor-backbone-packing}
 \sum_{\substack{Q\in\mathcal A_*\\Q\subseteq Q_0}}\sigma(Q)
 \le C\ell(Q_0)^s\le C\sigma(Q_0).
\end{equation}
If $Q_0\notin\mathcal A_*$, it is contained in a unique
$R\in\mathcal R_*$, and it has no descendants in
$\mathcal A_*$. All global roots contained in $Q_0$ are
then roots of the local decomposition below $R$. Their sum
is at most $2C_L\sigma(Q_0)$ by
\eqref{eq:cor-all-root-packing}.
If $Q_0\in\mathcal A_*$, every member of $\mathcal R_*$
that meets $Q_0$ is contained in $Q_0$. Their disjointness
and the local estimate at each such initial root imply
\[
 \sum_{\substack{R\in\mathcal R_*\\R\subseteq Q_0}}
       \sum_{S\in\mathfrak R(R)}\sigma(S)
 \le 2C_L\sum_{\substack{R\in\mathcal R_*\\R\subseteq Q_0}}
                  \sigma(R)
 \le 2C_L\sigma(Q_0).
\]
Together with \eqref{eq:cor-backbone-packing}, this proves
the global packing bound $(C+2C_L)\sigma(Q_0)$ for every
test cube. This constant is uniform in $x_*$ and $r_*$.

In both cases \eqref{eq:cor-shallow-choice} gives the pole bounds
and Lemma~\ref{lem:cor-tree-density} gives the density estimates
on the local trees. Since $C_L \lesssim (1+M)$ by
\eqref{eq:cor-pure-low-packing}, we obtain $C_{\rm cor} \lesssim (1+M)$.

\begin{proof}[Proof of Theorem~\ref{thm:corona}]
In case \textup{(\ref{cor:hyp-cme})}, apply Proposition~\ref{prop:cor-from-packing}
with $M=\max\{1,CM_2\}$, using the first bound in
\eqref{eq:cor-concentration-packing}. In case \textup{(\ref{cor:hyp-app})}
the second bound gives the same hypothesis with
$M=\max\{1,C C_{\varepsilon_0}\}$. In each case the proposition
gives $\lambda>C_d$ and $C_{\rm cor}\lesssim 1+M$, as required.
\end{proof}

\section{Corona decomposition implies WHSA}\label{sec:WHSA}

\begin{theorem}\label{thm:WHSA}
Let $\Omega \subset \Hn$, $n \ge 2$, be open with ADR boundary. Suppose that the harmonic measure admits a corona decomposition. Then $\pom$ satisfies $\WHSA_v$ in the sense of Definition~\ref{def:WHSA}. 
\end{theorem}

We write $\sigma=\sigma_E$ and $\delta=\delta_E$. The two cases of
Theorem~\ref{thm:corona} enter this section only through
the corona. In fact, \eqref{eq:cor-fattening-choice} gives
$\lambda\gamma>C_d$, whereas $\lambda>C_d$ suffices here.
All structural constants in this section may depend on the data
in Theorem~\ref{thm:WHSA}.

\subsection{Proof of Theorem~\ref{thm:WHSA}}

For a horizontal unit vector $a$ and $c\in\R$ set
$h(X)=a\cdot z(X)-c$, $\Pi_h=\{h=0\}$ and $H_h=\{h>0\}$.
Formula~\eqref{geom:eq:affine} gives $d(X,\Pi_h)=|h(X)|$.
We use the bad family $\mathcal B_\eta(K_0)$ in
Definition~\ref{def:WHSA}.

Fix a tree with top $R$ and denote by $V_R$ the component of
$\Omega$ containing its pole $p_R$. Throughout this tree put
\[
 u_R(Y)=\sigma(R)G_{V_R}(p_R,Y) \quad\text{ and }\quad
 \nu_R=\sigma(R)\omega_\Omega^{p_R}.
\]
We extend $u_R$ by zero outside $V_R$. Since $\Omega$ is relatively
open and closed in $\Hn\setminus E$, $V_R$ is a component of that
set and $\partial V_R\subset E$.

For $Q$ sufficiently far below $R$, Lemmas~\ref{rev:green}
and~\ref{rev:active} give an interior ball $B_Q$ on which
$u_R\simeq\delta\simeq\ell(Q)$. Put
\[
 \mathcal I_R(Q)=\int_{B_Q}u_R|\nH u_R|^2|\nH^2u_R|^2\, d p .
\]
Lemma~\ref{rev:energy} controls the sum of these integrals on
a subtree. Lemma~\ref{rev:detect} gives a lower bound for each
integral corresponding to a WHSA-bad cube.

We now prove the theorem assuming the lemmas below.
Fix $K_0$ from Lemma~\ref{rev:detect} and $0<\eta<1/2$.
Write $\mathcal B_\eta=\mathcal B_\eta(K_0)$. Let $m$ be the
larger of $m_\eta$ and the fixed starting depth for the tree energy
estimate of Lemma~\ref{rev:energy}. Test the packing on a dyadic cube $Q_0$.
By coherence, a tree meeting the descendants of $Q_0$ either
contains $Q_0$ or has its top strictly below $Q_0$. Put $S=Q_0$
in the former case and $S=R$ in the latter. Even when $S\ne R$,
we retain the pole $p_R$.

In $\mathrm{Tree}(R)$ below $S$, the cubes at depths less than $m$
from $R$ occupy at most $m$ generations, each of total measure at
most $\sigma(S)$. Cover the others by the maximal same-tree cubes
$P\subset S$ having depth at least $m$ from $R$. If $S$ already has
this depth, the sole covering cube is $S$. Otherwise they are the
retained cubes of depth $m$ below $R$ lying in $S$.
These $P$ are disjoint and $\sum_P\sigma(P)\le\sigma(S)$.
On each of their subtrees, \eqref{rev:detector-energy}, ADR, and
the local tree energy estimate \eqref{rev:eq-tree-energy} for the original pole
$p_R$ give
\[
 \sum_{\substack{Q\in\mathrm{Tree}(R)\cap\mathcal B_\eta\\Q\subseteq P}}
 \sigma(Q) \lesssim \tau_\eta^{-1}
 \sum_{\substack{Q\in\mathrm{Tree}(R)\\Q\subseteq P}}
 \mathcal I_R(Q)
\lesssim \tau_\eta^{-1}\sigma(P).
\]
Thus the tree contributes at most $(m+C\tau_\eta^{-1})\sigma(S)$. By Definition~\ref{def:corona},
\[
 \sum_{\substack{Q\subseteq Q_0\\Q\in\mathcal B_\eta}}\sigma(Q)
 \le (m+C\tau_\eta^{-1})
 \bigg[\sigma(Q_0)+
       \sum_{\substack{R\in\mathrm{Top}\\R\subsetneq Q_0}}\sigma(R) \bigg]
 \le (m+C\tau_\eta^{-1})(1+C_{\rm cor})\sigma(Q_0).
\]
This proves the theorem.

\subsection{Green function estimates}

The upper density estimate in Definition~\ref{def:corona} controls the growth of $u_R$. The lower estimate will give a ball on
which this growth is attained, up to a constant.

\begin{lemma}
\label{rev:green}
For every fixed $K\ge1$ there are $a_K>0$ and $M_K<\infty$ such
that, if $Q\in\mathrm{Tree}(R)$ and $r=\ell(Q)\le a_K\ell(R)$, then
\begin{equation}\label{rev:window}
                 \sup_{B(x_Q,Kr)}u_R\le M_K r .
\end{equation}
For every $A\ge1$ there are $a'_A>0$ and $M'_A<\infty$ with the
following property. Suppose $h=\delta(Y)>0$, $h\le a'_A\ell(R)$
and some $Q\in\mathrm{Tree}(R)$ satisfies
$d(Y,x_Q)+\ell(Q)\le Ah$. Then
\begin{equation}\label{rev:cone}
        \sup_{B(Y,h/4)}u_R\le M'_A h .
\end{equation}
All constants are uniform in the tree and its pole.
\end{lemma}

\begin{proof}
Write $p=p_R$. We begin with two facts about the zero extension,
\begin{equation}\label{rev:green-distribution}
 0\le u_R(Y) \lesssim \sigma(R)d(p,Y)^{2-D} \quad\text{ and }\quad
 \Delta_H u_R=\nu_R-\sigma(R)\delta_p\quad\text{on }\Hn .
\end{equation}
Here $\delta_p$ is unit point mass. The bound follows from
\eqref{eq:app-green-basic}. Given $\varphi\in \mathscr{C}_c^\infty(\Hn)$,
apply \eqref{eq:occupation} on $V_R$ to $\psi=-\Delta_H\varphi$.
This signed test is admissible by linearity and local integrability
of $d(p,\cdot)^{2-D}$. By symmetry of the fundamental solution,
\[
 F(X)=\int_{\Hn}\mathcal G(X^{-1}Y)(-\Delta_H\varphi)(Y)\, d Y
      =\varphi(X).
\]
Since a continuous path starting at $p$ exits $V_R$ and $\Omega$
at the same time, the two exit measures agree. Consequently,
\[
 \int_{\Hn}u_R(Y)\Delta_H\varphi(Y)\, d Y
 =\int_E\varphi\,d\nu_R-\sigma(R)\varphi(p),
\]
even if the probability of escape to infinity is positive.

For $\xi\in E$ and $0<t<\diam E$, the boundary estimate we use is
\begin{equation}\label{rev:holder}
 v(Z) \lesssim [d(Z, \xi)/t ]^\alpha
              \sup_{\Omega\cap B(\xi,2t)}v,
       \quad Z\in\Omega\cap B(\xi,t).
\end{equation}
Here $v$ is bounded, nonnegative and harmonic in
$\Omega\cap B(\xi,2t)$ and vanishes continuously on
$E\cap B(\xi,2t)$. Put $B=B(\xi,t)$. Stopping $v$ at the first
exit from $\Omega\cap B$ gives
\[
 v(Z)\le \mathbb P_Z(\tau_B\le\tau_\Omega)
              \sup_{\Omega\cap B(\xi,2t)}v .
\]
Estimate \eqref{eq:cor-boundary-decay} bounds the probability by
$C(d(Z,\xi)/t)^\alpha$.

For $u_R$ we must first justify this argument without assuming
boundary continuity. Suppose $p\notin\overline B(\xi,2t)$.
For $0\le F\in \mathscr{C}_c^\infty(V_R\setminus\overline B)$ write
$G F(Z)=\int_{V_R}G_{V_R}(Z,W)F(W)\, d W$.
Starting at $Z\in V_R\cap B$, the occupation integral up to
$\tau_B\wedge\tau_{V_R}$ is zero. By \eqref{eq:occupation}
and the strong Markov property,
\[
 G F(Z)=\mathbb E_Z\bigl[\one_{\{\tau_B<\tau_{V_R}\}}
                                   G F(Z_{\tau_B})\bigr].
\]
Take $F$ of integral one supported in successively smaller balls
about $p$. For $X\in V_R\cap\overline B$, the functions $G F(X)$
are uniformly bounded by \eqref{eq:app-green-basic} and converge
to $G_{V_R}(X,p)=G_{V_R}(p,X)$ by interior continuity and symmetry.
Multiply by $\sigma(R)$ and pass to the limit by dominated convergence.
Since $\tau_{V_R}=\tau_\Omega$ for these starting points, we get
\[
 u_R(Z)=\mathbb E_Z\bigl[\one_{\{\tau_B<\tau_{V_R}\}}
                                      u_R(Z_{\tau_B})\bigr]
 \le\mathbb P_Z(\tau_B\le\tau_\Omega)
          \sup_{\Omega\cap B(\xi,2t)}u_R .
\]
The resulting bound \eqref{rev:holder} also holds off $V_R$,
where $u_R=0$. At each $\xi\in E$ take $t$ small enough to exclude
the pole. The supremum is then finite by \eqref{eq:app-green-basic},
so the extension by zero is continuous at $\xi$. The argument works
with any pole in $V_R$.

There is a structural $C_1>2$ such that, whenever $h=\delta(Y)>0$,
$2h<\diam E$ and $d(p,Y)>2h$,
\begin{equation}\label{rev:point-green}
           u_R(Y)\lesssim h^{2-D}\nu_R(B(Y,C_1h)).
\end{equation}
It suffices to consider $Y$ in the pole component. The connected ball
$B(Y,h)$ lies in that component since it is disjoint from $E$.
Choose a nearest
$\xi\in E$ to $Y$ and set $\Delta=E\cap B(Y,C_1h)$.
For every $W\in\partial B(Y,h/2)$, one has $d(W,\xi)<2h$.
The hitting estimate of Lemma~\ref{lem:cor-boundary-decay} at
$(\xi,2h)$ gives $\omega^W(\Delta)\ge c$ if
$C_1>1+2M_0$, where $M_0$ is the constant of that lemma.
Consequently, on this sphere,
\[
 G_{V_R}(W,Y) \lesssim h^{2-D} \lesssim h^{2-D}\omega_\Omega^W(\Delta).
\]
As a function of $W$, the Green kernel tends to zero on $\partial V_R$
by \eqref{rev:holder} with pole $Y$, and at infinity by
\eqref{eq:app-green-basic}. Both sides of the comparison are harmonic
in $V_R\setminus\overline B(Y,h/2)$. Their difference, left minus
right, has nonpositive upper boundary limits, since the right side
is nonnegative. If it had a positive supremum, it would attain it
at an interior point, contradicting the maximum principle.
Evaluating at $W=p$ and multiplying by $\sigma(R)$ proves
\eqref{rev:point-green}.

For later use we derive the interior estimates and the analyticity
needed in Lemma~\ref{rev:detect}. Put $\Gamma(W,Z)=c_n d(W,Z)^{2-D}$.
Let $v$ be harmonic on
$B(0,2)$ and choose $0\le\zeta\le1$ smooth, supported in this
ball and identically one near $\overline B(0,1)$. For $Z\in B(0,1)$
the fundamental solution and integration by parts give
\begin{align*}
 v(Z)
 &=\int \Gamma(W,Z)[-\Delta_H(\zeta v)](W)\, d W\\
 &=\int v(W)\bigl[\Gamma(W,Z)\Delta_H\zeta(W)
       +2\langle\nabla_{H,W}\Gamma(W,Z),\nH\zeta(W)\rangle\bigr]\, d W .
\end{align*}
For smooth nonnegative subharmonic $v$ the rightmost expression
is an upper bound, because the additional term is
$-\int\Gamma(W,Z)\zeta(W)\Delta_Hv(W)\, d W\le0$.
The derivatives of $\zeta$ have compact support at positive distance
from $\overline B(0,1)$. The kernel there is bounded, as are all
its fixed-order derivatives in $Z$. Translation and dilation give
\begin{equation}\label{rev:submean}
   \sup_{B(x,t)}v \lesssim t^{-D}\int_{B(x,2t)}v\, d Z,
       \quad v\ge0,\ \Delta_Hv\ge0,
\end{equation}
also for continuous distributionally subharmonic $v$. Indeed, on
$B(x,2t')$ with $t'<t$, left convolution with a nonnegative
approximate identity commutes with $\Delta_H$ and converges
uniformly on $\overline B(x,2t')$. Apply the smooth estimate there,
let the convolution radius tend to zero and then let $t'\uparrow t$.
For harmonic $v$ and every ordered horizontal derivative $Z^\beta$
of length $k$, the same representation yields
\begin{equation}\label{rev:interior}
 \sup_{B(x,t)}|Z^\beta v|
       \le C_{k,n}t^{-k}\sup_{B(x,2t)}|v| .
\end{equation}
We will need the derivative bound only for $k\le3$.
The representation also proves real analyticity. On the compact product consisting of the support of
the derivatives of $\zeta$ and $\overline B(0,1)$, the polynomial
$d(W,Z)^4$ is bounded below by a positive constant. Upon complexifying
the coordinates of $Z$, its real part remains positive in a uniform
complex neighborhood. The kernel and its indicated $W$-derivatives
extend holomorphically there with uniform bounds. Integration in $W$
proves the asserted analyticity in $Z$.

We now transfer the density upper bound to larger balls. For a fixed
$B\ge1$, $Q\in\mathrm{Tree}(R)$ and $t\ge\ell(Q)$ with $t\le c_B\ell(R)$,
take the first ancestor $P$ of $Q$ of length at least $L_Bt$, where
$L_B=1+B/(\lambda-C_d)$. Taking $c_B=1/L_B$ guarantees the existence of $P$. By coherence
$P\in\mathrm{Tree}(R)$. Since $L_Bt\le\ell(P)<\gamma^{-1}L_Bt$,
we have
\[
 d(x_Q,x_P)+Bt
 \le (C_d+B/L_B)\ell(P)<\lambda\ell(P).
\]
It follows that
\begin{equation}\label{rev:ancestor-ball}
 E\cap B(x_Q,Bt)\subset P^*, \quad
 \nu_R(B(x_Q,Bt))\le C_B t^s .
\end{equation}
The second assertion follows from Definition~\ref{def:corona}.

To prove \eqref{rev:window}, put $t=Kr$ and $B=2+2C_1$.
Take $a_K$ so small that $K a_K<\min\{c_B,c_{\rm pole}/10,1/(4C_d)\}$.
Then \eqref{rev:ancestor-ball} applies, $\delta(p)>10t$ and
$4t<\diam E$, using $\ell(R)\le C_d\diam E$ in the bounded case.
For $Y\in B(x_Q,2t)$ we have $\delta(Y)\le2t$ and
$d(p,Y)\ge\delta(p)-\delta(Y)>2\delta(Y)$.
For $h_j=2^{1-j}t$, $j\ge0$, integrate \eqref{rev:point-green} on
$V_j=B(x_Q,2t)\cap\{h_j/2<\delta\le h_j\}$. Fubini gives
\begin{align*}
 \int_{V_j}u_R\, d Y
 \lesssim h_j^{2-D}\!
    \int_{B(x_Q,(2+2C_1)t)} |V_j\cap B(\xi,C_1h_j)|\, d\nu_R(\xi)
 \lesssim h_j^2\nu_R(B(x_Q,(2+2C_1)t)).
\end{align*}
The zero extension is nonnegative and subharmonic on $B(x_Q,2t)$
by \eqref{rev:green-distribution}. Thus \eqref{rev:submean} and
\eqref{rev:ancestor-ball} yield
\[
 \sup_{B(x_Q,t)}u_R
\lesssim t^{-D}\sum_{j\ge0}\int_{V_j}u_R\, d Y
\lesssim t^{-D}t^s\sum_{j\ge0}h_j^2
\lesssim t .
\]
This proves \eqref{rev:window}.

Finally, under the assumptions of \eqref{rev:cone}, let
$Z\in B(Y,h/4)$ and $h_Z=\delta(Z)$. Then
$3h/4\le h_Z\le5h/4$ and
$B(Z,C_1h_Z)\subset B(x_Q,(A+1+2C_1)h)\subset B(x_Q,(2+2C_1)Ah)$.
Apply \eqref{rev:ancestor-ball} with $t=Ah\ge\ell(Q)$ and
$B=2+2C_1$. For instance $a'_A=a_A$ from the preceding paragraph
ensures $Ah\le c_B\ell(R)$, $2h_Z<\diam E$ and
$d(p,Z)\ge\delta(p)-h_Z>2h_Z$. Thus \eqref{rev:point-green} gives
\[
 u_R(Z)\lesssim h^{2-D}\nu_R(B(x_Q,(2+2C_1)Ah))
 \le C_A h^{2-D}h^s=C_Ah .
\]
\end{proof}

\begin{lemma}
\label{rev:active}
There are constants $a_*,b_*,c_*,C_*>0$, depending only on the
fixed structural and corona data, such that for $Q\in\mathrm{Tree}(R)$,
$r=\ell(Q)\le a_*\ell(R)$, there is a ball
$B_Q=B(Y_Q,b_*r)$ in the component of $p_R$ satisfying
\[
 d(Y_Q,x_Q)\le C_*r,\quad
 c_*r\le\delta(Z)\le C_*r, \quad
 c_*r\le u_R(Z)\le C_*r,\quad Z\in\overline B_Q.
\]
These constants can be fixed before any choice of the accuracy of
half-space approximation.
\end{lemma}

\begin{proof}
Take $\varphi\ge0$ smooth, equal to one on $B(x_Q,\lambda r)$,
supported in $B(x_Q,2\lambda r)$, and with
$|\Delta_H\varphi| \lesssim r^{-2}$. Choose $a_*$ so that the support
misses $p_R$, $r<\diam E$ and \eqref{rev:window} holds for $K=2\lambda+5$.
By the lower bound in Definition~\ref{def:corona} and
\eqref{rev:green-distribution},
\[
 cr^s\le\nu_R(Q^*)\le\int\varphi\, d\nu_R
   =\int u_R\Delta_H\varphi\, d Y
  \lesssim r^{-2}\int_{B(x_Q,2\lambda r)}u_R\, d Y .
\]
Since $s+2-D=1$, some $Y_Q\in B(x_Q,2\lambda r)$ satisfies
$u_R(Y_Q)\ge c_1r$ and belongs to the pole component.
If $\delta(Y_Q)<r$, take a nearest $\xi\in E$. The ball
$B(\xi,2r)$ lies in $B(x_Q,(2\lambda+5)r)$, where
\eqref{rev:window} gives $u_R \lesssim r$. Formula \eqref{rev:holder}
therefore gives
\[
 c_1r\le u_R(Y_Q)\le Cr [\delta(Y_Q)/r]^\alpha .
\]
In both cases $\delta(Y_Q)\ge c_2r$, with
$c_2=\min\{1,(c_1/C)^{1/\alpha}\}$.
Choose $0<b_*<\min(c_2/8,1/8)$. The ball $B(Y_Q,4b_*r)$
is inside the same component and avoids the pole after a further
fixed decrease of $a_*$. After reducing $b_*$ by a fixed factor, interior Harnack
\cite{BLU07} and \eqref{rev:window} give
\[
 c r\le c' u_R(Y_Q)\le\inf_{\overline B_Q}u_R
             \le\sup_{\overline B_Q}u_R \lesssim r.
\]
The bounds on $\delta$ follow from its Lipschitz continuity
and $x_Q\in E$.
\end{proof}

\subsection{A divergence identity}

The Euclidean argument would start from the subharmonicity of the
squared gradient. Here a derivative in the central direction enters
the Bochner formula with no prescribed sign. We keep that term and
combine it with three divergences. The resulting square controls the
error even when $n=2$.

Use the ordered frame $Z=(X_1,Y_1,\ldots,X_n,Y_n)$ of
\eqref{eq:fields}. Write $JX_j=Y_j$, $JY_j=-X_j$ and
$J_{il}=\langle Z_i,JZ_l\rangle$, so that $[Z_i,Z_l]=-J_{il}T$.
For a real smooth function $u$ put
\[
\begin{gathered}
 g=\nH u,\quad H=(Z_iZ_lu)_{il},\quad v=Tu,\quad b=|g|^2,\\
 f=b/2,\quad e=\nH f=Hg,\quad h=uv,\quad w=\nH h=vg+u\nH v .
\end{gathered}
\]
The norm of $H$ is the Hilbert--Schmidt norm of the ordered Hessian.

\begin{lemma}\label{rev:flux}
If $\Delta_Hu=0$, the horizontal vector field
\[
 \mathcal F=u\nH(f^2)-f^2g+2hbJg+4uhJe+2uhw+(2n-3)h^2g
\]
satisfies
\begin{equation}\label{rev:eq-flux}
 \dH\mathcal F
 =u\bigl(b|H|^2+2|e-Jw|^2+2(n-2)bv^2\bigr).
\end{equation}
In particular, $\dH\mathcal F\ge u|\nH u|^2|H|^2$ if $u\ge0$ and
$n\ge2$.
\end{lemma}

\begin{proof}
Since $[Z_i,Z_l]=-J_{il}T$ and $T$ commutes with every $Z_i$,
\[
 [\Delta_H,Z_l]
 =\sum_i\bigl(Z_i[Z_i,Z_l]+[Z_i,Z_l]Z_i\bigr)
 =-2\sum_i J_{il}Z_iT .
\]
Differentiating $f=\tfrac12\sum_l(Z_lu)^2$ and using $\Delta_Hu=0$
gives
\[
 \Delta_Hf=\sum_{i,l}(Z_iZ_lu)^2+\sum_l(Z_lu)[\Delta_H,Z_l]u
 =|H|^2-2\langle Jg,\nH v\rangle .
\]
To compare with \cite[(3.19)]{Gar}, the perpendicular
gradient there is $-Jg$ in our frame and the Hessian there is the
symmetric part of $H$. Indeed,
\[
 H-H^{\mathsf T}=-vJ \quad\text{ and }\quad
 |H|^2=\bigg|\frac{H+H^{\mathsf T}}2\bigg|^2+\frac n2 v^2 .
\]
We also have $Tf=\langle g,\nH v\rangle$, $\Delta_Hv=0$,
$\Delta_Hh=2Tf$, and $\langle g,w\rangle=bv+uTf$. For every
smooth $\phi$,
\[
 \dH(J\nH\phi)=\sum_j(Y_jX_j-X_jY_j)\phi=-nT\phi .
\]
Set $q=v\langle Je,g\rangle$ and define
\[
 F_0=u\nH(f^2)-f^2g+2hbJg,\quad
 F_1=uhJe+\tfrac n2 h^2g,\quad
 F_2=uhw-\tfrac32 h^2g .
\]
The terms involving $\nH v$ cancel when we add the identities
\begin{align*}
 &\dH\big(u\nH(f^2)-f^2g\big)
   =u\big(b\Delta_H f+2|e|^2\big),\\
 &\begin{aligned}[t]
   \dH(2hbJg)
   &=2b\langle w,Jg\rangle+4h\langle e,Jg\rangle-2nhbv\\
   &=2ub\langle Jg,\nH v\rangle-4uq-2nubv^2.
 \end{aligned}
\end{align*}
For the remaining fields, the product rule gives
\begin{align*}
 \dH(uhJe)&=h\langle g,Je\rangle+u\langle w,Je\rangle-nuhTf,\\
 \dH(uhw)&=h\langle g,w\rangle+u|w|^2+2uhTf,\\
 \dH(h^2g)&=2h\langle g,w\rangle.
\end{align*}
Substituting $\langle g,w\rangle=bv+uTf$ gives
\begin{align*}
 \dH F_0&=u\bigl(b|H|^2+2|e|^2-4q-2nbv^2\bigr),\\
 \dH F_1&=u\bigl(\langle Je,w\rangle+q+nbv^2\bigr),\\
 \dH F_2&=u\bigl(|w|^2-2bv^2\bigr).
\end{align*}
Now $\mathcal F=F_0+4F_1+2F_2$. The coefficient of $ubv^2$ is
$-2n+4n-4=2(n-2)$, and skew-symmetry of $J$ gives
$2|e|^2+4\langle Je,w\rangle+2|w|^2=2|e-Jw|^2$.
This proves \eqref{rev:eq-flux}, including at points with $g=0$.
\end{proof}

Although the last term in \eqref{rev:eq-flux} vanishes when $n=2$,
the first still controls the full ordered Hessian with weight
$u|\nH u|^2$. This is precisely the quantity needed below.

\begin{lemma}\label{rev:energy}
Let $R$ be a corona top and let $u_R$ denote its normalized Green
function. There exists a fixed integer $m_0$ such that every $S\in\mathrm{Tree}(R)$ at least $m_0$
generations below $R$ satisfies
\begin{equation}\label{rev:eq-tree-energy}
 \sum_{\substack{Q\in\mathrm{Tree}(R)\\ Q\subseteq S}}
 \mathcal I_R(Q) \lesssim \sigma(S).
\end{equation}
\end{lemma}

\begin{proof}
Write $u=u_R$, $L=\ell(S)$ and $\delta=\delta_E$.
We first require $L\le a_*\ell(R)$ as in Lemma~\ref{rev:active}.
We specify the remaining restrictions on $m_0$ below. Fix any nonempty finite
family $\mathcal A$ of the cubes in \eqref{rev:eq-tree-energy}.
We will estimate the entire sum over $\mathcal A$ with a single
cutoff. The essential point is to bound its first derivatives in
$L^1$ independently of the number of generations. For this purpose put
\[
 \rho(Y)=\min_{Q\in\mathcal A}\{\ell(Q)+d(Y,x_Q)\}.
\]
Both $\rho$ and $\delta$ are $1$-Lipschitz. By
Lemma~\ref{rev:active}, for $Y\in B_Q$, $Q\in\mathcal A$,
\[
 a_0\ell(Q)\le\delta(Y)\le b_0\ell(Q),\quad
 d(Y,x_Q)\le b_0\ell(Q)\quad\text{ and }\quad d(Y,x_S)\le(b_0+C_d)L .
\]
Fix $A>\max\{10,2(1+b_0)/a_0\}$ and $M>b_0+C_d+1$.
Choose a smooth $\phi$ with values in $[0,1]$, equal to one on
$B(x_S,ML)$, supported in $B(x_S,2ML)$, with $|\nH\phi|\le C_M/L$.
Take a smooth $\theta:[0,\infty)\to[0,1]$ equal to one on $[0,A]$,
zero on $[2A,\infty)$, with $|\theta'|\ \lesssim A^{-1}$. Set
\[
 \chi=\phi\,\theta(\rho/\delta)\ \text{ on }\Hn\setminus E,
 \quad \chi=0\ \text{ on }E .
\]
We have $\chi=1$ on each selected ball. Since $\mathcal A$ is finite,
its minimum cube length is positive, and
\[
  \inf_{\supp\chi}\delta\ge\frac{1}{2A}\min_{Q\in\mathcal A}\ell(Q)>0 .
\]
With $A,M$ now fixed, choose $m_0$ so large that
\[
 \gamma^{m_0}<\min\left\{
   a_*,\frac{c_{\rm pole}}{8M},\frac{1}{20MC_d},
   \frac{a'_{2A}}{2M}\right\}.
\]
Since $L\le\gamma^{m_0}\ell(R)$, this gives $2ML<\delta(p_R)/4$,
$2ML<\diam E/10$ and $2ML<a'_{2A}\ell(R)$, uniformly in $\mathcal A$
and $S$. The second bound uses $\ell(R)\le C_d\diam E$ for bounded $E$.

We claim that
\begin{equation}\label{rev:eq-cutoff-cost}
 \int_{\Hn}|\nH\chi|\, d p \lesssim L^s .
\end{equation}
By \eqref{eq:lip-bound}, $|\nH\rho|,|\nH\delta|\le1$ a.e.
On the transition set we have
\[
 \bigl|\nH(\rho\delta^{-1})\bigr|
   \le \delta^{-1}+\rho\delta^{-2}
   \le (1+2A)\delta^{-1}.
 \]
The chain rule along horizontal lines therefore gives
\[
 |\nH\chi(Y)|\le
 C_{A,M}\one_{B(x_S,2ML)}(Y)
 \left[L^{-1}+\delta(Y)^{-1}
 \one_{\{A\delta\le\rho\le 2A\delta\}}(Y)\right]
\]
off $E$, with the gradient zero in a neighborhood of $E$. The
first term has integral at most $C L^{D-1}$. For the second, let
$U_j$ be the points of the indicated transition in $B(x_S,2ML)$
with $r_j\le\delta(Y)<2r_j$, where $r_j=2^{-j}L$, $j\in\mathbb Z$.
For $Y\in U_j$, a nearest point $\xi\in E$ gives
$E\cap B(\xi,r_j/2)\subset B(Y,3r_j)$, so
$\sigma(E\cap B(Y,3r_j))\gtrsim r_j^s$ by ADR. Every
$x\in E\cap B(Y,3r_j)$ satisfies
\[
 d(x,x_S)\le 8ML \quad\text{ and }\quad
  (A-3)r_j\le\rho(x)\le(4A+3)r_j ,
\]
because $r_j\le\delta(Y)\le2ML$. Fubini's theorem and
$|B(x,3r_j)|\lesssim r_j^D$ now yield
\[
 \int_{U_j}\frac{\, d Y}{\delta(Y)}
 \lesssim r_j^{-s-1}
 \int_{U_j}\int_{E\cap B(Y,3r_j)}\, d\sigma(x)\, d Y
 \lesssim
 \int_{E\cap B(x_S,8ML)}
 \one_{\{(A-3)r_j\le\rho(x)\le(4A+3)r_j\}}\, d\sigma(x).
\]
For fixed $x$ there are at most
$2+\log_2((4A+3)/(A-3))$ admissible $j$. Summing and using the
ADR upper bound gives \eqref{rev:eq-cutoff-cost}.

For $Y$ in the support of $\chi$ choose $Q\in\mathcal A$
attaining $\rho(Y)$. Then $\ell(Q)+d(Y,x_Q)\le2A\delta(Y)$.
Since $\delta(Y)\le2ML<a'_{2A}\ell(R)$, \eqref{rev:cone} gives
$\sup_{B(Y,\delta(Y)/4)}u_R\lesssim_A\delta(Y)$. This ball is disjoint
from $E$ and the pole. Apply \eqref{rev:interior} with $t=\delta(Y)/8$
through order three and use $T=[X_1,Y_1]$ to get
\[
 u\lesssim\delta,\quad |g|\lesssim 1,\quad
  |H|+|v|\lesssim\delta^{-1} \quad\text{ and }\quad
   |\nH v|\lesssim\delta^{-2}.
\]
In particular $|f|+|h|\lesssim1$ and
$|e|+|w|\lesssim\delta^{-1}$. Hence on $\supp\chi\cap V_R$,
\[
 |\mathcal F|
 \le 2u|f|\,|e|+ f^2|g|+2|h|b|g|
      +u|h|(4|e|+2|w|)+(2n-3)h^2|g|
 \lesssim 1 .
\]

The restriction of $\chi$ to $V_R$ has compact support in
$V_R\setminus\{p_R\}$, since $\partial V_R\subset E$ and the
cutoff vanishes near $E$ and the pole. We may therefore integrate
by parts against $\mathcal F$, either by the definition of weak
horizontal derivatives or by smoothing the cutoff on this open set.
Lemma~\ref{rev:flux} and
\eqref{rev:eq-cutoff-cost} give
\[
 \int_{V_R}\chi u|\nH u|^2|H|^2\, d p
 \le-\int_{V_R}\langle\nH\chi,\mathcal F\rangle\, d p
 \lesssim L^s .
\]
Finally, if $Y\in B_Q$, then $\ell(Q)\simeq\delta(Y)$, allowing
only boundedly many generations at $Y$. At a fixed generation of
side length $r$, all such cubes lie in $E\cap B(Y,(b_0+C_d)r)$,
are disjoint, and have measure $\gtrsim r^s$. The ADR upper
bound thus limits their number uniformly. Since $B_Q\subset V_R$
and $\chi=1$ on $B_Q$, we obtain
\[
 \sum_{Q\in\mathcal A}\one_{B_Q} \lesssim \chi\one_{V_R} \quad\text{ and }\quad
 \sum_{Q\in\mathcal A}\mathcal I_R(Q)
\lesssim \int_{V_R}\chi u|\nH u|^2|H|^2\, d p
\lesssim L^s\lesssim\sigma(S).
\]
Taking the supremum over finite $\mathcal A$ proves
\eqref{rev:eq-tree-energy}.
\end{proof}

\subsection{Failure of half-space approximation}

\begin{lemma}\label{rev:detect}
There is a structural $K_0$ such that for each $0<\eta<1/2$ there
exist an integer $m_\eta$ and $\tau_\eta>0$ with the following
property. If $Q\in\mathrm{Tree}(R)$ is at least $m_\eta$
generations below $R$ and $Q\in\mathcal B_\eta(K_0)$, then
\begin{equation}\label{rev:detector-energy}
 \mathcal I_R(Q)\ge \tau_\eta\ell(Q)^s .
\end{equation}
\end{lemma}

\begin{proof}
Write $u=u_R$, $r=\ell(Q)$ and $B_Q=B(Y_Q,b_*r)$.
Choose structural $C_*,b_*,c_*>0$ such that
$d(x_Q,Y_Q)\le C_*r$, $\inf_{B_Q}\delta_E\ge c_*r$,
and $\inf_{B_Q}u\ge c_*r$, as in Lemma~\ref{rev:active}. Fix
$K_0=C_*+2$, $T_0=\eta^{-2}$ and $L=10(1+C_*+b_*+T_0)$.
Choose $m_\eta$ so that $r\le a_*\ell(R)$ and the growth estimate \eqref{rev:window}
applies on $B(x_Q,4Lr)$, $4Lr<\delta_E(p_R)/2$, and
$4Lr<\diam E$ for bounded $E$. Since
$\delta_E(p_R)\gtrsim\ell(R)$ by Definition~\ref{def:corona}, and
$\ell(R)\lesssim\diam E$ in the bounded case, this choice is uniform.
The enlarged-ball growth estimate uses the upper density bound on a
same-tree ancestor with $\lambda>C_d$.

Normalize $x_Q$ to $0$ by left translation and change distances
by the factor $1/r$. The normalized function
$U(X)=r^{-1}u(x_Q\delta_r X)$ satisfies, away from the rescaled
boundary and pole,
\[
 \nH U(X)=(\nH u)(x_Q\delta_r X),\quad
 \nH^2 U(X)=r(\nH^2u)(x_Q\delta_r X).
\]
Thus, with $\widetilde Y_Q=\delta_{1/r}(x_Q^{-1}Y_Q)$,
\[
 \int_{B(\widetilde Y_Q,b_*)}U|\nH U|^2|\nH^2U|^2\, d X
 =r^{1-D}\int_{B_Q}u|\nH u|^2|\nH^2u|^2\, d p
 =r^{-s}\mathcal I_R(Q).
\]
Left translation and dilation take vertical planes and their two sides
to vertical planes and their corresponding sides. In particular they
preserve the conditions in Definition~\ref{def:WHSA} with the length normalized to one.
On $B(0,4L)$, the zero extension of $U$ is nonnegative, uniformly
bounded by $C_L$ and harmonic off the rescaled boundary. This includes
the components on which it is identically zero.

If \eqref{rev:detector-energy} fails for every $\tau_\eta>0$ with
these data fixed, take normalized examples
$E_j,U_j,Y_j$ with $0\in E_j$, energies tending to zero, and cubes
failing the half-space test. The $1$-Lipschitz functions
$d(\cdot,E_j)$ vanish at $0$. By properness and diagonal extraction
they converge locally uniformly to $d(\cdot,E_\infty)$ for a closed
set $E_\infty$ containing $0$. Indeed, for fixed $X$ the nearest
points $P_j\in E_j$ satisfy $d(P_j,0)\le2d(X,0)$. If $D_\infty$
is the limiting function and $P$ a cluster point of $P_j$, then
$D_\infty(P)=0$ and $D_\infty(X)=d(X,P)$. As $D_\infty$ is
$1$-Lipschitz, this identifies it with the distance to its zero set.

The $U_j$ are equicontinuous on $\overline B(0,L)$. For
$X\in B(0,2L)$ with $d(X,E_j)<1/2$, the boundary decay estimate \eqref{rev:holder} at a nearest
point of $E_j$ with radius $1$ gives
\[
                 0\le U_j(X)\le C_L d(X,E_j)^\alpha .
\]
For completeness, fix $0<d_0<1/8$. If $X,X'\in\overline B(0,L)$
and $d(X,X')<d_0$, then for $d(X,E_j)<2d_0$ the preceding bound
gives $|U_j(X)-U_j(X')|\le C_Ld_0^\alpha$. Otherwise the ball
$B(X,d_0)$ stays at distance at least $d_0$ from $E_j$. Since
$TU_j=[X_1,Y_1]U_j$, \eqref{rev:interior} and \eqref{eq:fields} give
\[
 \sup_{B(X,d_0)}|\nabla_{\mathrm{Eucl}}U_j|
 \le C_L\bigl(d_0^{-1}+d_0^{-2}\bigr).
\]
The Euclidean segment between $X$ and $X'$ lies in $B(X,d_0)$,
since a left translation is affine in exponential coordinates and
$B(0,d_0)$ is convex. Also $|X-X'|_{\mathrm{Eucl}}\le C_Ld(X,X')$
on this ball by the group law. Choose $d_0$ first and then
$d(X,X')$ small compared to $d_0^2$.
Pass to a subsequence with $U_j\to U_\infty$ uniformly on
$\overline B(0,L)$. Approximating limiting boundary points by points
of $E_j$ gives $U_\infty=0$ on $E_\infty\cap B(0,L)$.
Every compact subset of $B(0,L)\setminus E_\infty$ has a neighborhood
disjoint from $E_j$ for all sufficiently large $j$. The limit is
therefore distributionally harmonic there, hence smooth, and
\eqref{rev:interior} applied to the differences $U_j-U_\infty$
gives local uniform convergence of the horizontal derivatives.
Interior Harnack and nonnegativity therefore imply
\begin{equation}\label{rev:interface}
 \partial\{U_\infty>0\}\cap B(0,L)\subset E_\infty ,
\end{equation}
where the positivity set is taken in $B(0,L)$.

Take $Y_j\to Y$ with $d(0,Y)\le C_*$. The ball $B(Y,b_*/2)$ is
eventually contained in $B(Y_j,b_*)$, is separated from $E_\infty$,
and satisfies $U_\infty\ge c_*$ there. By local convergence of the
derivatives and the normalization of the energy,
\[
 c_*\int_{B(Y,b_*/2)}
    |\nH U_\infty|^2|\nH^2U_\infty|^2\, d X
 \le \liminf_{j\to\infty}
 \int_{B(Y_j,b_*)}U_j|\nH U_j|^2|\nH^2U_j|^2\, d X=0 .
\]
The integrand on the left is continuous and vanishes identically. The ordered Hessian vanishes on
$\{\nH U_\infty\ne0\}$ and in the interior of $\{\nH U_\infty=0\}$,
where each first horizontal derivative is identically zero. The union
of these open sets is dense. Continuity implies
$Z_i Z_jU_\infty=0$ throughout the ball for all horizontal fields in
\eqref{eq:fields}. Thus $[X_1,Y_1]U_\infty=\partial_tU_\infty=0$.
Locally $U_\infty$ depends only on $z$ and has zero Euclidean Hessian
in $z$. Connectedness gives a single affine function
$p(X)=v\cdot z(X)+b$ on the ball.

Let $\mathcal O$ denote the connected component of
$\{U_\infty>0\}\cap B(0,L)$ containing $Y$.
Since $U_\infty=0$ on $E_\infty\cap B(0,L)$, it is harmonic on $\mathcal O$.
The localized fundamental-solution argument for \eqref{rev:interior}
gives real analyticity there. The analytic function $U_\infty-p$
vanishes on $B(Y,b_*/2)\subset \mathcal O$, so the identity theorem gives
$U_\infty=p$ throughout $\mathcal O$.
The set $V=\{p>0\}\cap B(0,L)$ is connected,
because the Kor\'anyi ball at $0$ is the Euclidean convex set
$\{|z|^4+16t^2<L^4\}$. The set $\mathcal O$ is nonempty and relatively open
in $V$. If $X\in V$ is a limit of points of $\mathcal O$, continuity gives
$U_\infty(X)=p(X)>0$. A connected positivity neighborhood of $X$
meets $\mathcal O$, so $X\in \mathcal O$. Thus $\mathcal O$ is relatively closed in $V$ and
$\mathcal O=V$. As $U_\infty(0)=0$ and $U_\infty(Y)\ge c_*$, we have
$p(0)\le0$ and $v\ne0$. Put $h=p/|v|$. Since $h(Y)>0$ and
$h$ is $1$-Lipschitz, $-C_*\le h(0)\le0$. Moreover,
\[
 E_\infty\cap H_h\cap B(0,L)=\varnothing \quad\text{ and }\quad
  \Pi_h\cap B(0,L)\subset E_\infty .
\]
For the second inclusion approach any indicated planar point from
$V$, where $U_\infty=p$. Its value is zero by continuity, so it
belongs to the relative boundary in \eqref{rev:interface}.

Put $e=\eta/4$ and
$\xi_j=\sup_{\overline B(0,T_0+1)}|d(\cdot,E_j)-d(\cdot,E_\infty)|$.
Thus $\xi_j\to0$. The compact set
$\{h\ge e\}\cap\overline B(0,T_0)$ is disjoint from $E_\infty$ and
hence from $E_j$ for large $j$. For $X\in\{h=e\}\cap B(0,T_0)$,
the point $X_0=X\exp(-ev/|v|)$ lies in
$\Pi_h\cap\overline B(0,T_0+1)\subset E_\infty$. Hence
\[
 d(X,E_j)\le d(X,X_0)+d(X_0,E_j)\le e+\xi_j<\eta
\]
uniformly for large $j$.
Finally $d(0,\{h=e\})=|h(0)-e|<K_0$. The shifted plane and its
open side $\{h>e\}$ satisfy the test in Definition~\ref{def:WHSA} for the normalized
examples, a contradiction.
\end{proof}

\section{Geometric characterizations of UR}\label{sec:UR}
Since the equivalence of UR and $\BWGL_v$ follows from \cite[Theorem~1.2]{Cao2}, to demonstrate Theorem~\ref{thm:UR}, it suffices to prove
\begin{align*}
\BWGL_v \, \Longrightarrow \, 
\WHSA_v \, \Longrightarrow \, 
\BAUP_v \, \Longrightarrow \, \BWGL_v.
\end{align*}
These implications wil be shown in Propositions~\ref{geom:prop:bwgl-whsa}, \ref{geom:prop:whsa-baup} and~\ref{geom:prop:baup-bwgl}, respectively. For the first implication we translate an approximating plane obtained at a larger scale. For the second we collect the planes supplied by Definition~\ref{def:WHSA} at a finer scale. The last implication uses horizontal lines to detect separated pieces of the approximating union of planes. We sum over scales using Lemma~\ref{geom:lem:width}.

\begin{proposition}\label{geom:prop:bwgl-whsa}
If $E$ satisfies $\BWGL_v$, it satisfies $\WHSA_v$ with $K_0=1$.
\end{proposition}
\begin{proof}
Fix $0<\eta<1/2$ and put $L=10$, $M_\circ=10(C_d+1)$.
For each $Q$ having a sufficiently large ancestor, let $S$ be
the first ancestor with
\begin{equation}\label{geom:eq:ancestor}
 L\eta^{-2}\ell(Q)\le\ell(S)<\gamma^{-1}L\eta^{-2}\ell(Q).
\end{equation}
Set $\delta=c\eta^3$, where $c=\gamma/(16L)$.
If
$b\beta_{v,E}(x_S,M_\circ\ell(S))\le\delta/(2M_\circ)$, choose a
vertical plane $P_0=\{h=0\}$ with total bilateral error at most
$e=\delta\ell(S)$ in that ball. The factor $2$ avoids any need
to attain the infimum in Definition~\ref{def:BWGL}.

Write $h(z,t)=\nu\cdot z-b$, $|\nu|=1$. By \eqref{geom:eq:ancestor},
\[
 d(x_Q,x_S)+\eta^{-2}\ell(Q)+3e
 \le (C_d+1/L+3\delta)\ell(S)<M_\circ\ell(S).
\]
Thus the smaller testing ball remains inside the larger one even
after a displacement of length $3e$. Take $P=\{h=3e\}$ and
$H=\{h>3e\}$. On $E\cap B(x_Q,\eta^{-2}\ell(Q))$ we have $|h|\le e$,
so this set misses $H$.
Since $|h(x_Q)|\le e$, $d(x_Q,P)\le4e$. 
For $p\in P\cap B(x_Q,\eta^{-2}\ell(Q))$, the point
$p'=p\exp(-3e\nu)$ lies on $P_0$ and stays in the larger
testing ball. Thus
\[
 d(p,E)\le3e+d(p',E)\le4e
 \le4c\gamma^{-1}L\eta\ell(Q)\le\eta\ell(Q).
\]
These are all the WHSA conditions, with $K_0=1$.
Hence every bad cube with the required ancestor has
$b\beta_{v,E}(x_S,M_\circ\ell(S))>\delta/(2M_\circ)$.
Such ancestors form a Carleson family by Lemma~\ref{geom:lem:dyadicbw}.
Here $M_\circ>C_d+2$ depends only on the grid. Since
\eqref{geom:eq:ancestor} fixes the generation offset and
$d(x_Q,x_S)\le C_d\ell(S)$, Lemma~\ref{geom:lem:transfer} applies.
For bounded $E$, cubes lacking the ancestor in
\eqref{geom:eq:ancestor} occupy at most $C(1+|\log\eta|)$ top
generations. They are also Carleson.
\end{proof}

\begin{proposition}\label{geom:prop:whsa-baup}
If $E$ satisfies $\WHSA_v$, then $E$ satisfies $\BAUP_v$.
\end{proposition}
\begin{proof}
Fix the BAUP aperture $A\ge A_{\min}$ and an accuracy $0<\varepsilon<1$.
Choose an integer $m\ge1$ so that $t=\gamma^m$ satisfies
\[
 t<\min\{1/2,\eta_0,\,(2A+C_d+1)^{-1},\,
                    \varepsilon/(C_d+K_0+1)\}.
\]
We use $t$ both as the WHSA accuracy and as the ratio of the two
cube scales. Fix $Q\in\cD$ and write $B_Q=B(x_Q,A\ell(Q))$. Let
$\mathcal T_Q$ consist of all cubes $T$ with $\ell(T)=t\ell(Q)$
that meet $B_Q$, whether or not $T$ is a descendant of $Q$.
The cubes in $\mathcal T_Q$ cover $E\cap B_Q$. By disjointness,
\eqref{eq:dyadic} and upper regularity,
\[
 \#\mathcal T_Q\,(t\ell(Q))^s
 \lesssim\sum_{T\in\mathcal T_Q}\sigma(T)
 \le \sigma(B(x_Q,(A+C_dt)\ell(Q)))
 \lesssim (A+C_dt)^s\ell(Q)^s .
\]
In particular only finitely many planes will be needed.

Suppose each $T\in\mathcal T_Q$ is $t$-WHSA-good, and let $P_T$
be its vertical plane. Set $\Sigma_Q=\bigcup_{T\in\mathcal T_Q}P_T$.
For $y\in E\cap B_Q$, let $T\in\mathcal T_Q$ contain $y$.
The proximity condition gives
\[
 d(y,\Sigma_Q)\le d(y,x_T)+d(x_T,P_T)
     \le (C_d+K_0)t\ell(Q)<\varepsilon\ell(Q).
\]
Conversely, if $p\in\Sigma_Q\cap B_Q$, choose $T\in\mathcal T_Q$
such that $p\in P_T$ and choose $y_T\in T\cap B_Q$. Then
\[
 d(p,x_T)\le d(p,x_Q)+d(x_Q,y_T)+d(y_T,x_T)
   <(2A+C_dt)\ell(Q)<t^{-1}\ell(Q)=t^{-2}\ell(T).
\]
Thus $p$ lies in the WHSA testing ball of $T$, and its plane-filling
condition yields $d(p,E)\le t\ell(T)=t^2\ell(Q)<\varepsilon\ell(Q)$.
Together the two estimates prove $\mathcal E_A(Q,\Sigma_Q)\le\varepsilon$.
No relation between the normals of the planes is needed.

Consequently every $(\varepsilon,A)$-BAUP-bad $Q$ has a $t$-WHSA-bad
witness $T\in\mathcal T_Q$ satisfying
\[
 \ell(T)=\gamma^m\ell(Q) \quad\text{and}\quad
 d(x_T,x_Q)\le(A+C_dt)\ell(Q).
\]
For the fixed $A,\varepsilon$ the generation offset $m$ is fixed, and
the bad witnesses form a Carleson family by $\WHSA$.
Specifically, Lemma~\ref{geom:lem:transfer} gives
\[
 \sum_{\substack{Q\subset R\\Q\text{ fails }(\varepsilon,A)\text{-BAUP}}}
 \sigma(Q)\le C_{m,A}(1+C_t)\sigma(R),
 \quad R\in\cD,
\]
where $C_t$ is the Carleson constant in Definition~\ref{def:WHSA}.
The construction uses only finer generations and hence
also applies to bounded $E$.
\end{proof}

\begin{proposition}\label{geom:prop:baup-bwgl}
Suppose that $E$ satisfies $\BAUP_v$. For every $M>C_d+2$ and $\tau>0$,
the cubes with $b\beta_{v,E}(x_Q,M\ell(Q))>\tau$ form a Carleson family.
Consequently $E$ satisfies $\BWGL_v$.
\end{proposition}

Fix $M>C_d+2$, put $M_1=10(M+1)$, and take
$A>\max\{A_{\min},100(M_1+C_d+1)\}$. For $0<\varepsilon<1$, let
$\mathcal B_\varepsilon$ be the $(\varepsilon,A)$-BAUP bad family, with Carleson
constant $C_{\rm BA}(A,\varepsilon)$. For every other cube $T$, fix a
nonempty family $\mathcal P_T$ of vertical planes whose union
$\Sigma_T$ satisfies $\mathcal E_A(T,\Sigma_T)\le\varepsilon$ as in
Definition~\ref{def:BAUP}. We write $P=\{h_P=0\}$ with
$h_P(z,t)=\nu_P\cdot z-b_P$ and $|\nu_P|=1$, as in
\eqref{geom:eq:affine}.
Our aim is to show that if $Q$ admits such a model but has a
large bilateral $\beta$-number, many horizontal lines meet the
model in two well separated places. A line that meets the model
need not meet $E$. We therefore enlarge $E$ locally by adding one
sphere per bad cube. Their total area is controlled by the packing
hypothesis. The point of the next lemma is that these spheres suffice
to preserve most of the intersections as we pass to smaller scales.

Fix $C_{\rm cap}=2(C_d+1)$ and
$L_{\rm loc}>10(A+C_{\rm cap}+C_d+1)$. For a root $R$, let $\mathcal R_R$
be the cubes of its generation meeting $B(x_R,L_{\rm loc}\ell(R))$.
They have bounded cardinality, since
\[
 \#\mathcal R_R\,\ell(R)^s
 \lesssim\sum_{R'\in\mathcal R_R}\sigma(R')
 \le\sigma\bigl(B(x_R,(L_{\rm loc}+C_d)\ell(R))\bigr)
 \le C_{L_{\rm loc}}\sigma(R).
\]
Put
\[
 \mathcal B_\varepsilon(R)=\{T\in\mathcal B_\varepsilon:T\subset R'
                                  \text{ for some }R'\in\mathcal R_R\}
\]
and define
\[
 F_R=\overline{\left(E\cap\overline B(x_R,2L_{\rm loc}\ell(R))\right)
       \cup\bigcup_{T\in\mathcal B_\varepsilon(R)}
          \partial B(x_T,C_{\rm cap}\ell(T))}.
\]
For $T\subset R'\in\mathcal R_R$ we have
\[
 d(x_T,x_R)+C_{\rm cap}\ell(T)
 \le (L_{\rm loc}+C_d+C_{\rm cap})\ell(R)<2L_{\rm loc}\ell(R).
\]
Only finitely many spheres have radius above a given positive
threshold, by the packing bound. An accumulation
point of spheres with radii tending to zero belongs to $E$,
because their centers belong to $E$. Thus taking the closure
adds no points outside the displayed portion of $E$, and
Lemma~\ref{geom:lem:spheres} gives
\begin{equation}\label{geom:eq:area}
 \cH^s(F_R)\le C_{L_{\rm loc}}\sigma(R)+C\sum_{T\in\mathcal B_\varepsilon(R)}\ell(T)^s
 \le C_{L_{\rm loc}}(1+C_{\rm BA}(A,\varepsilon))\sigma(R).
\end{equation}
The set $F_R$ is compact and is the same for every $Q\subset R$.

\begin{lemma}\label{geom:lem:continuation}
Let $Q\subset R$, $0<\rho\le1$, and $U=B(c,\rho\ell(Q))\subset
B(x_Q,M_1\ell(Q))$. Fix a horizontal unit vector $v$. Suppose that
each line of a family $\mathcal A_v$ of lines of direction $v$ has
a point $p_0\in B(c,\rho\ell(Q)/4)$ with $d(p_0,E)\le\varepsilon\ell(Q)$.
There are fixed $c_*>0$ and $C<\infty$ such that, for $0<\kappa<1/10$
and $\varepsilon\le c_*\rho\kappa^2$,
\begin{equation}\label{geom:eq:loss}
 m_v^*\{w:wV_v\in\mathcal A_v,\ wV_v\cap F_R\cap U=\varnothing\}
 \le C\kappa\ell(Q)^s.
\end{equation}
Here $m_v^*$ denotes outer measure.
\end{lemma}
\begin{proof}
Put $L_0=100(C_d+1)$, $C_0=L_0/\gamma$ and
$C_s=2(C_{\rm cap}+C_d+2)$. Fix
\[
 0<c_*<\min\{(8C_0)^{-1},[100(20+C_s C_0+C_0)]^{-1},(2C_d)^{-1}\}.
\]
The constants in this lemma are independent of the Carleson bound
$C_{\rm BA}(A,\varepsilon)$. At every step there are three possibilities.
A bad cube provides a sphere on the line, a transverse plane lets us
move closer to $E$ along the line, and a family of nearly tangent
planes leads to the exceptional set estimated in \eqref{geom:eq:loss}.

If $p_0\in E$, the line already meets $F_R$ in $U$. Otherwise,
starting with $k=0$, stop as soon as $p_k\in E$. If $p_k\notin E$, take
a nearest point $a_k\in E$ (closedness and properness) and put
$d_k=d(p_k,a_k)>0$, $r_k=d_k/\kappa$. Let $T_k$ contain $a_k$ at scale
\begin{equation}\label{geom:eq:testingscale}
 L_0d_k/\kappa^2\le\ell(T_k)<C_0d_k/\kappa^2.
\end{equation}
Indeed, choose the smallest dyadic length at least
$L_0d_k/\kappa^2$. Initially
$C_0d_0/\kappa^2\le C_0c_*\rho\ell(Q)<\ell(Q)$, so such a
generation exists even for bounded $E$. The contraction below gives
the same conclusion at every later step.

If $T_k$ is bad, then
$d(p_k,x_{T_k})\le d_k+C_d\ell(T_k)<C_{\rm cap}\ell(T_k)$.
The ray $t\mapsto p_k\exp(tv)$ reaches the sphere
$\partial B(x_{T_k},C_{\rm cap}\ell(T_k))$ for some
$0<t<C_s\ell(T_k)$. In fact, by \eqref{geom:eq:horizontal},
\[
 d\bigl(p_k\exp(C_s\ell(T_k)v),x_{T_k}\bigr)
 \ge C_s\ell(T_k)-d(p_k,x_{T_k})>C_{\rm cap}\ell(T_k).
\]
Continuity gives the required intersection, at which we stop.

If $T_k$ is good, consider \emph{all} $P\in\mathcal P_{T_k}$ with
$d(a_k,P)\le10r_k$. There is at least one such plane. Indeed, by
forward approximation at $a_k$ some plane satisfies
\[
 d(a_k,P)\le2\varepsilon\ell(T_k)\le2C_0\varepsilon\kappa^{-2}d_k\le d_k/4 .
\]
The factor two allows for the possibility that $\Sigma_{T_k}$ is
not closed.
If one of the indicated planes has $|\nu_P\cdot v|\ge\kappa$, use it and put
\[
 p_{k+1}=p_k\exp\bigg(-\frac{h_P(p_k)}{\nu_P\cdot v}\,v\bigg)\in P.
\]
Since $|h_P(p_k)|\le d_k+10r_k$, \eqref{geom:eq:affine} gives
\[
 d(p_{k+1},p_k)\le11d_k/\kappa^2 \quad\text{ and }\quad
 d(p_{k+1},a_k)\le12d_k/\kappa^2.
\]
It follows from \eqref{geom:eq:testingscale} that
$d(p_{k+1},x_{T_k})\le(C_d+12/L_0)\ell(T_k)<A\ell(T_k)$.
Backward approximation at $p_{k+1}$ gives
\begin{equation}\label{geom:eq:contraction}
 d_{k+1}=d(p_{k+1},E)\le\varepsilon\ell(T_k)
       \le C_0\varepsilon\kappa^{-2}d_k\le d_k/4.
\end{equation}
If no such transverse plane exists, stop and record the ball
$B(a_k,r_k)$. For this ball we know
\begin{equation}\label{geom:eq:all-tangent}
|\nu_P\cdot v|<\kappa,\quad
 P\in\mathcal P_{T_k},\ d(a_k,P)\le10r_k.
\end{equation}

We verify that the construction stays inside $U$. Indeed,
\eqref{geom:eq:contraction} gives $d_k\le4^{-k}d_0$, and hence
\begin{align*}
 \sum_{\text{transverse steps }k}d(p_{k+1},p_k)
 &\le \frac{11d_0}{\kappa^2}\sum_{k\ge0}4^{-k}
     =\frac{44d_0}{3\kappa^2},\\
 \frac{44d_0}{3\kappa^2}
 +\sup_k\bigl(d_k+r_k+C_s\ell(T_k)\bigr)
 &\le (44/3+2+C_s C_0)\frac{d_0}{\kappa^2}
 <\rho\ell(Q)/4 .
\end{align*}
The supremum is over steps with $d_k>0$. The iterates, the recorded
balls and any final intersection with a sphere therefore lie in
$B(c,\rho\ell(Q)/2)$. To see that the sphere used at a bad $T_k$
belongs to $F_R$, note that $a_k\in U$ and
\[
 d(a_k,x_R)\le d(a_k,x_Q)+d(x_Q,x_R)
 \le (M_1+C_d)\ell(R)<L_{\rm loc}\ell(R).
\]
The ancestor of $T_k$ at the generation of $R$ contains $a_k$
and hence belongs to $\mathcal R_R$. In an infinite run the
iterates converge on the line inside $U$, and \eqref{geom:eq:contraction}
puts the limit in $E\cap U\subset F_R$. Thus every line missing
$F_R\cap U$ ends at a recorded ball satisfying \eqref{geom:eq:all-tangent}.

Collect these balls for the missing lines. The metric $5r$ covering
argument gives disjoint selected balls $B_i=B(a_i,r_i)$ to which
every original ball $B(a,r)$ can be assigned so that
$r\le2r_i$ and $d(a,a_i)\le3r_i$. Indeed, select maximal disjoint
subfamilies in successive decreasing dyadic ranges of radii,
discarding balls that meet a previous choice. Separability makes the
disjoint selection countable. Let $p$ be the final iterate for a line
assigned to $B_i$, and let $T_i$ be the testing cube for the selected
ball. By \eqref{geom:eq:testingscale},
\[
 L_0\kappa^{-1}r_i\le\ell(T_i)<C_0\kappa^{-1}r_i \quad\text{ and }\quad
 \varepsilon\ell(T_i)\le\kappa r_i/8 .
\]
Consequently $d(p,a)=\kappa r\le 2\kappa r_i$ and
$d(a,x_{T_i})\le 3r_i+C_d\ell(T_i)<A\ell(T_i)$.
By forward approximation at $a\in E$, some $P\in\mathcal P_{T_i}$
satisfies $d(a,P)\le2\varepsilon\ell(T_i)\le\kappa r_i/4$.
Thus $d(a_i,P)<4r_i$ and \eqref{geom:eq:all-tangent} for the selected ball
gives $|\nu_P\cdot v|<\kappa$. For $|u|\le r_i$ and $x=p\exp(uv)$ we therefore have
\begin{align*}
 d(x,P)&\le d(p,a)+d(a,P)+|u|\,|\nu_P\cdot v|
             \le (2+1/4+1)\kappa r_i<4\kappa r_i,\\
 d(x,a_i)&\le |u|+d(p,a)+d(a,a_i)<5r_i.
\end{align*}
Move horizontally from $x$ to $x'=x\exp(-h_P(x)\nu_P)\in P$.
Then $d(x',a_i)<6r_i$, so $x'$ belongs to the testing ball of
$T_i$ by \eqref{geom:eq:testingscale}. Its backward error is at most
$\varepsilon\ell(T_i)\le\kappa r_i/8$. Hence
\[
 \{p\exp(uv): |u|\le r_i\}\subset
 V_i:=\{x\in B(a_i,7r_i):d(x,E)<5\kappa r_i\}.
\]
This last set is independent of which plane was used. Every assigned
line $wV_v$ satisfies
$\int_\R\one_{V_i}(w\exp(tv))\,dt\ge2r_i$. Call the set of assigned
parameters $A_i$. The last integral is measurable in $w$, even if
the choices that produced $A_i$ were not measurable. By
\eqref{geom:eq:fiber} and Lemma~\ref{geom:lem:volume},
\[
 m_v^*(A_i)
 \le\frac{1}{2r_i}\int_{W_v}\int_\R
      \one_{V_i}(w\exp(tv))\,dt\,dm_v(w)
 =\frac{\kappa_n}{2r_i}|V_i| \lesssim \kappa r_i^s.
\]
Here $5\kappa r_i<r_i$, and for bounded $E$ we have
$r_i\le\varepsilon\ell(Q)/\kappa\le c_*\rho\kappa C_d\diam E<\diam E$.
The disjoint balls $B_i$ are centered on $E$ and lie in $U$. Thus
\[
 \sum_i m_v^*(A_i)\lesssim\kappa\sum_i r_i^s
 \lesssim\kappa\sum_i\sigma(B_i)\lesssim\kappa\sigma(U)
 \lesssim\kappa\rho^s\ell(Q)^s.
\]
By countable subadditivity and $\rho\le1$, this proves
\eqref{geom:eq:loss}.
\end{proof}

\begin{lemma}\label{geom:lem:crossing}
For each $0<\tau<1$, there are
$0<\rho_\tau\le1$, $a_\tau,b_\tau>0$, and $\varepsilon_\tau^{(0)}>0$
with the following property. If a good cube $Q$ has
$b\beta_{v,E}(x_Q,M\ell(Q))>\tau$ and
$0<\varepsilon<\varepsilon_\tau^{(0)}$, then there are balls
$U_i=B(c_i,\rho_\tau\ell(Q))$, $i=1,2$, such that
\[
 U_1\cup U_2\subset B(x_Q,M_1\ell(Q)) \quad\text{ and }\quad
 d(U_1,U_2)\ge a_\tau\ell(Q),
\]
and a measurable line family $\mathcal L_Q$ with
$\mathfrak h(\mathcal L_Q)\ge b_\tau\ell(Q)^s$.
Each of its lines has points
\[
 q_i\in\Sigma_Q\cap B(c_i,\rho_\tau\ell(Q)/4),\quad
 d(q_i,E)\le\varepsilon\ell(Q),\quad i=1,2.
\]
\end{lemma}

\begin{proof}
Normalize $x_Q=0$ and $\ell(Q)=1$. Take
$\varepsilon_\tau^{(0)}=\min\{1/4,\tau M/16\}$. Forward approximation at
the center supplies $P_1\in\mathcal P_Q$ with $d(0,P_1)\le2\varepsilon$.
The supremum of $d(\cdot,E)$ on $P_1\cap B(0,M)$ is at most $\varepsilon$.
Since $b\beta_{v,E}(0,M)>\tau$, for this particular $P_1$ there is
$y\in E\cap B(0,M)$ with $d(y,P_1)>\tau M/2$. Choose
a plane $P_2\in\mathcal P_Q$ and $q\in P_2$ with $d(q,y)\le2\varepsilon$. Then
\[
 d(q,P_1)>\tau M/4 \quad\text{ and }\quad d(0,q)<M+1,\quad P_2\ne P_1.
\]
Orient the equations of $P_1,P_2$ so that their unit normals satisfy
$\nu_1\cdot\nu_2\ge0$ and put $v_0=(\nu_1+\nu_2)/|\nu_1+\nu_2|$. Then
$\nu_i\cdot v_0\ge 1/\sqrt2$. The line $qV_{v_0}$ meets $P_1$
at $p=q\exp(-h_{P_1}(q)v_0/(\nu_1\cdot v_0))$. Thus
\[
 \tau M/4<d(p,q)=\frac{|h_{P_1}(q)|}{|\nu_1\cdot v_0|}
      \le\sqrt2(M+2).
\]
Both $p$ and $q$ lie in $B(0,M_1/2)$. Center the balls $U_1,U_2$
there with radius $\rho_\tau=\min\{1,\tau M/64\}$.
Their separation exceeds $a_\tau:=\tau M/8$.

For $q'\in B(q,\delta)$ and $|v-v_0|<\delta<1/10$, the line $q'V_v$
meets $P_i$ at $q'\exp(t_i v)$, where
\[
 t_i=-\frac{h_{P_i}(q')}{\nu_i\cdot v}
 \quad\text{ and }\quad t_i^0=-\frac{h_{P_i}(q)}{\nu_i\cdot v_0}.
\]
The denominators exceed $1/2$. Thus $|t_i|+|t_i^0|\le C_M$ and
$|t_i-t_i^0|\le C_M\delta$. Writing $q^{-1}q'=(u,\theta)$ gives
$|u|<\delta$, $|\theta|<\delta^2/4$. To control the central
coordinate as well, write
$(z_i,s_i)=\exp(-t_i^0v_0)(u,\theta)\exp(t_iv)$. The group law gives
\begin{align*}
 z_i = u+t_iv-t_i^0v_0 \quad\text{ and }\quad
 2s_i = 2\theta-t_i^0\omega(v_0,u)+t_i\omega(u,v)
                    -t_i^0t_i\omega(v_0,v).
\end{align*}
Since $|\omega(v_0,v)|=|\omega(v_0,v-v_0)|\le\delta$, we obtain
$|z_i|+|s_i|\le C_M\delta$. Thus the Kor\'anyi norm gives
\[
 d(q'\exp(t_iv),q\exp(t_i^0v_0))\le C_M\sqrt\delta .
\]
Choose $\delta=\delta(\tau,M)>0$ so that this bound is less than
$\rho_\tau/4$. Let $\mathcal L_Q$ consist of lines meeting $B(q,\delta)$
which admit an orientation with $|v-v_0|<\delta$. In the parameters
$(v,w)$ of \eqref{geom:eq:lines}, meeting the ball amounts to
$w\exp(tv)\in B(q,\delta)$ for some $t\in\mathbb Q$, by continuity.
The family is therefore measurable. Integrating over just the indicated
cap of orientations in \eqref{geom:eq:lines} and using
\eqref{geom:eq:projectionball} gives
\[
 \mathfrak h(\mathcal L_Q)\ge\int_{|v-v_0|<\delta}
      m_v\bigl(\pi_{W_v}(B(q,\delta))\bigr)\,dv
 \ge c_n\delta^{2n-1}\delta^s=c_n\delta^{4n}.
\]
Each of the two model intersections of such a line belongs to $B(0,M_1)\subset B(0,A)$,
so backward approximation gives the required distance to $E$.
Undo the normalization. Left translation preserves the projected
measure in each direction, and dilation by $\ell(Q)$ multiplies it
by $\ell(Q)^s$. This gives the stated estimate in the original ball.
\end{proof}

\subsection{Proof of Proposition~\ref{geom:prop:baup-bwgl}}
It suffices by monotonicity to treat $0<\tau<1$. Choose the
constants in Lemma~\ref{geom:lem:crossing}. They are uniform in
$0<\varepsilon<\varepsilon_\tau^{(0)}$. Then fix $0<\kappa<1/10$ so that
\begin{equation}\label{geom:eq:kappachoice}
 2C\kappa\,|\mathbb S^{2n-1}|\le b_\tau/2,
\end{equation}
where $C$ is the constant in Lemma~\ref{geom:lem:continuation}.
Finally choose
\begin{equation}\label{geom:eq:epschoice}
 0<\varepsilon_\tau<\min\{\varepsilon_\tau^{(0)},c_*\rho_\tau\kappa^2\}.
\end{equation}
Set $\varepsilon=\varepsilon_\tau$, so that the family $\mathcal B_{\varepsilon_\tau}$ is Carleson,
and construct the single augmented set $F_R$ for each root $R$.

Suppose $Q\subset R$ is good and $b\beta_{v,E}(x_Q,M\ell(Q))>\tau$.
Take $\mathcal L_Q,U_1,U_2$ from Lemma~\ref{geom:lem:crossing}.
For $i=1,2$ set
\[
 \mathcal N_i=\{\ell\in\mathcal L_Q:\ell\cap F_R\cap U_i=\varnothing\}.
\]
These families are measurable. In fact, $F_R\cap U_i$ is a countable
union of compact sets. For compact $K$, the pairs $(v,w)$ for lines
meeting $K$ form the compact image of $\mathbb S^{2n-1}\times K$
under $(v,x)\mapsto(v,\pi_{W_v}(x))$. For each direction, apply
Lemma~\ref{geom:lem:continuation} with the initial intersection in
the corresponding patch of $\Sigma_Q$. By \eqref{geom:eq:loss} and
\eqref{geom:eq:kappachoice},
\[
 \mathfrak h(\mathcal N_1\cup\mathcal N_2)
 \le 2C\kappa|\mathbb S^{2n-1}|\ell(Q)^s
 \le \tfrac12 b_\tau\ell(Q)^s.
\]
The remaining lines have measure at least $b_\tau\ell(Q)^s/2$.
Each meets $F_R$ in two points at least $a_\tau\ell(Q)$ apart,
both in $B(x_Q,M_1\ell(Q))$. Consequently
\begin{equation}\label{geom:eq:widthlower}
 \width_{B(x_Q,2M_1\ell(Q))}(F_R)
 \ge \frac{a_\tau b_\tau}{2(2M_1)^{s+1}}=:w_\tau>0.
\end{equation}

The BAUP-bad cubes contribute at most
$C_{\rm BA}(A,\varepsilon_\tau)\sigma(R)$. For the others,
\eqref{geom:eq:widthlower}, Lemma~\ref{geom:lem:width}, and
\eqref{geom:eq:area} yield
\begin{align*}
 \sum_{\substack{Q\subset R,\ Q\notin\mathcal B_{\varepsilon_\tau}\\
            b\beta_{v,E}(x_Q,M\ell(Q))>\tau}}\sigma(Q)
 &\le w_\tau^{-1}\sum_{Q\subset R}
       \width_{B(x_Q,2M_1\ell(Q))}(F_R)\sigma(Q)\\
 &\le C_\tau\cH^s(F_R)
 \le C_\tau(1+C_{\rm BA}(A,\varepsilon_\tau))\sigma(R).
\end{align*}
Adding the two bounds and applying Lemma~\ref{geom:lem:dyadicbw}
proves $\BWGL$. The choices in
\eqref{geom:eq:kappachoice}--\eqref{geom:eq:epschoice} are independent
of $R$. Two features of the construction are useful here. First,
each sphere enters the estimate through \eqref{geom:eq:area} only
once for the entire sum below $R$. Second, every testing cube used
in the continuation lies at a finer scale than $Q$, so the argument
applies unchanged to a bounded set.

\end{document}